\documentclass[11pt,reqno]{amsart}

\usepackage[utf8]{inputenc}
\usepackage[T1]{fontenc}

\usepackage[
  a4paper,
  top=2.5cm,
  bottom=2.5cm,
  left=2.5cm,
  right=2.5cm
]{geometry}

\usepackage{amsmath,amsfonts,amssymb,amsthm,amscd}
\usepackage{mathrsfs}
\usepackage{extpfeil}
\usepackage{stmaryrd}
\usepackage{float}
\usepackage{graphicx}
\usepackage{appendix}
\usepackage{indentfirst}
\usepackage{enumerate}
\usepackage[numbers,sort&compress]{natbib}
\usepackage{color}
\usepackage{url}

\usepackage{tikz,pgfplots,pgfplotstable}
\usetikzlibrary{arrows.meta,calc,decorations.pathreplacing,patterns}
\usepgfplotslibrary{fillbetween}
\pgfplotsset{compat=1.18}

\usepackage[final,expansion=false]{microtype}
\usepackage[colorlinks,linkcolor=blue,citecolor=blue]{hyperref}
\makeatletter
\@namedef{subjclassname@2020}{\textup{2020} Mathematics Subject Classification}
\makeatother

\newcommand{\R}{\mathbb{R}}

\numberwithin{equation}{section}

\newtheorem{thm}{Theorem}[section]
\newtheorem{lem}{Lemma}[section]
\newtheorem{cor}{Corollary}[section]
\newtheorem{prop}{Proposition}[section]

\newtheorem{remark}{Remark}[section]

\newcommand\eps{\varepsilon}

\newcommand{\beq}{\begin{equation}}
\newcommand{\eeq}{\end{equation}}
\newcommand{\dist}{\operatorname{dist}}
\newcommand{\dvol}{\,dx}
\newcommand{\dsig}{\,d\sigma_M}
\newcommand{\LL}{\mathcal L_\omega}
\newcommand{\Xfull}{\mathcal X_{\mathrm{full}}}
\newcommand{\Xax}{\mathcal X_{\mathrm{ax}}}
\makeatletter
\renewcommand\subsection{\@startsection{subsection}{2}%
  \z@{.7\linespacing\@plus.7\linespacing}{.5\linespacing}%
  {\normalfont\centering}}
\makeatother
\begin{document}

	\title[On the instability of rotating jets and the stability of rotating drops]{On the instability of rotating jets\\ and the stability of rotating drops\\ for incompressible fluids with surface tension}
	
	\author{Xinliang An, Shiguang Ma, Zijian Wang}
	
	\address[Xinliang An]
	{Department of Mathematics, National university of Singapore, Singapore.}
	\email{matax@nus.edu.sg}
	\address[Shiguang Ma]
	{School of Mathematical Science and LPMC, Nankai University, Tianjin 300071, People's Republic of China.}
	\email{msgdyx8741@nankai.edu.cn}
	
	\address[Zijian Wang]
	{Chern Institute of Mathematics and LPMC, Nankai University, Tianjin 300071, People's Republic of China.}
	\email{wzj@mail.nankai.edu.cn}
	\date{}
\begin{abstract}
In this paper, we study the instability and stability properties of rotating jets and drops arising from free boundary problems for incompressible fluids with surface tension. To demonstrate the instability of rotating jets, we introduce the Delaunay geometry as a tool to construct the unstable direction and we also show that the Morse index in one spatial period of these rotating jets is exactly one. For the rotating drops, we prove its stability under the perturbations that satisfy the volume and centroid constraints. To our knowledge, the approach here of introducing the Delaunay geometries to prove the instability of rotating jets is new.
\end{abstract}
	\maketitle
	\linespread{1.03}
\selectfont
\setlength{\parskip}{0pt}
\tableofcontents

\vspace{3mm}
	\section{Introduction}
\vspace{3mm}
\label{introduction}
In this paper, we study the incompressible Euler and Navier--Stokes
equations with surface tension. Let $\Omega_t\subset\mathbb R^3$
be the fluid domain at time $t$, with free boundary
$M_t=\partial\Omega_t$. Denote the inward unit normal of $M_t$ to be $\nu$.
Let $v$ and $p$ denote the fluid velocity and pressure, respectively.
For a smooth parametrization $X(t,\cdot):M_0\to M_t$, we define
the boundary velocity by
\begin{equation*}
V_{M_t}(t,X(t,\alpha))
=
\partial_tX(t,\alpha),
\quad \alpha\in M_0.
\end{equation*}
In this paper, the equations of study are
\begin{equation}\label{euler equation}
\begin{cases}
\rho(\partial_t v+(v\cdot\nabla)v)
=-\nabla p+\eta\Delta v
& \text{in }\Omega_t,\\
\nabla\cdot v=0
& \text{in }\Omega_t,\\
V_{M_t}\cdot\nu=v\cdot\nu
& \text{on }M_t,\\
(p_{\mathrm{in}}-p_{\mathrm{out}})\nu
-2\eta D(v)\nu=\sigma H\nu
& \text{on }M_t.
\end{cases}
\end{equation}
Here we have $p_{\mathrm{in}}=p|_{M_t}$, and $p_{\mathrm{out}}$ is the
constant exterior pressure, we also denote
\begin{equation*}
D(v)=\frac{\nabla v+(\nabla v)^T}{2}.
\end{equation*}
For the free boundary $M_t$, we define its mean curvature to be $H$ which is the sum of its principal curvatures. The constants $\rho>0$, $\sigma>0$, and $\eta\geq0$ denote
the fluid density, surface tension coefficient, and viscosity coefficient, respectively. 

We also note that the third equation in \eqref{euler equation} is called the kinematic boundary condition. The last equation expresses the stress balance at the free boundary. When $\eta=0$, it reduce to the Young-Laplace equation.

We choose $\rho=\sigma=1$ and consider steady solutions $(v_0,\Omega)$ to equations \eqref{euler equation}, where $\Omega\subset\mathbb R^3$ is an
unknown fluid domain with free boundary $M=\partial\Omega$, and
\begin{equation*}
v_0=\omega e_3\times x=(-\omega x_2,\omega x_1,0).
\end{equation*}
Here $e_3=(0,0,1)$ and $\omega$ is the angular velocity. For the steady solutions $(v_0,\Omega)$, we want to determine the shape of the free boundary $M=\partial\Omega$ and study the stability of these solutions. As shown in Appendix~\ref{appendixA}, the incompressible Euler and Navier--Stokes equations have the same equilibrium states, which satisfies
\begin{equation}
\label{mean curvature}
H=\frac12\omega^2r^2+\lambda(\omega), \quad r^2=x_1^2+x_2^2. 
\end{equation}
These solutions $(v,\Omega)$ correspond to rigid rotation about the $x_3$-axis. Equations $v=v_0$ and \eqref{mean curvature} are the Euler-Lagrange equations of the energy functional $\mathcal R_{\omega,\lambda,0}$, where
\begin{equation}\label{eq:augmented-energy}
\begin{split}
\mathcal R_{\omega,\lambda,\mu}(\Omega,v)
&=\frac12\int_\Omega |v|^2\,dx+A(M)
-\omega\int_\Omega(e_3\times x)\cdot v\,dx-\lambda|\Omega|-\mu\cdot\int_\Omega x\,dx.
\end{split}
\end{equation}
Here $A(M)$ denotes the surface area. The parameters $\lambda\in\mathbb R$ and $\mu\in\mathbb R^3$ are the Lagrange multipliers for the volume and centroid
constraints, respectively. At a rotating equilibrium $(\Omega,v_0)$, consider a velocity perturbation $u$ and a normal displacement $\varphi$ of $M=\partial\Omega$. The second variation of $\mathcal R_{\omega,\lambda,0}$ in the direction $(u,\varphi)$ is
\begin{equation}\label{eq:quadratic-energy}
\mathcal E(u,\varphi):=\delta^2\mathcal R_{\omega,\lambda,0}(u,\varphi)
=
\int_\Omega |u|^2\,dx+Q(\varphi),
\end{equation}
where
\begin{equation}\label{compact_Q}
Q(\varphi)
=Q_{M,\frac{\omega^2}{2}}(\varphi)=
\int_M
\left[
|\nabla_M\varphi|^2
-
\left(
|A|^2-\frac{\omega^2}{2}\partial_\nu r^2
\right)\varphi^2
\right]
\,d\sigma_M.
\end{equation}
Here $|A|^2$ is the squared norm of the second fundamental form of $M$. Later we will use these quadratic forms to describe the stability and instability of the steady state. See Section~\ref{euler-formulation} for details of the variations and calculation.
\subsection{Main results}
We study two families of steady solutions $(v_0,\Omega)$ of \eqref{euler equation} and we call them rotating jets and rotating drops.

For rotating jets, the small neck radius makes the geometry construct near the neck similar as the catenoid. The instability of the catenoid leads to the instability of the jets. The catenoid is a minimal surface in the family of Delaunay surfaces, which are surfaces of revolution with constant mean curvature. Delaunay surfaces play an important role in geometric analysis, there are important works on these surfaces; see, for example, \cite{KorevaarKusnerSolomon1989,Kapouleas1990CMC}.

Our rotating jet here is a periodic surface of revolution $\Sigma_{a,\varepsilon}$
with a neck at $z=0$, let $P(a,\varepsilon)$ denote the
least positive period of its profile. Write
$L=L(a,\varepsilon)=P(a,\varepsilon)/2$ and define
\begin{equation*}
\mathcal C_{a,\varepsilon}
=
\left\{
(x_1,x_2,z)\in\Sigma_{a,\varepsilon}:
-L<z<L
\right\}.
\end{equation*}
We consider the Morse index of the quadratic form $Q_{\Sigma,a}$
in \eqref{compact_Q} with respect to compactly supported normal
variations that preserve volume. We denote this Morse index on the whole jet by $\operatorname{ind}(\Sigma_{a,\varepsilon})$
 and by $\operatorname{ind}_{\mathcal C_{a,\varepsilon}}$
when the variations are supported in the interior of $\mathcal C_{a,\varepsilon}$. The precise definitions are given in Section~\ref{subsec:Morse-index}. The rotating jets here  consist of alternating necks and bulges. As the radius of the neck decreases, the bulges remain relatively wide. This pattern repeats along the jet z-axis. As the neck radius tends to zero, the rescaled neck converges locally to the standard catenoid; see Lemma~\ref{lem:neck-blowup}. For the catenoid, the term $-|A|^2$ in the Jacobi operator gives rise
to a negative eigenvalue for axisymmetric perturbations, which accounts for the instability of the catenoid. Thus, the thinner the neck, the stronger the instability estimate
for the jet.
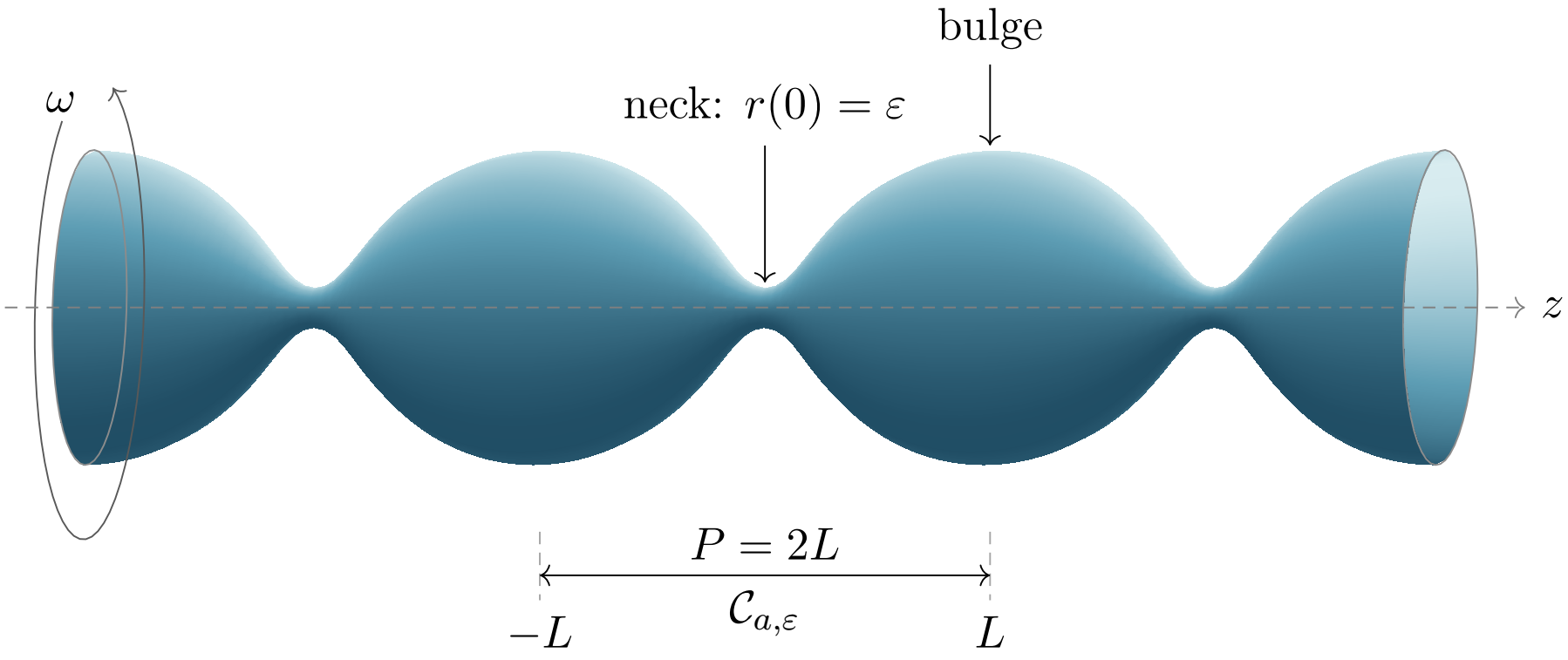
\begin{figure}[htbp]
\centering
\begingroup
\def\JetHalfPeriod{1.8068743}
\foreach \JetValue [count=\JetCount from 0] in {0.160000,0.161940,0.167760,0.177458,0.191011,0.208347,0.229316,0.253669,
0.281042,0.310975,0.342940,0.376387,0.410783,0.445653,0.480593,0.515278,
0.549459,0.582951,0.615624,0.647391,0.678196,0.708009,0.736817,0.764621,
0.791429,0.817258,0.842126,0.866055,0.889069,0.911191,0.932446,0.952857,
0.972448,0.991239,1.009253,1.026510,1.043029,1.058827,1.073923,1.088332,
1.102070,1.115151,1.127588,1.139394,1.150580,1.161158,1.171137,1.180527,
1.189337,1.197575,1.205249,1.212364,1.218929,1.224947,1.230426,1.235368,
1.239780,1.243663,1.247023,1.249861,1.252179,1.253981,1.255266,1.256037,
1.256294}{%
  \expandafter\xdef\csname RotJetValue\JetCount\endcsname{\JetValue}%
}
\pgfmathdeclarefunction{rotjetR}{1}{%
  \begingroup
  \pgfmathfloattofixed{#1}%
  \let\JetArgument\pgfmathresult
  \pgfkeys{/pgf/fpu=false}%
  \pgfmathparse{64*abs(mod(\JetArgument+7,2)-1)}%
  \let\JetPos\pgfmathresult
  \pgfmathtruncatemacro{\JetIndex}{min(floor(\JetPos),63)}%
  \pgfmathtruncatemacro{\JetNext}{\JetIndex+1}%
  \edef\JetLeft{\csname RotJetValue\JetIndex\endcsname}%
  \edef\JetRight{\csname RotJetValue\JetNext\endcsname}%
  \pgfmathparse{\JetLeft+(\JetPos-\JetIndex)*(\JetRight-\JetLeft)}%
  \pgfmathfloatparsenumber{\pgfmathresult}%
  \pgfmathsmuggle\pgfmathresult
  \endgroup
}
\scalebox{0.9}{%
\begin{tikzpicture}
\begin{axis}[
  x={(1.05cm,0cm)},y={(0.25cm,0.12cm)},z={(0cm,1.05cm)},
  hide axis,
  xmin=-6.5,xmax=6.5,ymin=-2,ymax=2,zmin=-2.7,zmax=2.5,
  domain=-3:3,y domain=0:360,
  samples=121,samples y=19,
  colormap={jetblue}{rgb255(0cm)=(32,77,100);
    rgb255(0.5cm)=(93,157,180);rgb255(1cm)=(219,238,241)},
  point meta min=-1,point meta max=1,
  clip=false,
]
\addplot3[surf,shader=interp,z buffer=sort,
  point meta={(0.8*z+0.6*y)/sqrt(y*y+z*z)}]
  ({\JetHalfPeriod*x},{rotjetR(x)*cos(y)},{rotjetR(x)*sin(y)});
\addplot3[draw=black!45,thin,domain=0:360,samples=49,samples y=0]
  ({-3*\JetHalfPeriod},{1.2562941*cos(x)},{1.2562941*sin(x)});
\addplot3[draw=black!45,thin,domain=0:360,samples=49,samples y=0]
  ({3*\JetHalfPeriod},{1.2562941*cos(x)},{1.2562941*sin(x)});
\addplot3[draw=black!65,->,domain=120:425,samples=49,samples y=0]
  ({-3*\JetHalfPeriod},{1.85*cos(x)},{1.85*sin(x)});
\node at (axis cs:-5.65,0,1.65) {$\omega$};
\draw[gray,densely dashed,->] (axis cs:-6.1,0,0)--(axis cs:6.1,0,0)
  node[right,text=black] {$z$};
\draw[gray!70,densely dashed] (axis cs:-\JetHalfPeriod,0,-1.8)--(axis cs:-\JetHalfPeriod,0,-2.35);
\draw[gray!70,densely dashed] (axis cs:\JetHalfPeriod,0,-1.8)--(axis cs:\JetHalfPeriod,0,-2.35);
\draw[<->] (axis cs:-\JetHalfPeriod,0,-2.15)--(axis cs:\JetHalfPeriod,0,-2.15)
  node[midway,above] {$P=2L$}
  node[midway,below] {$\mathcal C_{a,\varepsilon}$};
\node[below] at (axis cs:-\JetHalfPeriod,0,-2.35) {$-L$};
\node[below] at (axis cs:\JetHalfPeriod,0,-2.35) {$L$};
\draw[<-] (axis cs:0,0,0.20)--(axis cs:0,0,1.3)
  node[above] {neck: $r(0)=\varepsilon$};
\draw[<-] (axis cs:\JetHalfPeriod,0,1.30)--(axis cs:\JetHalfPeriod,0,1.95)
  node[above] {bulge};
\end{axis}
\end{tikzpicture}
}
\endgroup
\caption{A rotating jet with angular velocity $\omega$.}
\label{fig:rotating-jet}
\end{figure}

For the rotating drops, we consider the classical family of axisymmetric equilibrium shapes whose boundaries are
homeomorphic to the sphere \cite{Chanstability,STABIFRENCH,STABILIENG,RossBrulois1984}. These boundaries satisfy \eqref{mean curvature}. If we fix the volume at $4\pi/3$, then $\omega$ may be taken as the parameter in a smooth one-parameter subfamily \cite{RossBrulois1984}. In this subfamily, $\omega$ ranges from $0$ to $\omega_0$, we denote this subfamily by $\widetilde{\mathcal F}=\{\Omega_\omega:0\leq\omega\leq\omega_0\}$. $\Omega_0$ is the unit ball, $\lambda(\omega)>0$ for $0\leq\omega<\omega_0$, and $\lambda(\omega_0)=0$.  Each $\Omega_\omega$ is also symmetric with respect to the plane $x_3=0$ \cite{RossBrulois1984}. Every $\Omega_\omega$ in this subfamily is convex. We refer to this subfamily as the rotating drops consider in our paper. At a small fixed angular velocity, any small deformation of the drop that preserves its volume and centroid increases its energy. Then for both the linearized Euler and Navier--Stokes equations, all admissible perturbations of the drop's shape and the fluid velocity that are initially small remain small throughout the motion. Heuristically, this suggests the stability of rotating drops.
\begin{figure}[H]
\centering
\begin{tikzpicture}
\begin{axis}[
  hide axis,
  clip=false,
  x={(2.05cm,0cm)},
  y={(0cm,0.357cm)},
  z={(0cm,2.02cm)},
  xmin=-1.17, xmax=1.17,
  ymin=-1.17, ymax=1.17,
  zmin=-0.98, zmax=1.18,
  colormap={dropblue}{
    rgb255(0cm)=(30,72,94);
    rgb255(0.5cm)=(87,148,170);
    rgb255(1cm)=(210,230,234)
  },
  point meta min=-1,
  point meta max=1.5
]

\addplot3[
  surf, shader=interp, z buffer=sort,
  domain=-90:90, y domain=0:360,
  samples=33, samples y=37,
  point meta={-0.38*x-0.54*y+0.95*z}
]
  ({1.15220634*cos(x)*cos(y)},
   {1.15220634*cos(x)*sin(y)},
   {sin(x)*(0.795097609-0.057250877*sin(x)^2
     -0.014183725*sin(x)^4-0.003217010*sin(x)^6
     -0.001266537*sin(x)^8)});

\draw[black!55,densely dashed,->]
  (axis cs:0,0,-0.98)--(axis cs:0,0,1.26)
  node[above,text=black] {$z$};

\addplot3[
  black!48,densely dashed,thin,no markers,
  domain=0:180,samples=49,samples y=0
]
  ({1.15220634*cos(x)},{1.15220634*sin(x)},0);

\addplot3[
  black!68,line width=0.5pt,no markers,
  domain=180:360,samples=49,samples y=0
]
  ({1.15220634*cos(x)},{1.15220634*sin(x)},0);

\addplot3[
  black!70,->,no markers,
  domain=117:414,samples=49,samples y=0
]
  ({0.43*cos(x)},{0.43*sin(x)},{1.00});
\node[right] at (axis cs:0.47,0,1.00) {$\omega$};
\end{axis}
\end{tikzpicture}
\caption{A rotating drop with angular velocity $\omega$.}
\label{fig:rotating-drop}
\end{figure}
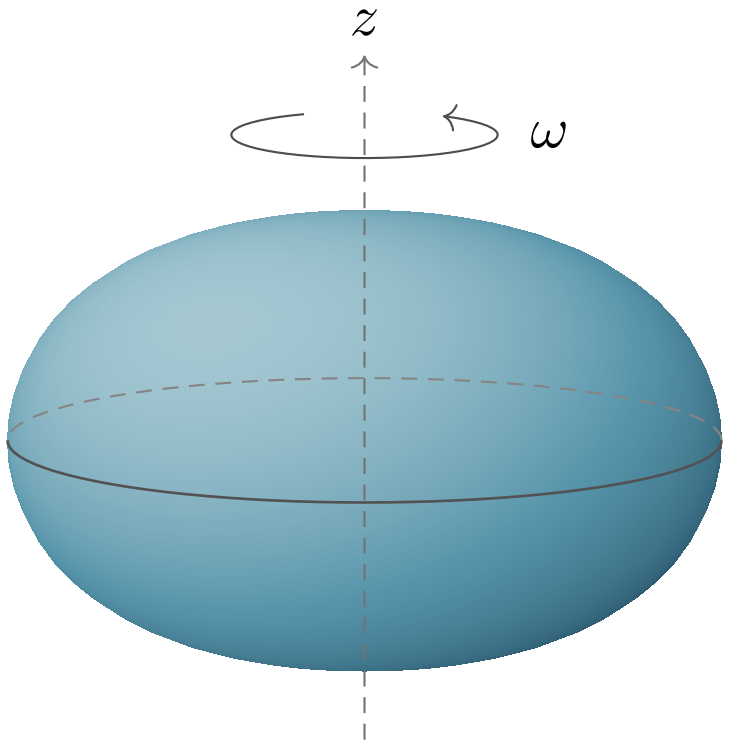

In this paper, we prove these corresponding desired conclusions of the instability of the rotating jets and stability of rotating drops. With these notations, in the first results, we use Delaunay geometry to describe the instability of jets. 
\begin{thm}\label{main theorem2}
Fix $a_*>0$ and assume that
\begin{equation*}
0<b_-\leq b(a,\varepsilon)\leq b_+<\infty.
\end{equation*}
There exists $\varepsilon_0>0$ such that, for every
$a\in[0,a_*]$ and $0<\varepsilon\leq\varepsilon_0$,
the solution of
\begin{equation*}
\frac{1}{r\sqrt{1+r_z^2}}
-
\frac{r_{zz}}{(1+r_z^2)^{3/2}}
=
ar^2+b(a,\varepsilon),
\quad
r(0)=\varepsilon,
\quad
r_z(0)=0,
\end{equation*}
extends uniquely to a positive smooth periodic solution
$r_{a,\varepsilon}$ on $\mathbb R$.
The corresponding surface
\begin{equation*}
\Sigma_{a,\varepsilon}
=
\left\{
\left(
r_{a,\varepsilon}(z)\cos\theta,
r_{a,\varepsilon}(z)\sin\theta,
z
\right):
z\in\mathbb R,\ 
\theta\in[0,2\pi)
\right\}
\end{equation*}
satisfies
\begin{equation*}
\operatorname{ind}_{\mathcal C_{a,\varepsilon}}=1
\end{equation*}
and
\begin{equation*}
\operatorname{ind}(\Sigma_{a,\varepsilon})=+\infty.
\end{equation*}
\end{thm}

\begin{remark}
Theorem~\ref{main theorem2} shows that each spatial period of jets has exactly one negative direction under the volume
constraint. We recall more information of Morse index in Section~\ref{subsec:Morse-index}. For any finite number of periods, the jet admits a volume-preserving negative direction with connected support extending across these periods; see Proposition~\ref{prop:spanning-negative-direction}.
\end{remark}
The second result shows the stability of the rotating drops.
\begin{thm}\label{main theorem1}
Let $\widetilde{\mathcal F}=\{\Omega_\omega:0\leq\omega\leq\omega_0\}$
be the rotating drops defined above, and set
$M_\omega=\partial\Omega_\omega$.
There exist constants $\omega^*\in(0,\omega_0)$ and
$c_0>0$ such that, for every $0<\omega<\omega^*$ and
every $\varphi\in H^1(M_\omega)$ satisfying
\begin{equation*}
\int_{M_\omega}\varphi\,d\sigma_{M_\omega}=0,
\quad
\int_{M_\omega}x_i\varphi\,d\sigma_{M_\omega}=0,
\quad i=1,2,3,
\end{equation*}
one has
\begin{equation*}
Q(\varphi)\geq c_0\|\varphi\|_{H^1(M_\omega)}^2.
\end{equation*}
\end{thm}

\begin{remark}
Under the volume and centroid constraints, the proof of this theorem also establishes the stability in each angular Fourier mode after conductus Fourier decomposition with respect to the angular variable $\theta$. If the $x_3$-centroid constraint is omitted, $Q$ remains nonnegative, with a one dimensional kernel; see Appendix~\ref{AppendixB}. The coercivity in this theorem also yields linear stability of the rotating drops; see Proposition~\ref{thm:incompressible-stability-oblate}.
\end{remark}
\subsection{Main difficulties and proof strategy}

In this subsection, we first describe how Delaunay geometry is used
to prove the instability of rotating jets. We then describe the key observation and the main ideas used to determine
the constrained Morse index of the rotating jets over a single period.
Finally, we turn to rotating drops and explain how the spectral gap
on the unit sphere yields the energy estimate.

\medskip
\noindent\textbf{1. Delaunay geometry and the volume constraint.}
We use the Delaunay geometry to analyze the geometric structure of the jets. The key observation is that after rescaling, the region near the neck of the jets will converge to catenoid rapidly. We want to construct a negative perturbation satisfying the volume constraint inside one period. But a negative test function near the neck need not satisfy the volume constraint. The main difficulty is to correct its integral within the same period while keeping the second variation negative.

We first rescale the profile at the neck by writing
$r_{a,\varepsilon}(\varepsilon\xi)=\varepsilon\rho_{a,\varepsilon}(\xi)$.
The profile equation becomes
\begin{equation*}
\frac{1}{\rho\sqrt{1+\rho_\xi^2}}
-
\frac{\rho_{\xi\xi}}{(1+\rho_\xi^2)^{3/2}}
=
\varepsilon b(a,\varepsilon)
+
a\varepsilon^3\rho^2.
\end{equation*}
After that, we need to prove that for every fixed $T>0$,
\begin{equation*}
\lim_{\varepsilon\to0}
\sup_{a\in[0,a_*]}
\|\rho_{a,\varepsilon}-\cosh\|_{C^2([-T,T])}=0.
\end{equation*}
We can therefore transfer a compactly supported negative test function on the catenoid to the neck of the jet.
Denote the test function on the jet by $u\in C_c^\infty(\mathcal C_{a,\varepsilon})$. Then we can prove that
\begin{equation*}
Q_{\Sigma_{a,\varepsilon},a}[u]\leq-c,
\quad
\left|\int_{\Sigma_{a,\varepsilon}}u\,d\sigma\right|
\leq C\varepsilon^2,
\end{equation*}
where $c>0$ and $C$ are independent of $a$ and sufficiently
small $\varepsilon$.

It remains to correct the integral of $u$ within the same period. Let $L=L(a,\varepsilon)$ be the distance in the $z$-direction
from the neck at $z=0$ to the next bulge.
Thus the profile has period $2L$, and it lies between
the bulges at $z=-L$ and $z=L$.
We first need to prove
\begin{equation*}
0<L_-\leq L(a,\varepsilon)\leq L_+,
\end{equation*}
where $L_-$ and $L_+$ are independent of $a$ and sufficiently small $\varepsilon$. We then prove uniform estimates near the bulge. More
precisely, there exists a fixed $0<\delta<\frac{L_-}{2}$ such that
\begin{equation*}
c\leq r_{a,\varepsilon}(z)\leq C,
\quad
|r_{a,\varepsilon}'(z)|+|r_{a,\varepsilon}''(z)|\leq C
\end{equation*}
for $L-\delta\leq z\leq L$, where all constants are independent of $a$ and sufficiently small $\varepsilon$.
These estimates allow us to choose the correction cutoff
in $(L-\delta,L-\frac{\delta}{2})$ with uniform bounds for
its integral and quadratic form.
Since $\operatorname{supp}u\subset\{|z|\leq T\varepsilon\}$ for some fixed $T>0$, we can decrease $\varepsilon$ so that
\begin{equation*}
T\varepsilon<L_--\delta\leq L-\delta.
\end{equation*}
The correction is then supported away from $u$ and remains
inside the same period.These bounds allow us to choose a nonnegative cutoff
$\zeta\in C_c^\infty(\mathcal C_{a,\varepsilon})$ near a bulge,
with $\operatorname{supp}u\cap\operatorname{supp}\zeta=\varnothing$, such that
\begin{equation*}
\int_{\Sigma_{a,\varepsilon}}\zeta\,d\sigma\geq c,
\quad
Q_{\Sigma_{a,\varepsilon},a}[\zeta]\leq C.
\end{equation*}
We then set
\begin{equation*}
w=u-
\frac{\int_{\Sigma_{a,\varepsilon}}u\,d\sigma}
{\int_{\Sigma_{a,\varepsilon}}\zeta\,d\sigma}\,\zeta.
\end{equation*}
By construction, $\int_{\Sigma_{a,\varepsilon}}w\,d\sigma=0$.
The correction coefficient is $O(\varepsilon^2)$, and the
disjoint supports give
\begin{equation*}
\begin{split}
Q_{\Sigma_{a,\varepsilon},a}[w]
&=
Q_{\Sigma_{a,\varepsilon},a}[u]
+
\left(
\frac{\int_{\Sigma_{a,\varepsilon}}u\,d\sigma}
{\int_{\Sigma_{a,\varepsilon}}\zeta\,d\sigma}
\right)^2
Q_{\Sigma_{a,\varepsilon},a}[\zeta]\\
&\leq-c+C\varepsilon^4<0
\end{split}
\end{equation*}
for sufficiently small $\varepsilon$.

\medskip
\noindent\textbf{2. The index on one period.}
We prove the exact formula $\operatorname{ind}_{\mathcal C_{a,\varepsilon}}=1$ in Theorem~\ref{main theorem2} for general volume preserving perturbations supported in one period. The key observation is that the catenoid has Morse index one \cite[Corollary 1]{ChengTysk1988}. The convergence of the rescaled necks to the catenoid suggests that the constrained Morse index of each period may also be one. To prove this, we show that every two dimensional admissible subspace contains a nonzero function with nonnegative quadratic form. For $f\in C_c^\infty(-L,L)$, we first use axial
translations to prove that for such
$f(0)=0,$
$Q_{\Sigma_{a,\eps},a}[f(z)]\geq0.
$
For the first non-axisymmetric modes, we prove that
\begin{equation*}
Q_{\Sigma_{a,\eps},a}[f(z)\cos\theta]
=
Q_{\Sigma_{a,\eps},a}[f(z)\sin\theta]
>0
\end{equation*}
for every nonzero $f\in C_c^\infty(-L,L)$, without requiring $f(0)=0$. The Poincar\'e inequality on the
circle extends this estimate to all perturbations with zero angular average on each cross section.

For $\varphi\in\mathcal X_{a,\eps}$, let $f$ be its angular average
$
f(z)=\frac1{2\pi}\int_0^{2\pi}
\varphi\bigl(X_{a,\eps}(z,\theta)\bigr)\,d\theta
$
and write $\varphi=f+\psi$. The mixed terms vanish, and
the estimate for the part with zero angular average gives
\begin{equation*}
Q_{\Sigma_{a,\eps},a}[\varphi]
=
Q_{\Sigma_{a,\eps},a}[f]
+
Q_{\Sigma_{a,\eps},a}[\psi]
\geq Q_{\Sigma_{a,\eps},a}[f].
\end{equation*}
If
\begin{equation*}
f(0)=\frac{1}{2\pi}\int_0^{2\pi}
\varphi\bigl(X_{a,\eps}(0,\theta)\bigr)\,d\theta=0,
\end{equation*}
then the axisymmetric estimate gives
\begin{equation*}
Q_{\Sigma_{a,\eps},a}[\varphi]
\geq Q_{\Sigma_{a,\eps},a}[f]
\geq0.
\end{equation*}

Every two dimensional admissible subspace contains a nonzero perturbation $\varphi$ satisfying $\int_0^{2\pi}\varphi\bigl(X_{a,\eps}(0,\theta)\bigr)\,d\theta=0$. The preceding estimate gives $Q_{\Sigma_{a,\eps},a}[\varphi]\geq0$.
Thus the quadratic form is not negative definite on that subspace. Together with the
corrected neck perturbation, this proves
\begin{equation*}
\operatorname{ind}_{\mathcal C_{a,\eps}}=1.
\end{equation*}

Finally, we translate the corrected negative function to
disjoint periods. Each translate satisfies the volume
constraint and has the same negative quadratic form.
Since the cross terms vanish, their finite spans give
negative subspaces of arbitrarily large dimension.
This proves that the complete jet has infinite constrained
Morse index.

\medskip
\noindent\textbf{3. Coercivity of the Energy.}
We first use the idea of spectral gap to establish the mode stability which implies
\begin{equation*}
Q(\varphi)\geq c_0\|\varphi\|_{H^1(M_\omega)}^2
\end{equation*}
for normal variations satisfying the volume and centroid
constraints, where $M_\omega=\partial\Omega_\omega$ are the
rotating drops and $c_0>0$ is independent of
sufficiently small $\omega$.

In conformal coordinates $(s,\theta)\in\mathbb R\times[0,2\pi)$, we write $\varphi(s,\theta)=\varphi_0(s)+\sum_{j\geq1}\bigl(\varphi_j^c(s)\cos(j\theta)+\varphi_j^s(s)\sin(j\theta)\bigr)$.
Then $Q(\varphi)=2\pi Q_0(\varphi_0)+\pi\sum_{j\geq1}\bigl(Q_j(\varphi_j^c)+Q_j(\varphi_j^s)\bigr)$, where $Q_j$ is the quadratic form for the $j$-th mode.
Let $Q_j^0$ denote the corresponding quadratic form on the unit sphere.

We prove that the radial profiles
$r^\omega\to r^0=\operatorname{sech}s$ uniformly on bounded
intervals and satisfy $r^\omega(s)\leq Ce^{-c|s|}$,
with $C,c>0$ independent of $\omega$.
Splitting the coefficient errors into a bounded interval
and its complement gives
\begin{equation*}
|Q_j(f)-Q_j^0(f)|
\leq\alpha(\omega)
\left(\|f_s\|_2^2+\|f\|_g^2\right),
\end{equation*}
where $\alpha(\omega)\to0$ as $\omega\to0$,
$\|f\|_g^2=\int_{\mathbb R}(r^\omega)^2|f|^2\,ds$,
and $\|\cdot\|_2$ denotes the $L^2(\mathbb R,ds)$ norm.

Since perturbations satisfying the constraints of the rotating drops need not satisfy the spherical ones, we project the low
modes onto the spherical constraint spaces. Estimating the correction errors and applying the spherical spectral gap, we obtain
\begin{equation*}
Q_0(\varphi_0)
\geq(4-o(1))\|\varphi_0\|_g^2
-o(1)\|\partial_s\varphi_0\|_2^2,
\end{equation*}
and $Q_1(f)\geq(c-o(1))\|f\|_2^2$ for
$f=\varphi_1^c,\varphi_1^s$, where $o(1)\to0$
as $\omega\to0$.
The zero mode error is absorbed using
\begin{equation*}
\|\partial_s\varphi_0\|_2^2
\leq Q_0(\varphi_0)+C\|\varphi_0\|_g^2.
\end{equation*}
For $j\geq2$, no correction is needed, and the angular
term gives
\begin{equation*}
Q_j(f)\geq
c\left(\|f_s\|_2^2+j^2\|f\|_2^2\right),
\end{equation*}
with $c>0$ independent of $j$ and sufficiently small $\omega$.
Summing the mode estimates gives a uniform
$L^2(M_\omega)$ lower bound.
The uniform bound for the potential then yields the
required $H^1(M_\omega)$ coercivity.
\subsection{Other Related Results}
Liquid jets have a classical history. Rayleigh's instability
analysis of a cylindrical liquid jet provided the starting point for the
study of capillary instability \cite{Rayleigh1879}. This theory was later
extended to liquid bridges and rotating liquid columns, where both the
existence of equilibrium configurations and their stability were studied by
variational, spectral, and numerical methods
\cite{MeseguerSlobozhaninPerales1995,LowrySteen1995,
SlobozhaninPerales1996,LHZSCIMATHCHINA}. For axisymmetric irrotational capillary jets,  Shao and Yang
\cite{ShaoYang2026} constructed local stable and unstable
manifolds near the cylindrical equilibrium, giving a nonlinear description of the Rayleigh--Plateau instability. These works provide the natural
background for the rotating jets considered here.

The analysis of our jets closely related to the classical Delaunay
geometry, we need to use it to construct the negative direction of our jets. When $\omega=0$, equation \eqref{mean curvature} reduces to the
constant mean curvature equation, whose periodic surfaces of revolution are
the Delaunay surfaces introduced in \cite{Delaunay1841}. Delaunay surfaces
and Delaunay ends play a central role in the geometric theory of constant
mean curvature surfaces; see, for example,
\cite{KorevaarKusnerSolomon1989,CMCPACARD,MeeksTinaglia2025,
MSGCAG2021,MSGCCM2018,MSGADV2016}. For the variational liquid drop model with Coulomb repulsion,
del Pino, Musso, and Zuniga \cite{delPinoMussoZuniga2025}
construct compact embedded equilibrium surfaces with the
topology of a torus for sufficiently large prescribed volumes.
They start with Delaunay unduloids deformed
into a closed ring and obtain the equilibrium surfaces by rescaling and perturbation.
They do not study the stability of these equilibrium. In our problem, the relevance of this geometry
comes from the catenoidal neck limit of rotating jets. The details of Delaunay surface are
developed in Section~\ref{subsec:Delaunay-neck}.

Plateau studied the equilibrium shapes of rotating liquid drops through physical experiments
\cite{Plateau1863}. The equilibrium shapes and stability of rotating liquid
drops were subsequently investigated from physical, analytical, and numerical
points of view. Classical works include the stability analysis of
Chandrasekhar and Ross and the numerical and bifurcation studies of
Brown--Scriven and Ross--Brulois
\cite{Chandrasekhar1965,Ross1968Stability,BrownScriven1980,
BrownScriven1980PRL,RossBrulois1984}. These studies revealed several branches
of rotating equilibrium shapes and motivated the mathematical analysis of
their existence and stability. Related geometric and variational problems
for rotating equilibrium surfaces were later studied, for example, in
\cite{Kapouleas1990,WilkinSmith2007}. For nearly spherical irrotational drops, Shao established
local well-posedness by reformulating the evolution as a dispersive system on the sphere \cite{Shao2026}.
\subsection{Acknowledgements} 
The authors would like to thank Yao Yao and Hui Yu for their helpful comments of a previous version of our results. Xinliang An is supported by MOE Tier 1 grant A-8002933-00-00.  Shiguang Ma is supported by Natural Science Foundation of Tianjin, NO. 22JCJQJC00130, the Fundamental Research Funds for the Central Universities and Natural Science Foundation of Fujian Province, China(2022J02050).
\par\vspace{2mm}\noindent\hspace*{1em}\textbf{AI disclosure.} Generative AI (ChatGPT) was used solely for English-language polishing. The research problem, mathematical ideas, arguments, and proof strategies were conceived and developed entirely by the authors.
\vspace{3mm}
\section{Free Boundary Energy Formulation}
\label{euler-formulation}
\vspace{3mm}
For the rotating drops, write $M=\partial\Omega$.
We assume that $\Omega$ is axisymmetric about the $x_3$-axis
and symmetric with respect to the plane $x_3=0$.
These symmetries imply
$
\int_\Omega x\,dx=0.
$
We also assume that it satisfies the volume constraint $|\Omega|=\frac{4\pi}{3}$.
Let $A(M)$ denote the surface area and $e_3=(0,0,1)$.
For a prescribed angular velocity $\omega$, define
\begin{equation*}
\begin{split}
\mathcal R_{\omega,\lambda,\mu}(\Omega,v)
&=\frac{1}{2}\int_\Omega|v|^2\,dx+A(M)
-\omega\int_\Omega(e_3\times x)\cdot v\,dx-\lambda|\Omega|-\mu\cdot\int_\Omega x\,dx,
\end{split}
\end{equation*}
where $\lambda\in\mathbb R$ and $\mu\in\mathbb R^3$ are the
Lagrange multipliers for the volume and centroid constraints.

We first compute the first variation of $\mathcal R_{\omega,\lambda,\mu}(\Omega,v)$ with respect to the velocity $v$.
The admissible velocities form the space
\begin{equation}
\mathcal V(\Omega)
=
\left\{
v\in C^\infty(\overline\Omega;\mathbb R^3):
\nabla\cdot v=0,\quad
\int_\Omega v\,dx=0
\right\}.
\end{equation}
The rigid rotation $v_0=\omega e_3\times x=(-\omega x_2,\omega x_1,0)$ satisfies $\nabla\cdot v_0=0$ and
$
\int_\Omega v_0\,dx
=\omega e_3\times\int_\Omega x\,dx=0.
$
Thus $v_0\in\mathcal V(\Omega)$.
For $v,u\in\mathcal V(\Omega)$,
\begin{equation*}
\begin{split}
\left.\frac{d}{d\varepsilon}\right|_{\varepsilon=0}
\mathcal R_{\omega,\lambda,\mu}(\Omega,v+\varepsilon u)
=\int_\Omega\bigl(v-\omega e_3\times x\bigr)\cdot u\,dx=\int_\Omega(v-v_0)\cdot u\,dx.
\end{split}
\end{equation*}
At a critical velocity, taking $u=v-v_0$ gives
$
\int_\Omega|v-v_0|^2\,dx=0,
$
and hence $v=v_0$.
Notice that $|v_0|^2=\omega^2r^2,$ therefore we get that
\begin{equation*}
\begin{split}
\mathcal R_{\omega,\lambda,\mu}(\Omega,v)
&=\frac{1}{2}\int_\Omega|v|^2\,dx
-\omega\int_\Omega(e_3\times x)\cdot v\,dx+A(M)-\lambda|\Omega|-\mu\cdot\int_\Omega x\,dx\\
&=\frac{1}{2}\int_\Omega
\left(|v|^2-2\omega(e_3\times x)\cdot v+\omega^2r^2\right)\,dx
+A(M)-\frac{\omega^2}{2}\int_\Omega r^2\,dx
-\lambda|\Omega|-\mu\cdot\int_\Omega x\,dx\\
&=\frac{1}{2}\int_\Omega
\left(|v|^2-2v_0\cdot v+|v_0|^2\right)\,dx
+\mathcal F_{\omega,\lambda,\mu}(\Omega)\\
&=\frac{1}{2}\int_\Omega|v-v_0|^2\,dx
+\mathcal F_{\omega,\lambda,\mu}(\Omega).
\end{split}
\end{equation*}
where
\begin{equation*}
\mathcal F_{\omega,\lambda,\mu}(\Omega)
=A(M)-\frac{\omega^2}{2}\int_\Omega r^2\,dx
-\lambda|\Omega|-\mu\cdot\int_\Omega x\,dx.
\end{equation*}

We next compute the first variation of $\mathcal F_{\omega,\lambda,\mu}(\Omega)$ under normal deformations of its boundary $M$. Let $\varphi\in C^\infty(M)$. For sufficiently small $|\varepsilon|$, choose a smooth family of diffeomorphisms $\Phi_\varepsilon:\mathbb R^3\to\mathbb R^3$ with $\Phi_0=\operatorname{Id}$ and
\begin{equation*}
\Phi_\varepsilon(x)=x+\varepsilon\varphi(x)\nu(x),
\quad x\in M.
\end{equation*}
Define the perturbed domain by
$
\Omega_\varepsilon:=\Phi_\varepsilon(\Omega).
$
Then $\Omega_0=\Omega$ and
$
\partial\Omega_\varepsilon
=\Phi_\varepsilon(M)
=\left\{
x+\varepsilon\varphi(x)\nu(x):x\in M
\right\}.
$
Writing $d\sigma_M$ for the surface area measure, the first
variation formulas with the inward normal shows that
\begin{equation*}
\begin{split}
\delta\mathcal F_{\omega,\lambda,\mu}(\varphi)
&=\left.\frac{d}{d\varepsilon}\right|_{\varepsilon=0}
\mathcal F_{\omega,\lambda,\mu}(\Omega_\varepsilon)\\
&=-\int_M H\varphi\,d\sigma_M
+\frac{\omega^2}{2}\int_M r^2\varphi\,d\sigma_M+\lambda\int_M\varphi\,d\sigma_M
+\mu\cdot\int_M x\varphi\,d\sigma_M\\
&=\int_M
\left(-H+\frac{\omega^2}{2}r^2+\lambda+\mu\cdot x\right)
\varphi\,d\sigma_M.
\end{split}
\end{equation*}
Therefore, the Euler--Lagrange equation for
$\mathcal F_{\omega,\lambda,\mu}$ is
$H=\frac{\omega^2}{2}r^2+\lambda+\mu\cdot x$.
The axisymmetry gives $\mu_1=\mu_2=0$.
Since $H-\frac{\omega^2}{2}r^2-\lambda$ is even in $x_3$
and $\mu_3x_3$ is odd, symmetry with respect to $x_3=0$
also gives $\mu_3=0$.
Consequently, let $a=\frac{\omega^2}{2}$ and $b=\lambda,$ the equation becomes that
\begin{equation*}
H=ar^2+b,
\end{equation*}

After that, we compute the second variation at the steady state $(\Omega,v_0)$. The linearized volume and centroid constraints are
\begin{equation*}
\int_M\varphi\,d\sigma_M=0,
\quad
\int_Mx_i\varphi\,d\sigma_M=0,
\quad i=1,2,3.
\end{equation*}
Let $\nabla_M$ denote the surface gradient. The second variation formulas for the normal variation above give
\begin{equation*}
\begin{split}
Q(\varphi)
&:=\delta^2\mathcal F_{\omega,\lambda,0}(\varphi,\varphi)\\
&=\int_M\left[
|\nabla_M\varphi|^2+(H^2-|A|^2)\varphi^2
\right]d\sigma_M-\frac{\omega^2}{2}\int_M
\left(Hr^2-\frac{\partial r^2}{\partial\nu}\right)
\varphi^2\,d\sigma_M
-\lambda\int_M H\varphi^2\,d\sigma_M\\
&=\int_M\left[
|\nabla_M\varphi|^2
-\left(|A|^2-\frac{\omega^2}{2}
\frac{\partial r^2}{\partial\nu}\right)\varphi^2
\right]d\sigma_M+\int_M
H\left(H-\frac{\omega^2}{2}r^2-\lambda\right)
\varphi^2\,d\sigma_M\\
&=\int_M\left[
|\nabla_M\varphi|^2
-\left(|A|^2-\omega^2r\frac{\partial r}{\partial\nu}\right)
\varphi^2
\right]d\sigma_M,
\end{split}
\end{equation*}
where the last equality holds by $H=\frac{\omega^2}{2}r^2+\lambda$.

Consider the velocity contribution.
For the domain variation $\Omega_\varepsilon$ above,
consider a family
$u^\varepsilon\in C^\infty(\overline{\Omega_\varepsilon};\mathbb R^3)$
such that $u^\varepsilon\circ\Phi_\varepsilon$ depends
smoothly on $\varepsilon$.
Define
\begin{equation*}
v^\varepsilon(y)=v_0(y)+\varepsilon u^\varepsilon(y),
\quad y\in\Omega_\varepsilon,
\end{equation*}
and require $v^\varepsilon\in\mathcal V(\Omega_\varepsilon)$.
At $\varepsilon=0$, we have
$
v^0=v_0+0\cdot u^0=v_0.
$
We write $u:=u^0$ for the velocity variation on $\Omega$.
The energy identity gives
\begin{equation*}
\begin{split}
\mathcal R_{\omega,\lambda,0}(\Omega_\varepsilon,v^\varepsilon)
&=\frac{1}{2}\int_{\Omega_\varepsilon}
|v^\varepsilon-v_0|^2\,dx
+\mathcal F_{\omega,\lambda,0}(\Omega_\varepsilon)\\
&=\frac{\varepsilon^2}{2}\int_{\Omega_\varepsilon}
|u^\varepsilon|^2\,dx
+\mathcal F_{\omega,\lambda,0}(\Omega_\varepsilon).
\end{split}
\end{equation*}
Differentiating twice, we obtain
\begin{equation*}
\begin{split}
\frac{d^2}{d\varepsilon^2}
\mathcal R_{\omega,\lambda,0}(\Omega_\varepsilon,v^\varepsilon)
=\int_{\Omega_\varepsilon}|u^\varepsilon|^2\,dx
+2\varepsilon\frac{d}{d\varepsilon}
\int_{\Omega_\varepsilon}|u^\varepsilon|^2\,dx+\frac{\varepsilon^2}{2}\frac{d^2}{d\varepsilon^2}
\int_{\Omega_\varepsilon}|u^\varepsilon|^2\,dx
+\frac{d^2}{d\varepsilon^2}
\mathcal F_{\omega,\lambda,0}(\Omega_\varepsilon).
\end{split}
\end{equation*}
For the smooth variation above, evaluating at $\varepsilon=0$
and using $\Omega_0=\Omega$ and $u^0=u$, we obtain
\begin{equation*}
\begin{split}
\mathcal E(u,\varphi)
:=\left.\frac{d^2}{d\varepsilon^2}\right|_{\varepsilon=0}
\mathcal R_{\omega,\lambda,0}(\Omega_\varepsilon,v^\varepsilon)=\int_\Omega|u|^2\,dx+Q(\varphi).
\end{split}
\end{equation*}

For the non-compact jet branch, write $\Sigma=\partial\Omega$. Let $D\Subset\Sigma$ be a relatively compact domain with smooth boundary. We impose only the volume constraint, set $\mu=0$, and keep the velocity equal to $v_0$. Following  \cite{doCarmo1984}, we say that $\Sigma$ is unstable if there exist such a domain $D$ and a volume-preserving variation supported in $D$ for which the second variation of the rotating energy is strictly negative. The energy variation is computed locally on the support of the variation.

Let $\varphi\in C_c^\infty(D)$ denote the normal component of the variation vector. The volume preserving condition gives
\begin{equation*}
\int_D\varphi\,d\sigma_\Sigma=0.
\end{equation*}
At an equilibrium satisfying
$H=\frac{\omega^2}{2}r^2+\lambda$, the preceding calculation
and integration by parts yield
\begin{equation*}
\begin{split}
\delta^2\mathcal R_{\omega,\lambda,0}(0,\varphi)
&=-\int_D\varphi\Delta_\Sigma\varphi\,d\sigma_\Sigma
-\int_D
\left(
|A|^2-\frac{\omega^2}{2}\partial_\nu r^2
\right)\varphi^2\,d\sigma_\Sigma\\
&=\int_D
\left[
|\nabla_\Sigma\varphi|^2
-\left(
|A|^2-2ar\frac{\partial r}{\partial\nu}
\right)\varphi^2
\right]\,d\sigma_\Sigma=Q_{\Sigma,a}[\varphi],
\end{split}
\end{equation*}
where $a=\frac{\omega^2}{2}$ and $\varphi$ is extended by zero outside $D$.

Conversely, every $\varphi\in C_c^\infty(D)$ with zero
integral can be realized as the normal component of
a volume-preserving variation supported in $D$;
see \cite{doCarmo1984}.
Thus, to prove instability, it suffices to find
$\varphi\in C_c^\infty(\Sigma)$ such that
\begin{equation*}
\int_\Sigma\varphi\,d\sigma_\Sigma=0,
\quad
Q_{\Sigma,a}[\varphi]<0.
\end{equation*}
\vspace{3mm}
\section{Equilibrium Branches and Energy Analysis}
\vspace{3mm}
\label{energy estimate}
\subsection{The rotating drops}
Let $\Omega_\omega$ be a rotating drop in the family
introduced in Section~\ref{introduction}.
Away from the poles, its boundary is parametrized by
\begin{equation*}
X(z,\theta)
=
\bigl(r^\omega(z)\cos\theta,
r^\omega(z)\sin\theta,z\bigr),
\end{equation*}
where $z_-^\omega<z<z_+^\omega$, $0\leq\theta<2\pi$,
and $r^\omega$ is a smooth positive function.
The two poles are $(0,0,z_-^\omega)$ and
$(0,0,z_+^\omega)$.
Since $\Omega_\omega$ is convex and symmetric with
respect to $z=0$, we have
\begin{equation*}
r^\omega(0)=r^\omega_{\max}
=\max_{z_-^\omega<z<z_+^\omega}r^\omega(z),
\quad
r_z^\omega(0)=0.
\end{equation*}
We suppress the dependence on $\omega$ in the notation
and write $r=r^\omega$ , $\Omega=\Omega_\omega$ and $\lambda=\lambda(\omega)$.
The inward unit normal is
\begin{equation*}
\nu
=
\frac{1}{\sqrt{1+r_z^2}}
\bigl(-\cos\theta,-\sin\theta,r_z\bigr).
\end{equation*}
Following the convention in \cite{CMCPACARD}, we set $X_{ij}=\partial_i\partial_jX$,
$A_{ij}=\langle X_{ij},\nu\rangle$ and
$H=\operatorname{tr}_gA$. A direct computation gives
\begin{equation*}
g=(1+r_z^2)\,dz^2+r^2\,d\theta^2,
\quad
H
=
-\frac{r_{zz}}{(1+r_z^2)^{3/2}}
+\frac{1}{r\sqrt{1+r_z^2}}.
\end{equation*}
Hence the prescribed mean curvature equation becomes
\begin{equation}
-\frac{r_{zz}}{(1+r_z^2)^{3/2}}
+\frac{1}{r\sqrt{1+r_z^2}}
=
\frac{\omega^2}{2}r^2+\lambda.
\label{ODE NORMAL}
\end{equation}
Since $r$ tends to zero at both poles, the integration constant
in the first integral vanishes, and
\begin{equation*}
\frac{r}{\sqrt{1+r_z^2}}
=
\frac{\lambda}{2}r^2+\frac{\omega^2}{8}r^4.
\end{equation*}
Following the isothermal parametrization in \cite{CMCPACARD},
write $z=k(s)$, where
$k:\mathbb R\to(z_-^\omega,z_+^\omega)$ is an increasing
diffeomorphism satisfying
$
k(0)=0,
\lim_{s\to\pm\infty}k(s)=z_\pm^\omega.
$
The isothermal condition is
$
(1+r_z^2)k_s^2=r^2,
$
where $r$ and $r_z$ are evaluated at $z=k(s)$.
Since $k_s>0$, the first integral gives
\begin{equation}
k_s
=
\frac{r}{\sqrt{1+r_z^2}}
=
\frac{\lambda}{2}r^2+\frac{\omega^2}{8}r^4.
\label{first integral}
\end{equation}
In these coordinates, we write $r(s)=r^\omega(k(s))$. Then
\begin{equation*}
X(s,\theta)
=
\bigl(r(s)\cos\theta,r(s)\sin\theta,k(s)\bigr),
\quad
g=r(s)^2(ds^2+d\theta^2),
\end{equation*}
and
$
\nu(s,\theta)
=
\frac1r
\bigl(-k_s\cos\theta,-k_s\sin\theta,r_s\bigr).
$
The azimuthal and meridional principal curvatures are, respectively,
\begin{equation*}
\kappa_1
=
\frac{\lambda}{2}+\frac{\omega^2}{8}r^2,
\quad
\kappa_2
=
H-\kappa_1
=
\frac{\lambda}{2}+\frac{3\omega^2}{8}r^2.
\end{equation*}
Identifying $\varphi$ with its expression in these coordinates,
the quadratic form $Q$ becomes
\begin{equation*}
Q(\varphi)
=
\int_{-\infty}^{+\infty}\int_0^{2\pi}
\left[
|\partial_s\varphi|^2
+
|\partial_\theta\varphi|^2
-
r^2
\left(
|A|^2-\omega^2r\frac{\partial r}{\partial\nu}
\right)\varphi^2
\right]
\,d\theta\,ds.
\end{equation*}
We first determine the small angular velocity expansion of the Lagrange multiplier.
\begin{lem}
\label{expansion lambda}
For the family $\widetilde{\mathcal F}$ of rotating drops
with prescribed volume $V=\frac{4\pi}{3}$, the constant
$\lambda(\omega)$ in \eqref{mean curvature} satisfies
\begin{equation*}
\lambda(\omega)
=
2-\frac{1}{3}\omega^2+O(\omega^4)
\end{equation*}
as $\omega\to0$.
Moreover, it also holds $r^\omega_{\max}\to1$ as $\omega\to0$.
\end{lem}
\begin{proof}
By the definition of rotating drops, $\lambda(\omega)\geq0$.
At the maximal radius, the first integral gives
$
\frac{\lambda(\omega)}{2}r^\omega_{\max}
+
\frac{\omega^2}{8}(r^\omega_{\max})^3
=
1.
$
Thus, for $0\leq r\leq r^\omega_{\max}$,
\begin{equation*}
\begin{split}
\frac{\lambda(\omega)}{2}r+\frac{\omega^2}{8}r^3
\geq
\left(
\frac{\lambda(\omega)}{2}r^\omega_{\max}
+
\frac{\omega^2}{8}(r^\omega_{\max})^3
\right)
\left(\frac{r}{r^\omega_{\max}}\right)^3
=
\left(\frac{r}{r^\omega_{\max}}\right)^3.
\end{split}
\end{equation*}
Using the first integral on the two symmetric monotone halves
of the profile and the monotonicity of
$\frac{x}{\sqrt{1-x^2}}$ on $[0,1)$, we obtain
\begin{equation*}
\begin{split}
\frac{4\pi}{3}
&=
2\pi\int_0^{r^\omega_{\max}}
\frac{
r^2\left(\frac{\lambda(\omega)}{2}r+\frac{\omega^2}{8}r^3\right)
}{
\sqrt{
1-\left(\frac{\lambda(\omega)}{2}r+\frac{\omega^2}{8}r^3\right)^2
}
}\,dr
\\&\geq
2\pi\int_0^{r^\omega_{\max}}
\frac{r^5}{\sqrt{(r^\omega_{\max})^6-r^6}}\,dr
=
\frac{2\pi}{3}(r^\omega_{\max})^3.
\end{split}
\end{equation*}
Hence $r^\omega_{\max}\leq2^{1/3}$, and
\begin{equation*}
\lambda(\omega)
=
\frac{2}{r^\omega_{\max}}
-
\frac{\omega^2}{4}(r^\omega_{\max})^2
\geq
2^{2/3}\left(1-\frac{\omega^2}{4}\right).
\end{equation*}
Rescale the surface by $\lambda/2$, setting
$
\tilde X=\frac{\lambda}{2}X,
\tilde z=\frac{\lambda}{2}z,
\tilde r=\frac{\lambda}{2}r,
$
and define $\tilde\omega$ by
$
\omega^2=\frac{\lambda^3}{8}\tilde\omega^2.
$
The uniform lower bound for $\lambda$ gives
$
\tilde\omega^2
=
\frac{8\omega^2}{\lambda^3}
=
O(\omega^2).
$
Thus $\tilde\omega\to0$ as $\omega\to0$.
Since mean curvature scales inversely under homotheties,
the rescaled surface satisfies
\begin{equation}
\tilde H
=
\frac{2}{\lambda}H
=
\frac12\tilde\omega^2\tilde r^2+2.
\label{scaling mean curvature}
\end{equation}
If $\tilde V$ denotes its enclosed volume, then
\begin{equation*}
\tilde V=\frac{\lambda^3}{8}V,
\quad
\lambda=2\left(\frac{\tilde V}{V}\right)^{1/3}.
\end{equation*}
It therefore suffices to expand $\tilde V$. The first integral of \eqref{scaling mean curvature} is
$
\frac{\tilde r}{\sqrt{1+\tilde r_{\tilde z}^2}}
=
\tilde r^2+\frac{\tilde\omega^2}{8}\tilde r^4.
$
At the maximal radius, $\tilde r_{\tilde z}=0$, so
\begin{equation}
\tilde r_{\max}^2
+\frac{\tilde\omega^2}{8}\tilde r_{\max}^4
=
\tilde r_{\max}.
\label{r tilde first integral}
\end{equation}
Since $\tilde r_{\max}>0$, division by $\tilde r_{\max}$
gives $0<\tilde r_{\max}\leq1$ and
\begin{equation*}
0\leq1-\tilde r_{\max}
=
\frac{\tilde\omega^2}{8}\tilde r_{\max}^3
\leq
\frac{\tilde\omega^2}{8}.
\end{equation*}
Hence $\tilde r_{\max}\to1$ as $\tilde\omega\to0$. Set
$
g_{\tilde\omega}(\tilde r)
=
\tilde r+\frac{\tilde\omega^2}{8}\tilde r^3.
$
By symmetry and the first integral,
\begin{equation*}
\tilde V
=
2\pi\int_0^{\tilde r_{\max}}
\frac{\tilde r^2g_{\tilde\omega}(\tilde r)}
{\sqrt{1-g_{\tilde\omega}(\tilde r)^2}}
\,d\tilde r.
\end{equation*}
Since $g_{\tilde\omega}(0)=0$,
$g_{\tilde\omega}(\tilde r_{\max})=1$, and
$
\partial_{\tilde r}g_{\tilde\omega}(\tilde r)
=
1+\frac38\tilde\omega^2\tilde r^2
\geq1,
$
the map $g_{\tilde\omega}$ sends
$[0,\tilde r_{\max}]$ diffeomorphically onto $[0,1]$. Set $u=g_{\tilde\omega}(\tilde r)$, and let
$\tilde r(u,\tilde\omega)$ denote its inverse. It satisfies
$
\tilde r(u,\tilde\omega)
+
\frac{\tilde\omega^2}{8}\tilde r(u,\tilde\omega)^3
=
u.
$
Consequently, $0\leq\tilde r(u,\tilde\omega)\leq u\leq1$, and
\begin{equation*}
0\leq u-\tilde r(u,\tilde\omega)
=
\frac{\tilde\omega^2}{8}\tilde r(u,\tilde\omega)^3
\leq
\frac{\tilde\omega^2}{8}.
\end{equation*}
Moreover,
\begin{equation*}
\begin{split}
0
&\leq
\tilde r(u,\tilde\omega)-u+\frac18u^3\tilde\omega^2
=
\frac{\tilde\omega^2}{8}
\left(u^3-\tilde r(u,\tilde\omega)^3\right)\\
&\leq
\frac{3\tilde\omega^2}{8}
\left(u-\tilde r(u,\tilde\omega)\right)
\leq
\frac{3}{64}\tilde\omega^4.
\end{split}
\end{equation*}
This proves
$
\tilde r(u,\tilde\omega)
=
u-\frac18u^3\tilde\omega^2+O(\tilde\omega^4),
$
with a remainder uniform for $u\in[0,1]$. Squaring gives
\begin{equation*}
\tilde r(u,\tilde\omega)^2
=
u^2-\frac14u^4\tilde\omega^2+O(\tilde\omega^4),
\end{equation*}
again uniformly for $u\in[0,1]$. For the denominator, the bound
$0\leq\tilde r(u,\tilde\omega)\leq1$ gives
\begin{equation*}
\begin{split}
0
&\leq
\frac{1}{1+\frac38\tilde\omega^2\tilde r(u,\tilde\omega)^2}
-1+\frac38\tilde\omega^2\tilde r(u,\tilde\omega)^2\\
&=
\frac{
\left(\frac38\tilde\omega^2\tilde r(u,\tilde\omega)^2\right)^2
}{
1+\frac38\tilde\omega^2\tilde r(u,\tilde\omega)^2
}
\leq
\frac{9}{64}\tilde\omega^4.
\end{split}
\end{equation*}
Combining this estimate with the expansion of
$\tilde r(u,\tilde\omega)^2$, we obtain
\begin{equation*}
\frac{1}{1+\frac38\tilde\omega^2\tilde r(u,\tilde\omega)^2}
=
1-\frac38u^2\tilde\omega^2+O(\tilde\omega^4),
\end{equation*}
uniformly for $u\in[0,1]$. Multiplying the two expansions yields
\begin{equation*}
\frac{\tilde r(u,\tilde\omega)^2u}
{1+\frac38\tilde\omega^2\tilde r(u,\tilde\omega)^2}
=
u^3-\frac58u^5\tilde\omega^2+O(\tilde\omega^4),
\end{equation*}
with a remainder uniform for $u\in[0,1]$.Changing variables $u=g_{\tilde\omega}(\tilde r)$, we obtain
\begin{equation*}
\begin{split}
\tilde V
&=2\pi\int_0^1
\frac{1}{\sqrt{1-u^2}}
\frac{\tilde r(u,\tilde\omega)^2u}
{1+\frac38\tilde\omega^2\tilde r(u,\tilde\omega)^2}
\,du\\
&=2\pi\int_0^1
\frac{u^3-\frac58u^5\tilde\omega^2}
{\sqrt{1-u^2}}\,du
+O(\tilde\omega^4)\\
&=2\pi\left(
\frac23-\frac58\cdot\frac{8}{15}\tilde\omega^2
\right)+O(\tilde\omega^4)\\
&=\frac{4\pi}{3}
-\frac{2\pi}{3}\tilde\omega^2
+O(\tilde\omega^4).
\end{split}
\end{equation*}
Consequently,
\begin{equation*}
\lambda
=
2\left(\frac{\tilde V}{V}\right)^{1/3}
=
2-\frac13\tilde\omega^2+O(\tilde\omega^4).
\end{equation*}
Finally, notice that
$
\omega^2
=
\frac{\tilde V}{V}\tilde\omega^2
=
\tilde\omega^2+O(\tilde\omega^4).
$
Since $\tilde\omega^2=O(\omega^2)$, this implies
$\tilde\omega^2=\omega^2+O(\omega^4)$. Then we have
\begin{equation*}
\lambda(\omega)
=
2-\frac13\omega^2+O(\omega^4).
\end{equation*}
Moreover,
$
r^\omega_{\max}
=
\frac{2}{\lambda(\omega)}\tilde r_{\max}
\to1.
$
This proves the lemma.
\end{proof}
To study the asymptotic behaviour of the profile, we need this ODE lemma, see \cite[Theorem~2.8]{Teschl2012}
\begin{lem} \label{ODE LEMMA}
Let $U \subset \mathbb{R} \times \mathbb{R}^n$ be an open set and
$f,g \in C\left(U;\mathbb{R}^n\right)$. Suppose that for any $(t,u),(t,v)\in U$, there are two uniform constants $K>0$ and $M\geq0$ such that
\begin{equation*}
|f(t,u)-f(t,v)|\leq K|u-v|,
\quad
|f(t,u)-g(t,u)|\leq M
\end{equation*}
Then, if $x(t)$ and $y(t)$ are two solutions of
\begin{equation*}
\begin{cases}
x' = f(t,x), \\
x(0) = x_0,
\end{cases}
\quad
\text{and}
\quad
\begin{cases}
y' = g(t,y), \\
y(0) = y_0,
\end{cases}
\end{equation*}
we have
\begin{equation*}
|x(t)-y(t)| 
\le |x_0-y_0| e^{K|t|}
+ \frac{M}{K}\left(e^{K|t|}-1\right).
\end{equation*}
\end{lem}
\begin{lem}
\label{ODE CONVERGENCE}
There exist constants $\omega_3>0$ and $C>0$ such that,
for every rotating drop
$\Omega_\omega\in\widetilde{\mathcal F}$ with
$0<\omega<\omega_3$, it holds
\begin{equation*}
|r^\omega(s)-r^0(s)|
\leq
|r^\omega_{\max}-r^0_{\max}|e^{C|s|}
+
\frac{M_\omega}{C}\left(e^{C|s|}-1\right)
\end{equation*}
for all $s\in\mathbb R$, where $M_\omega\geq0$ and
$M_\omega\to0$ as $\omega\to0$. Consequently, for every fixed $T>0$, we have
\begin{equation*}
r^\omega(s)\longrightarrow r^0(s)=\operatorname{sech}s
\end{equation*}
uniformly on $[-T,T]$ as $\omega\to0$.
\end{lem}

\begin{proof}
Let $X_\omega(s)=(r^\omega(s),p^\omega(s))$, where
$p^\omega(s)=r^\omega_s(s)$. We write $r=r^\omega$.
Define
\begin{equation*}
f_\omega(r)
=
\frac{\lambda}{2}r^2+\frac{\omega^2}{8}r^4,
\quad
g_\omega(r)=r^2-f_\omega^2(r).
\end{equation*}
Notice that
$
r_s^2+k_s^2=r^2,
$
$
k_s=\frac{\lambda}{2}r^2+\frac{\omega^2}{8}r^4.
$
Then we have
\begin{equation*}
\begin{split}
r_{ss}
&=
\frac12g_\omega'(r)
=
r-\frac12\lambda(\omega)^2r^3
-\frac38\lambda(\omega)\omega^2r^5
-\frac{\omega^4}{16}r^7,\\
|r_s|&\leq r.
\end{split}
\end{equation*}
Therefore the ODE system becomes
\begin{equation*}
\begin{split}
X_\omega'(s)=F_\omega(X_\omega(s)),
F_\omega(X_\omega(s))
=
\left(p,\frac12g_\omega'(r^\omega)\right).
\end{split}
\end{equation*}
By Lemma \ref{expansion lambda}, we can choose a constant
$\omega_3$ such that when $\omega<\omega_3$, we have
$r\leq r_{\max}\leq2$ and $1\leq\lambda\leq3$.
We also get that $|p|=|r_s|\leq r\leq2$.
So we can define
\begin{equation*}
U
=
\{(s,r,p)\in\mathbb R\times\mathbb R^2:
0\leq r\leq2,\ |p|\leq2\}.
\end{equation*}
Therefore
\begin{equation*}
\begin{aligned}
M=M_\omega
=
\sup_{(s,r,p)\in U}
|F_\omega(r,p)-F_0(r,p)|
=
\frac12\sup_{0\leq r\leq2}
|g_\omega'(r)-g_0'(r)|\leq
C\left(|\lambda-2|+\omega^2\right),
\end{aligned}
\end{equation*}
where $C$ is a uniform constant. Then $M\to0$ as $\omega\to0$.
For $\omega=0$, $F_0(r,p)=(p,r-2r^3)$, and
\begin{equation*}
DF_0(r,p)
=
\begin{pmatrix}
0 & 1\\
1-6r^2 & 0
\end{pmatrix}.
\end{equation*}
Since the rectangle $[0,2]\times[-2,2]$ is convex, we may take
\begin{equation*}
K
:=
\sup_{\substack{0\leq r\leq2\\ |p|\leq2}}
\|DF_0(r,p)\|
\leq C
\end{equation*}
as a uniform Lipschitz constant for $F_0$ on this rectangle.
Using Lemma \ref{ODE LEMMA} for $X_\omega$ and $X_0$, we get
\begin{equation*}
|r^\omega(s)-r^0(s)|
\leq
|r^\omega_{\max}-r^0_{\max}|e^{C|s|}
+
\frac{M}{C}(e^{C|s|}-1).
\end{equation*}
Since $r^\omega_{\max}\to r^0_{\max}$ and $M_\omega\to0$,
the same estimate gives uniform convergence on every fixed
interval $[-T,T]$.
\end{proof}
Lemma \ref{ODE CONVERGENCE} gives uniform convergence on
every fixed bounded interval. We next establish an exponential
decay estimate with constants independent of $\omega$.
\begin{lem}
\label{exponential decay}
There exist constants $\omega_4>0$ and $C,c>0$ such that,
for every rotating drop
$\Omega_\omega\in\widetilde{\mathcal F}$ with
$0<\omega<\omega_4$,
\begin{equation*}
r^\omega(s)\leq Ce^{-c|s|}
\end{equation*}
for all $|s|>32$, where $C$ and $c$ are independent
of $\omega$.
\end{lem}
\begin{proof}
We write $r=r^\omega$. It suffices to consider $s>0$.
By Lemma \ref{expansion lambda}, we may choose $\omega_4>0$
such that
\begin{equation*}
\lambda\geq1,
\quad
\frac34\leq r_{\max}\leq2
\end{equation*}
for $0<\omega<\omega_4$.
Define
\begin{equation*}
g(r)=\frac{\lambda}{2}r+\frac{\omega^2}{8}r^3,
\quad
f(r)=1-g(r)^2.
\end{equation*}
The first integral gives $g(r_{\max})=1$.
Since $g$ is strictly increasing, $0<g(r)<1$ for
$0<r<r_{\max}$. Hence
\begin{equation*}
\begin{aligned}
f(r)
&=(1-g(r))(1+g(r))\geq g(r_{\max})-g(r)\\
&\geq\frac{\lambda}{2}(r_{\max}-r)=\frac{\lambda}{2(r_{\max}+r)}
   (r_{\max}^2-r^2)\\
&\geq\frac{\lambda}{8r_{\max}}(r_{\max}^2-r^2)
\geq\frac18(r_{\max}^2-r^2).
\end{aligned}
\end{equation*}
Moreover,
\begin{equation*}
r_s^2=r^2-k_s^2=r^2(1-g(r)^2)=r^2f(r).
\end{equation*}
Since the profile is strictly decreasing for $s>0$,
we have $r_s=-r\sqrt{f(r)}$.
Writing $s=s(r)$ for the inverse profile, we obtain
\begin{equation*}
s(r)
=
\int_r^{r_{\max}}\frac{dx}{x\sqrt{f(x)}}
\leq
2\sqrt2\int_r^{r_{\max}}
\frac{dx}{x\sqrt{r_{\max}^2-x^2}}.
\end{equation*}
Fix $r^0=1/4$ and let $S_0=s(r^0)$. Then
\begin{equation*}
\begin{aligned}
S_0
&\leq
2\sqrt2\int_{1/4}^{r_{\max}}
\frac{dx}{x\sqrt{r_{\max}^2-x^2}}\\
&\leq
8\sqrt2\int_{1/4}^{r_{\max}}
\frac{dx}{\sqrt{r_{\max}^2-x^2}}
\leq4\sqrt2\pi<32.
\end{aligned}
\end{equation*}
For $s\geq S_0$, monotonicity gives
$r(s)\leq r(S_0)=1/4$, and therefore
\begin{equation*}
f(r(s))
\geq
\frac18\bigl(r_{\max}^2-r(s)^2\bigr)
\geq
\frac18\left[
\left(\frac34\right)^2-\left(\frac14\right)^2
\right]
=
\frac1{16}.
\end{equation*}
Consequently,
\begin{equation*}
r_s=-r\sqrt{f(r)}\leq-\frac14r
\quad\text{for }s\geq S_0.
\end{equation*}
Integrating from $S_0$ to $s$ yields
\begin{equation*}
\ln\frac{r(s)}{r(S_0)}
\leq
-\frac14(s-S_0)
\leq
-\frac14(s-32).
\end{equation*}
Thus, for $s>32$,
\begin{equation*}
r(s)
\leq
\frac14e^{-(s-32)/4}
=
\frac{e^8}{4}e^{-s/4}.
\end{equation*}
The estimate for $s<-32$ follows by evenness.
Hence we may take $C=e^8/4$ and $c=1/4$,
independently of $\omega$.
\end{proof}
Using Lemma \ref{ODE CONVERGENCE} and Lemma \ref{exponential decay}, we get the following lemma.
\begin{lem}
For the rotating drops
$\Omega_\omega\in\widetilde{\mathcal F}$, we have
\begin{equation*}
\int_{-\infty}^{\infty}
|r^\omega(s)-r^0(s)|^2\,ds\longrightarrow0,\quad \operatorname{}{as}\ \ \omega\to 0.
\end{equation*}

\end{lem}

\begin{proof}
Let
\begin{equation*}
I
=
\int_{-\infty}^{\infty}
|r^\omega(s)-r^0(s)|^2\,ds.
\end{equation*}
For $T>32$, decompose
\begin{equation*}
I
=
I_1+I_2,
\end{equation*}
where
$
I_1
=
\int_{-T}^{T}
|r^\omega(s)-r^0(s)|^2\,ds
$
and
$
I_2
=
\int_{|s|>T}
|r^\omega(s)-r^0(s)|^2\,ds.
$
Fix any small $\varepsilon>0$. By Lemma \ref{exponential decay}, and since
$r^0(s)=\operatorname{sech}s$, we may choose $T>32$ sufficiently large such that
\begin{equation*}
\begin{split}
I_2
&\leq
2\int_{|s|>T}|r^\omega(s)|^2\,ds
+
2\int_{|s|>T}|r^0(s)|^2\,ds
\\
&\leq
\int_{|s|>T}Ce^{-2c|s|}\,ds
+
\int_{|s|>T}Ce^{-2|s|}\,ds
<
\frac{\varepsilon}{2}.
\end{split}
\end{equation*}
For this fixed $T$, Lemma \ref{ODE CONVERGENCE} gives
$r^\omega\to r^0$ uniformly on $[-T,T]$. Hence, for $\omega$ sufficiently small,
\begin{equation*}
I_1
=
\int_{-T}^{T}
|r^\omega(s)-r^0(s)|^2\,ds
<
\frac{\varepsilon}{2}.
\end{equation*}
Therefore $I<\varepsilon$ for $\omega$ sufficiently small, and the claim follows.
\end{proof}
\subsection{Energy coercivity of the rotating drops}

We now establish coercivity of $Q$ under the volume and centroid constraints for the rotating drops with sufficiently small angular velocities. 

\begin{lem}
For every rotating drop $\Omega_\omega\in\widetilde{\mathcal F}$, the potential term in \eqref{compact_Q} is given by
\begin{equation}
|A|^2-\omega^2r\frac{\partial r}{\partial\nu}
=
\frac{\lambda^2}{2}
+\lambda\omega^2r^2
+\frac{9}{32}\omega^4r^4.
\end{equation}
\end{lem}

\begin{proof}
Using the inward normal and the first integral, we obtain
\begin{equation*}
r\frac{\partial r}{\partial\nu}
=-k_s
=-\frac{\lambda}{2}r^2-\frac{\omega^2}{8}r^4.
\end{equation*}
Moreover, the principal curvature formulas give
\begin{equation*}
|A|^2
=\kappa_1^2+\kappa_2^2
=\frac{\lambda^2}{2}
+\frac{\lambda\omega^2}{2}r^2
+\frac{5}{32}\omega^4r^4.
\end{equation*}
Combining these identities proves the formula.
\end{proof}

We use the real orthonormal eigenfunctions of $-\partial_\theta^2$
on the circle:
\begin{equation*}
\chi_j(\theta)
=
\begin{cases}
\dfrac{1}{\sqrt{\pi}}\cos(j\theta), & j>0,\\[1mm]
\dfrac{1}{\sqrt{\pi}}\sin(|j|\theta), & j<0,\\[1mm]
\dfrac{1}{\sqrt{2\pi}}, & j=0.
\end{cases}
\end{equation*}
For a real-valued $\varphi\in H^1(M)$, define that
$
\varphi(s,\theta)
=\sum_{j\in\mathbb Z}\varphi_j(s)\chi_j(\theta)
$
and
$
\varphi_j(s)
=\int_0^{2\pi}\varphi(s,\theta)\chi_j(\theta)\,d\theta.
$
Orthogonality gives
\begin{equation*}
Q(\varphi)=\sum_{j\in\mathbb Z}Q_j(\varphi_j),
\end{equation*}
where
\begin{equation}
\label{mode decomposition}
Q_j(\varphi_j)
=
\int_{\mathbb R}
\left[
|\varphi_j'(s)|^2
+
\left(
j^2-\frac{\lambda^2}{2}r(s)^2
-\lambda\omega^2r(s)^4
-\frac{9}{32}\omega^4r(s)^6
\right)\varphi_j(s)^2
\right]\,ds.
\end{equation}
For $j\ne0$, the corresponding one-dimensional form domain is
$H^1(\mathbb R)$. We denote by $Q_j^0$ the corresponding quadratic form at
$\omega=0$. Since $\lambda(0)=2$ and
$r^0(s)=\operatorname{sech}s$, we have
\begin{equation*}
Q_j^0(\varphi)
=
\int_{-\infty}^{+\infty}
\left(
|\varphi'(s)|^2
+
\left(j^2-2\operatorname{sech}^2s\right)\varphi(s)^2
\right)\,ds.
\end{equation*}
The zero mode will be treated in its natural
weighted form domain below. The volume and centroid constraints become
\begin{equation*}
\int_{\mathbb R}r(s)^2\varphi_0(s)\,ds=0,
\quad
\int_{\mathbb R}r(s)^2k(s)\varphi_0(s)\,ds=0,
\end{equation*}
and
\begin{equation*}
\int_{\mathbb R}r(s)^3\varphi_1(s)\,ds=0,
\quad
\int_{\mathbb R}r(s)^3\varphi_{-1}(s)\,ds=0.
\end{equation*}
Since $Q_j$ depends only on $j^2$, the modes $j$ and $-j$ are
equivalent, and it suffices to consider $j\geq0$.
We first treat $j\geq2$, for which Theorem \ref{expansion lambda}
gives the following uniform estimate.

\begin{thm}
\label{remark j geq 2}
For any $\varphi\in H^1(\mathbb R)$, there exist constants $\omega_0>0$ and $C>0$ such that for every $j\geq2$, and and $0<\omega<\omega_0$, the energy estimates holds
\begin{equation}
Q_j^\omega(\varphi)\geq C\|\varphi\|_{L^2(\mathbb R)}^2.
\end{equation}
\end{thm}

\begin{proof}
By Theorem \ref{expansion lambda}, $\lambda(\omega)\to2$ and
$r^\omega_{\max}\to1$ as $\omega\to0$.
Since $r(s)\leq r^\omega_{\max}$, we may choose $\omega_0>0$
such that $\lambda>0$ and
\begin{equation*}
\frac{\lambda^2}{2}r(s)^2
+\lambda\omega^2r(s)^4
+\frac{9}{32}\omega^4r(s)^6
\leq3,
\end{equation*}
for all $s\in\mathbb R$, whenever $0<\omega<\omega_0$. For every $j\geq2$, it follows that
\begin{equation*}
Q_j(\varphi)
\geq
\int_{\mathbb R}
\left(|\varphi'|^2+(j^2-3)\varphi^2\right)\,ds
\geq
\|\varphi\|_{L^2(\mathbb R)}^2.
\end{equation*}
Thus we may take $C=1$.
\end{proof}
We next turn to the case $j=1$.
We first establish a constrained spectral gap for the $j=1$ mode
at $\omega=0$.
\begin{lem}
\label{sphere j=1 spectrum}

There exists a constant $C>0$ such that, for every
$\varphi\in H^1(\mathbb R)$ satisfying
\begin{equation}
\int_{\mathbb R}\operatorname{sech}^3s\,\varphi(s)\,ds=0,
\end{equation}
we have
\begin{equation}
Q_1^0(\varphi)\geq C\|\varphi\|_2^2.
\end{equation}
\end{lem}
\begin{proof}
Let $A=\frac{d}{ds}+\tanh s$. Integration by parts and density
give, for every $\varphi\in H^1(\mathbb R)$,
\begin{equation*}
Q_1^0(\varphi)=\|A\varphi\|_2^2\geq0.
\end{equation*}
Suppose that the conclusion fails. Then there exists a sequence
$\varphi_n\in H^1(\mathbb R)$ satisfying the constraint, with
$\|\varphi_n\|_2=1$ and $Q_1^0(\varphi_n)\to0$.
Since
\begin{equation*}
\begin{split}
\|\varphi_n'\|_2^2
=Q_1^0(\varphi_n)-1
+2\int_{\mathbb R}\operatorname{sech}^2s\,\varphi_n(s)^2\,ds
\leq Q_1^0(\varphi_n)+1,
\end{split}
\end{equation*}
the sequence is bounded in $H^1(\mathbb R)$.
By weak compactness and the Rellich theorem, after passing to
a subsequence, $\varphi_n\rightharpoonup\varphi$ in
$H^1(\mathbb R)$ and $\varphi_n\to\varphi$ in $L^2(-T,T)$
for every $T>0$.The map $A:H^1(\mathbb R)\to L^2(\mathbb R)$ is bounded and
linear. Hence $A\varphi_n\rightharpoonup A\varphi$ in
$L^2(\mathbb R)$. On the other hand,
\begin{equation*}
\|A\varphi_n\|_2^2=Q_1^0(\varphi_n)\to0.
\end{equation*}
Uniqueness of the weak limit therefore gives $A\varphi=0$. Since $\varphi$ is locally absolutely continuous,
\begin{equation*}
\bigl(\varphi(s)\cosh s\bigr)'
=\cosh s\bigl(\varphi'(s)+\tanh s\,\varphi(s)\bigr)
=0.
\end{equation*}
Thus $\varphi(s)=a\operatorname{sech}s$ for some constant $a$. Since $\operatorname{sech}^3s\in L^2(\mathbb R)$, weak
$L^2$ convergence allows us to pass to the limit in the
constraint
\begin{equation*}
\begin{split}
0
=\lim_{n\to\infty}
\int_{\mathbb R}\operatorname{sech}^3s\,\varphi_n(s)\,ds
=\int_{\mathbb R}\operatorname{sech}^3s\,\varphi(s)\,ds
=a\int_{\mathbb R}\operatorname{sech}^4s\,ds.
\end{split}
\end{equation*}
The last integral is strictly positive, so $a=0$ and
$\varphi=0$. To control the weighted integral, fix $T>0$, using $\|\varphi_n\|_2=1$, we obtain
\begin{equation*}
\begin{split}
Q_1^0(\varphi_n)
&=\|\varphi_n'\|_2^2+1
-2\int_{\mathbb R}\operatorname{sech}^2s\,\varphi_n(s)^2\,ds\\
&\geq1-2\int_{-T}^{T}\varphi_n(s)^2\,ds
-2\operatorname{sech}^2T
\int_{|s|>T}\varphi_n(s)^2\,ds\\
&\geq1-2\|\varphi_n\|_{L^2(-T,T)}^2
-2\operatorname{sech}^2T.
\end{split}
\end{equation*}
Since $\varphi_n\to0$ in $L^2(-T,T)$ and
$Q_1^0(\varphi_n)\to0$, letting $n\to\infty$ gives
$0\geq1-2\operatorname{sech}^2T$.
Letting $T\to\infty$ yields a contradiction.
\end{proof}
To estimate the perturbation of the potential terms, we first recall the following one-dimensional Sobolev inequalities.
\begin{lem}
For every $u\in H^1(\mathbb R)$, it holds that
\begin{equation*}
\|u\|_\infty^2\leq2\|u\|_2\|u'\|_2\quad\operatorname{and}\quad
\|u\|_4^4\leq2\|u\|_2^3\|u'\|_2.
\end{equation*}
\end{lem}

\begin{proof}
For $u\in C_c^\infty(\mathbb R)$,
\begin{equation*}
\begin{split}
|u(s)|^2
=\int_{-\infty}^s\frac{d}{dt}|u(t)|^2\,dt\leq2\int_{\mathbb R}|u(t)||u'(t)|\,dt
\leq2\|u\|_2\|u'\|_2.
\end{split}
\end{equation*}
Taking the supremum over $s\in\mathbb R$ gives the first
inequality for $u\in C_c^\infty(\mathbb R)$. The case $u\in H^1(\mathbb R)$ follows by density. The second inequality follows from
\begin{equation*}
\|u\|_4^4
=\int_{\mathbb R}|u|^4\,ds
\leq\|u\|_\infty^2\|u\|_2^2
\leq2\|u\|_2^3\|u'\|_2.
\end{equation*}
\end{proof}

\begin{lem}
\label{potential j=1}
Define that 
\begin{equation*}
V(s)
=
1-\frac{\lambda^2}{2}r(s)^2
-\lambda\omega^2r(s)^4
-\frac{9}{32}\omega^4r(s)^6,
\end{equation*}
and $V^0(s)=1-2\operatorname{sech}^2s$. There exist a constant $\omega_5>0$ such that for every $0<\omega<\omega_5$ and $\eta\in H^1(\mathbb R)$, we have
\begin{equation}
\left|\int_{\mathbb R}(V-V^0)\eta^2\,ds\right|
\leq
\alpha_1(\omega)\|\eta\|_2^2
+\alpha_2(\omega)\|\eta'\|_2^2,
\end{equation}
where $\alpha_1,\alpha_2$ are nonnegative functions satisfying $\alpha_1(\omega),\alpha_2(\omega)\to0$ uniformly as $\omega\to0$
\end{lem}

\begin{proof}
By Lemma \ref{expansion lambda}, we may choose
$0<\omega_5\leq1$ such that $1\leq\lambda\leq2$ and $r\leq2$
whenever $0<\omega<\omega_5$.
Recall that $r^0(s)=\operatorname{sech}s$. We have
\begin{equation*}
\left|\int_{\mathbb R}(V-V^0)\eta^2\,ds\right|
\leq I+II+III,
\end{equation*}
where
\begin{equation*}
I=\frac{\lambda^2}{2}
\int_{\mathbb R}|r^2-(r^0)^2|\eta^2\,ds,
\end{equation*}
\begin{equation*}
II=\lambda\omega^2\int_{\mathbb R}r^4\eta^2\,ds
+\frac{9}{32}\omega^4\int_{\mathbb R}r^6\eta^2\,ds,
\end{equation*}
and
\begin{equation*}
III=\left|\frac{\lambda^2}{2}-2\right|
\int_{\mathbb R}(r^0)^2\eta^2\,ds.
\end{equation*}
By H\"older's inequality, the preceding interpolation estimate,
and Young's inequality,
\begin{equation*}
\begin{split}
I
&\leq C\|r-r^0\|_2\|\eta\|_4^2\\
&\leq C\|r-r^0\|_2
\|\eta'\|_2^{1/2}\|\eta\|_2^{3/2}\\
&\leq C\|r-r^0\|_2
\left(\|\eta'\|_2^2+\|\eta\|_2^2\right).
\end{split}
\end{equation*}
The remaining terms satisfy
\begin{equation*}
II\leq C\omega^2\|\eta\|_2^2,
\end{equation*}
and
\begin{equation*}
III\leq C|\lambda-2|\|\eta\|_2^2,
\end{equation*}
where $C$ is independent of $\omega$ and $\eta$.
Thus we may take
\begin{equation*}
\alpha_1(\omega)
=C\left(\|r-r^0\|_2+\omega^2+|\lambda-2|\right),
\end{equation*}
and
\begin{equation*}
\alpha_2(\omega)=C\|r-r^0\|_2.
\end{equation*}
By dominated convergence theorem, Lemma \ref{ODE CONVERGENCE} and Lemma \ref{exponential decay}
imply that $\|r-r^0\|_2\to0$ .
Together with $\lambda\to2$, this proves the lemma.
\end{proof}
\begin{thm}
\label{Stability j=1}
Let $r^0(s)=\operatorname{sech}s$ and define
\begin{equation}
M_\omega
=\left\{\varphi\in H^1(\mathbb R):
\int_{\mathbb R}\varphi r^3\,ds=0\right\},
\end{equation}
and
\begin{equation}
M_0
=\left\{\varphi\in H^1(\mathbb R):
\int_{\mathbb R}\varphi \left(r^0\right)^3\,ds=0\right\}.
\end{equation}
Then, there exist constants $\omega_6>0$ and $C>0$ such that
for every $0<\omega<\omega_6$ and $\varphi\in M_\omega$, it holds,
\begin{equation}
Q_1(\varphi)\geq C\|\varphi\|_2^2.
\end{equation}
\end{thm}

\begin{proof}
Let $c_0>0$ be the constant in Lemma
\ref{sphere j=1 spectrum}. For $\varphi\in M_\omega$, define
$\phi=\varphi-\alpha r^0$, where
\begin{equation*}
\alpha=\frac34\int_{\mathbb R}\varphi \left(r^0\right)^3\,ds.
\end{equation*}
Since $\int_{\mathbb R}\left(r^0\right)^4\,ds=4/3$, we have $\phi\in M_0$.
Using $\varphi\in M_\omega$ and the uniform bound on $r$,
we obtain
\begin{equation*}
\begin{split}
|\alpha|
&=\frac34\left|\int_{\mathbb R}
\varphi(\left(r^0\right)^3-r^3)\,ds\right|\\
&\leq C\|r-r^0\|_2\|\varphi\|_2.
\end{split}
\end{equation*}
Since $\|r-r^0\|_2\to0$ as $\omega\to0$, for sufficiently
small $\omega$ we have
\begin{equation*}
\|\phi\|_2
\geq\|\varphi\|_2-|\alpha|\|r^0\|_2
\geq\frac12\|\varphi\|_2.
\end{equation*}
The identity $\left(r^0\right)'+\tanh s\,r^0=0$, the factorization of
$Q_1^0$, and Lemma \ref{sphere j=1 spectrum} give
\begin{equation*}
\begin{split}
Q_1^0(\varphi)
=\int_{\mathbb R}|\varphi'+\tanh s\,\varphi|^2\,ds
=\int_{\mathbb R}|\phi'+\tanh s\,\phi|^2\,ds
=Q_1^0(\phi)
\geq c_0\|\phi\|_2^2
\geq\frac{c_0}{4}\|\varphi\|_2^2.
\end{split}
\end{equation*}
Moreover, since $V^0(s)=1-2\operatorname{sech}^2s\geq-1$,
\begin{equation}
\label{phiprime j=1}
\|\varphi'\|_2^2
\leq Q_1^0(\varphi)+\|\varphi\|_2^2.
\end{equation}
Let $\alpha_1(\omega)$ and $\alpha_2(\omega)$ be the functions
in Lemma \ref{potential j=1}. Since both tend to zero, we may
choose $0<\omega_6\leq\omega_5$ sufficiently small that the preceding
estimates hold and $\alpha_2(\omega)\leq1/4$ and
$\alpha_1(\omega)+\alpha_2(\omega)\leq c_0/16$ whenever
$0<\omega<\omega_6$.
Applying Lemma \ref{potential j=1} with $\eta=\varphi$ and
using \eqref{phiprime j=1}, we obtain
\begin{equation}
\label{Q1 first}
\begin{split}
Q_1(\varphi)
&\geq Q_1^0(\varphi)
-\alpha_1(\omega)\|\varphi\|_2^2
-\alpha_2(\omega)\|\varphi'\|_2^2\\
&\geq(1-\alpha_2(\omega))Q_1^0(\varphi)
-(\alpha_1(\omega)+\alpha_2(\omega))\|\varphi\|_2^2\\
&\geq\left(\frac{c_0}{4}(1-\alpha_2(\omega))
-\alpha_1(\omega)-\alpha_2(\omega)\right)\|\varphi\|_2^2\\
&\geq\frac{c_0}{8}\|\varphi\|_2^2.
\end{split}
\end{equation}
This proves the theorem.
\end{proof}
We now consider the zero Fourier mode. For $0<\omega<\omega_6$,
we write $r=r^\omega$ and set $r^0(s)=\operatorname{sech}s$.
At $\omega=0$, the identities $k_0'=\left(r^0\right)^2$ and $k_0(0)=0$
give $k_0(s)=\tanh s$. The corresponding potentials are
\begin{equation}
V(s)=-\frac{\lambda^2}{2}r^2-\lambda\omega^2r^4
-\frac{9}{32}\omega^4r^6,
\end{equation}
and
\begin{equation}
V_0(s)=-2\left(r^0\right)^2.
\end{equation}
Set $g=r^2$ and $g_0=\left(r^0\right)^2$. We also write $h=kr^2$ and
$h_0=k_0\left(r^0\right)^2$. Define
\begin{equation}
\|\varphi\|_g
=\left(\int_{\mathbb R}g(s)\varphi(s)^2\,ds\right)^{1/2},
\end{equation}
and
\begin{equation}
\|\varphi\|_{g_0}
=\left(\int_{\mathbb R}g_0(s)\varphi(s)^2\,ds\right)^{1/2}.
\end{equation}
For the zero Fourier mode, the natural one-dimensional form domains are
\begin{equation}
H_g^1(\mathbb R)
=\left\{\varphi\in H_{\rm loc}^1(\mathbb R):
\varphi_s\in L^2(\mathbb R),\ \|\varphi\|_g<\infty\right\},
\end{equation}
and
\begin{equation}
H_{g_0}^1(\mathbb R)
=\left\{\varphi\in H_{\rm loc}^1(\mathbb R):
\varphi_s\in L^2(\mathbb R),\ \|\varphi\|_{g_0}<\infty\right\}.
\end{equation}

\begin{lem}
\label{sphere j=0 spectrum}
For every $\varphi\in H_{g_0}^1(\mathbb R)$ satisfying
\begin{equation}
\label{volume j=0}
\int_{\mathbb R}\operatorname{sech}^2s\,\varphi(s)\,ds=0,
\end{equation}
and
\begin{equation}
\label{gravity j=0}
\int_{\mathbb R}\tanh s\,\operatorname{sech}^2s\,
\varphi(s)\,ds=0,
\end{equation}
the quadratic form satisfies
\begin{equation}
Q_0^0(\varphi)\geq4\|\varphi\|_{g_0}^2.
\end{equation}
\end{lem}
\begin{proof}
We parametrize the unit sphere away from the poles by
\begin{equation*}
X_0(s,\theta)
=
\left(
\operatorname{sech}s\cos\theta,
\operatorname{sech}s\sin\theta,
\tanh s
\right),
\end{equation*}
where $s\in\mathbb R$ and $\theta\in[0,2\pi)$.
Define $u$ by
\begin{equation*}
u(X_0(s,\theta))
=
\frac{\varphi(s)}{\sqrt{2\pi}}.
\end{equation*}
Since the right-hand side is independent of $\theta$,
$u$ is axisymmetric.
The round metric in these coordinates is
$g_0(s)(ds^2+d\theta^2)$, where
$g_0(s)=\operatorname{sech}^2s$. Therefore
\begin{equation*}
\int_{\mathbb S^2}u^2\,d\sigma
=
\frac{1}{2\pi}
\int_0^{2\pi}\int_{\mathbb R}g_0\varphi^2\,ds\,d\theta
=
\|\varphi\|_{g_0}^2,
\end{equation*}
and
\begin{equation*}
\int_{\mathbb S^2}|\nabla u|^2\,d\sigma
=
\frac{1}{2\pi}
\int_0^{2\pi}\int_{\mathbb R}|\varphi_s|^2\,ds\,d\theta
=
\|\varphi_s\|_2^2.
\end{equation*}
Since $\varphi\in H_{g_0}^1(\mathbb R)$, the preceding
identities show that $u\in H^1(\mathbb S^2)$.

Let $x_1,x_2,x_3$ denote the coordinate functions on
$\mathbb S^2$. The two constraints on $\varphi$ give
\begin{equation*}
\int_{\mathbb S^2}u\,d\sigma
=
\sqrt{2\pi}\int_{\mathbb R}g_0\varphi\,ds
=
0,
\end{equation*}
and
\begin{equation*}
\int_{\mathbb S^2}ux_3\,d\sigma
=
\sqrt{2\pi}\int_{\mathbb R}g_0\tanh s\,\varphi\,ds
=
0.
\end{equation*}
Since $u$ is axisymmetric, integration in $\theta$ also gives
\begin{equation*}
\int_{\mathbb S^2}ux_i\,d\sigma=0,
\quad i=1,2.
\end{equation*}

The eigenspaces of $-\Delta_{\mathbb S^2}$ corresponding
to $0$ and $2$ are $\operatorname{span}\{1\}$ and
$\operatorname{span}\{x_1,x_2,x_3\}$.
Thus $u$ is orthogonal to both eigenspaces.
Since the next eigenvalue is $6$, the variational
characterization gives
\begin{equation*}
\int_{\mathbb S^2}|\nabla u|^2\,d\sigma
\geq
6\int_{\mathbb S^2}u^2\,d\sigma.
\end{equation*}
It follows that
\begin{equation*}
\begin{split}
Q_0^0(\varphi)
=
\int_{\mathbb R}
\left(|\varphi_s|^2-2g_0\varphi^2\right)\,ds
=
\int_{\mathbb S^2}
\left(|\nabla u|^2-2u^2\right)\,d\sigma
\geq
4\int_{\mathbb S^2}u^2\,d\sigma
=
4\|\varphi\|_{g_0}^2.
\end{split}
\end{equation*}
\end{proof}

\begin{lem}
\label{varphi r2 estimate}
There exists a nonnegative function $\alpha(\omega)$, with
$\alpha(\omega)\to0$ as $\omega\to0$, such that for all
sufficiently small $\omega>0$ and every
$\varphi\in H_g^1(\mathbb R)$, it holds that
\begin{equation}
\int_{\mathbb R}|\varphi||r^2-\left(r^0\right)^2|\,ds
\leq\alpha(\omega)
\left(\|\varphi\|_g+\|\varphi_s\|_2\right),
\end{equation}
and
\begin{equation}
\int_{\mathbb R}|\varphi||kr^2-k_0\left(r^0\right)^2|\,ds
\leq\alpha(\omega)
\left(\|\varphi\|_g+\|\varphi_s\|_2\right).
\end{equation}
\end{lem}
\begin{proof}
All constants below are independent of $\omega$ and $\varphi$.
Since $r\to r^0$ locally uniformly and $r^0>0$, there
exists $\delta>0$, independent of sufficiently small
$\omega$, such that $r^2\geq\delta$ on $[-1,1]$. Hence
\begin{equation}
\label{varphi -1,1}
\int_{-1}^1\varphi^2\,ds
\leq\delta^{-1}\int_{-1}^1r^2\varphi^2\,ds
\leq\delta^{-1}\|\varphi\|_g^2.
\end{equation}
By the one-dimensional Sobolev inequality,
\eqref{varphi -1,1}, and Cauchy--Schwarz, we have
\begin{equation}
\label{varphi weighted pointwise}
\begin{split}
|\varphi(s)|^2
&=\left|\varphi(0)+\int_0^s\varphi_s(t)\,dt\right|^2
\leq2|\varphi(0)|^2+2|s|\|\varphi_s\|_2^2\\
&\leq C\int_{-1}^1
\left(\varphi(t)^2+\varphi_s(t)^2\right)\,dt
+2|s|\|\varphi_s\|_2^2\\
&\leq C\|\varphi\|_g^2
+(C+2|s|)\|\varphi_s\|_2^2\\
&\leq C(1+|s|)
\left(\|\varphi\|_g^2+\|\varphi_s\|_2^2\right).
\end{split}
\end{equation}
Consequently,
\begin{equation*}
\begin{split}
\int_{\mathbb R}|\varphi||r^2-\left(r^0\right)^2|\,ds
&\leq C\left(\|\varphi\|_g+\|\varphi_s\|_2\right)
\int_{\mathbb R}(1+|s|)^{1/2}|r^2-\left(r^0\right)^2|\,ds\\
&=C\beta(\omega)
\left(\|\varphi\|_g+\|\varphi_s\|_2\right),
\end{split}
\end{equation*}
where
\begin{equation*}
\beta(\omega)
=\int_{\mathbb R}(1+|s|)^{1/2}|r^2-\left(r^0\right)^2|\,ds.
\end{equation*}
Then we need to estimate $\beta(\omega)$. By Theorem \ref{exponential decay}, there exist uniform constants $C,c>0$ such that for $|s|>32$ and sufficiently small $\omega$ we have 
$
r(s)^2+r^0(s)^2\leq Ce^{-c|s|}.
$
For every fixed $T>32$, we therefore have
\begin{equation*}
\begin{split}
\beta(\omega)
\leq2T(1+T)\sup_{|s|\leq T}|r(s)^2-r^0(s)^2|
+C\int_{|s|>T}(1+|s|)e^{-c|s|}\,ds.
\end{split}
\end{equation*}
For fixed $T$, the first term tends to zero by Theorem
\ref{ODE CONVERGENCE}. Taking the upper limit as
$\omega\to0$ and then letting $T\to\infty$ gives
$\beta(\omega)\to0$.

The uniform bound on $r$ and its exponential decay imply
$\int_{\mathbb R}(r^2+r^4)\,ds\leq C$.
Since $k(0)=k_0(0)=0$, the first integral
\eqref{first integral} gives
\begin{equation*}
\begin{split}
\|k-k_0\|_\infty
&\leq\int_{\mathbb R}|k_s-(k_0)_s|\,ds\\
&\leq\frac{|\lambda|}{2}
\int_{\mathbb R}|r^2-\left(r^0\right)^2|\,ds
+\frac{|\lambda-2|}{2}\int_{\mathbb R}\left(r^0\right)^2\,ds
+\frac{\omega^2}{8}\int_{\mathbb R}r^4\,ds\\
&\leq C\left(\beta(\omega)+|\lambda-2|+\omega^2\right).
\end{split}
\end{equation*}
Using $kr^2-k_0\left(r^0\right)^2=(k-k_0)r^2+k_0(r^2-\left(r^0\right)^2)$ and
$\|k_0\|_\infty=1$, we conclude that
\begin{equation*}
\begin{split}
\int_{\mathbb R}|\varphi||kr^2-k_0\left(r^0\right)^2|\,ds
&\leq\|k-k_0\|_\infty\int_{\mathbb R}|\varphi|r^2\,ds
+\int_{\mathbb R}|\varphi||r^2-\left(r^0\right)^2|\,ds\\
&\leq\|k-k_0\|_\infty\|r\|_2\|\varphi\|_g
+C\beta(\omega)\left(\|\varphi\|_g+\|\varphi_s\|_2\right)\\
&\leq C\left(\beta(\omega)+|\lambda-2|+\omega^2\right)
\left(\|\varphi\|_g+\|\varphi_s\|_2\right).
\end{split}
\end{equation*}
Thus both estimates hold with
\begin{equation*}
\alpha(\omega)
=C\left(\beta(\omega)+|\lambda-2|+\omega^2\right),
\end{equation*}
which tends to zero as $\omega\to0$.
\end{proof}

\begin{cor}
Let $V(s)=-\frac{\lambda^2}{2}r^2-\lambda\omega^2r^4
-\frac{9}{32}\omega^4r^6$ and $V_0(s)=-2\left(r^0\right)^2$.
For all sufficiently small $\omega>0$ and every
$\eta\in H_g^1(\mathbb R)$, one has
\begin{equation}
\left|\int_{\mathbb R}(V-V_0)\eta^2\,ds\right|
\leq\alpha(\omega)
\left(\|\eta\|_g^2+\|\eta_s\|_2^2\right),
\end{equation}
where $\alpha(\omega)\geq0$ is independent of $\eta$ and
tends to zero as $\omega\to0$.
\end{cor}

\begin{proof}
Let $\beta(\omega)$ be the weighted integral defined in the
preceding proof. Applying \eqref{varphi weighted pointwise}
with $\varphi=\eta$ gives
\begin{equation}
\label{quadratic r-r0 estimate}
\begin{split}
\int_{\mathbb R}|r^2-\left(r^0\right)^2|\eta^2\,ds
&\leq C\left(\|\eta\|_g^2+\|\eta_s\|_2^2\right)
\int_{\mathbb R}(1+|s|)|r^2-\left(r^0\right)^2|\,ds\\
&=C\beta(\omega)
\left(\|\eta\|_g^2+\|\eta_s\|_2^2\right).
\end{split}
\end{equation}
Notice that
\begin{equation*}
V-V_0
=-2(r^2-\left(r^0\right)^2)-\left(\frac{\lambda^2}{2}-2\right)r^2
-\lambda\omega^2r^4-\frac{9}{32}\omega^4r^6,
\end{equation*}
and using the uniform bounds on $r$ and $\lambda$, we obtain
\begin{equation*}
\begin{split}
\left|\int_{\mathbb R}(V-V_0)\eta^2\,ds\right|
&\leq2\int_{\mathbb R}|r^2-\left(r^0\right)^2|\eta^2\,ds
+C\left(|\lambda-2|+\omega^2\right)\|\eta\|_g^2\\
&\leq C\left(\beta(\omega)+|\lambda-2|+\omega^2\right)
\left(\|\eta\|_g^2+\|\eta_s\|_2^2\right).
\end{split}
\end{equation*}
Since $\beta(\omega)\to0$ and $\lambda\to2$, this proves
the corollary.
\end{proof}

We now combine the spherical coercivity estimate with the preceding
comparison estimates to treat the zero mode.

\begin{thm}\label{stability j=0}
Let
\begin{equation}
M_\omega=
\left\{
\varphi\in H_g^1(\mathbb R):
\int_{-\infty}^{+\infty}\varphi r^2\,ds=0,\quad
\int_{-\infty}^{+\infty}\varphi kr^2\,ds=0
\right\},
\end{equation}
and
\begin{equation}
M_0=
\left\{
\varphi\in H_{g_0}^1(\mathbb R):
\int_{-\infty}^{+\infty}\varphi \left(r^0\right)^2\,ds=0,\quad
\int_{-\infty}^{+\infty}\varphi k_0\left(r^0\right)^2\,ds=0
\right\}.
\end{equation}
After decreasing $\omega_6>0$ if necessary, there exists a constant
$C>0$ independent of $\omega$ and $\varphi$ such that, for every $0<\omega<\omega_6$ and every
$\varphi\in M_\omega$, the quadratic form satisfies
\begin{equation}
Q_0(\varphi)\geq C\|\varphi\|_g^2.
\end{equation}

\end{thm}

\begin{proof}
Throughout the proof, $C$ denotes a positive constant independent of
$\omega$ and $\varphi$, whose value may change from line to line, and
$\alpha_i(\omega)$ are nonnegative constant tending to zero as
$\omega\to0$.
Let $\varphi\in M_\omega$. Define
\begin{equation*}
\phi=\varphi-a-bk_0,
\end{equation*}
where
\begin{equation*}
a=\frac12\int_{\mathbb R}\varphi g_0\,ds,
\quad
b=\frac32\int_{\mathbb R}\varphi h_0\,ds.
\end{equation*}
We first show that $\phi\in M_0$. By \eqref{quadratic r-r0 estimate},
\begin{equation*}
\begin{split}
\int_{\mathbb R}g_0\varphi^2\,ds
&\leq \|\varphi\|_g^2+
\int_{\mathbb R}|r^2-\left(r^0\right)^2|\varphi^2\,ds\\
&\leq (1+\alpha_1(\omega))\|\varphi\|_g^2
+\alpha_1(\omega)\|\varphi_s\|_2^2<+\infty.
\end{split}
\end{equation*}
Thus $\varphi\in H_{g_0}^1(\mathbb R)$. 
Recall that $h_0=g_0k_0$, $g_0=\operatorname{sech}^2s$, and
$k_0=\operatorname{tanh}s$.
Since $\int_{\mathbb R}g_0\,ds=2$,
$\int_{\mathbb R}g_0k_0\,ds=0$, and
$\int_{\mathbb R}g_0k_0^2\,ds=2/3$, we have
\begin{equation*}
\int_{\mathbb R}\phi g_0\,ds
=\int_{\mathbb R}\varphi g_0\,ds-2a=0,
\end{equation*}
and
\begin{equation*}
\int_{\mathbb R}\phi h_0\,ds
=\int_{\mathbb R}\varphi h_0\,ds-\frac23b=0.
\end{equation*}
Moreover, $1,k_0\in H_{g_0}^1(\mathbb R)$, so $\phi\in M_0$. Using the constraints on $\varphi$ and Lemma
\ref{varphi r2 estimate}, we obtain
\begin{equation}\label{a,b estimate}
\begin{split}
|a|+|b|
&=\frac12\left|\int_{\mathbb R}\varphi(g_0-g)\,ds\right|
+\frac32\left|\int_{\mathbb R}\varphi(h_0-h)\,ds\right|\\
&\leq\alpha_2(\omega)
\left(\|\varphi\|_g+\|\varphi_s\|_2\right).
\end{split}
\end{equation}

We now compare $Q_0^0(\varphi)$ and $Q_0^0(\phi)$. Set $\chi=a+bk_0$, it is easy too see that
\begin{equation*}
Q_0^0(\varphi)=Q_0^0(\phi)+2B_0^0(\phi,\chi)+Q_0^0(\chi),
\end{equation*}
where
\begin{equation*}
B_0^0(\phi,\chi)
=\int_{\mathbb R}
\left(\phi_s\chi_s-2g_0\phi\chi\right)\,ds=b\int_{\mathbb R}\phi_s k_0'\,ds
-2\int_{\mathbb R}g_0\phi(a+bk_0)\,ds.
\end{equation*}
To integrate the first term by parts, we first verify that
the boundary term vanishes. Since
$\phi\in H^1_{\rm loc}(\mathbb R)$ and
$\phi_s\in L^2(\mathbb R)$, we have
\begin{equation*}
\begin{split}
|\phi(s)|
\leq|\phi(0)|+\left|\int_0^s\phi_s(t)\,dt\right|\leq|\phi(0)|+|s|^{1/2}\|\phi_s\|_2.
\end{split}
\end{equation*}
Together with $k_0'(s)=\operatorname{sech}^2s$, this gives
\begin{equation*}
|\phi(s)k_0'(s)|
\leq
4\left(|\phi(0)|+|s|^{1/2}\|\phi_s\|_2\right)e^{-2|s|}
\longrightarrow0
\end{equation*}
as $s\to\pm\infty$. Thus, integrating by parts to the first term, using $k_0''+2g_0k_0=0$ and
$\int_{\mathbb R}g_0\phi\,ds=0$, we obtain
\begin{equation*}
\begin{split}
B_0^0(\phi,\chi)
&=-b\int_{\mathbb R}\phi k_0''\,ds
-2\int_{\mathbb R}g_0\phi(a+bk_0)\,ds\\
&=-b\int_{\mathbb R}\phi(k_0''+2g_0k_0)\,ds
-2a\int_{\mathbb R}g_0\phi\,ds\\
&=0.
\end{split}
\end{equation*}
Direct computation also gives
\begin{equation*}
\begin{split}
Q_0^0(\chi)
&=b^2\int_{\mathbb R}(k_0')^2\,ds
-2\int_{\mathbb R}g_0(a+bk_0)^2\,ds\\
&=\frac43b^2-4a^2-\frac43b^2=-4a^2.
\end{split}
\end{equation*}
Hence Lemma \ref{sphere j=0 spectrum} yields
\begin{equation*}
\begin{split}
Q_0^0(\varphi)
=Q_0^0(\phi)+2B_0^0(\phi,\chi)+Q_0^0(\chi)
=Q_0^0(\phi)-4a^2
\geq4\|\phi\|_{g_0}^2-4a^2
\end{split}
\end{equation*}
Moreover, the two constraints on $\phi$ imply
\begin{equation*}
\begin{split}
\|\varphi\|_{g_0}^2
&=\int_{\mathbb R}g_0(\phi+a+bk_0)^2\,ds\\
&=\|\phi\|_{g_0}^2
+2a\int_{\mathbb R}g_0\phi\,ds
+2b\int_{\mathbb R}g_0k_0\phi\,ds
+\int_{\mathbb R}g_0(a+bk_0)^2\,ds\\
&=\|\phi\|_{g_0}^2+2a^2+\frac23b^2.
\end{split}
\end{equation*}
Hence 
\begin{equation*}
\begin{split}
Q_0^0(\varphi)
\geq4\|\phi\|_{g_0}^2-4a^2
=4\|\varphi\|_{g_0}^2-12a^2-\frac83b^2.
\end{split}
\end{equation*}

We now compare the perturbed and spherical quadratic forms.
First, \eqref{a,b estimate} gives
\begin{equation*}
\begin{split}
12a^2+\frac83b^2
&\leq12(|a|+|b|)^2\\
&\leq12\alpha_2(\omega)^2
\left(\|\varphi\|_g+\|\varphi_s\|_2\right)^2\\
&\leq24\alpha_2(\omega)^2
\left(\|\varphi\|_g^2+\|\varphi_s\|_2^2\right).
\end{split}
\end{equation*}
By \eqref{quadratic r-r0 estimate}, we also have
\begin{equation*}
\begin{split}
\|\varphi\|_{g_0}^2
&=\|\varphi\|_g^2
+\int_{\mathbb R}(g_0-g)\varphi^2\,ds\\
&\geq\|\varphi\|_g^2
-\alpha_1(\omega)
\left(\|\varphi\|_g^2+\|\varphi_s\|_2^2\right).
\end{split}
\end{equation*}
The preceding corollary gives the potential estimate
\begin{equation*}
\left|\int_{\mathbb R}(V-V_0)\varphi^2\,ds\right|
\leq\alpha_3(\omega)
\left(\|\varphi\|_g^2+\|\varphi_s\|_2^2\right).
\end{equation*}
Define
\begin{equation*}
\alpha_4(\omega)
=4\alpha_1(\omega)+24\alpha_2(\omega)^2+\alpha_3(\omega).
\end{equation*}
Then $\alpha_4(\omega)\to0$ as $\omega\to0$.
Combining these estimates with the lower bound for $Q_0^0(\varphi)$,
we obtain
\begin{equation}\label{Q0-2}
\begin{split}
Q_0(\varphi)
&=Q_0^0(\varphi)+\int_{\mathbb R}(V-V_0)\varphi^2\,ds\\
&\geq4\|\varphi\|_{g_0}^2-12a^2-\frac83b^2
-\alpha_3(\omega)
\left(\|\varphi\|_g^2+\|\varphi_s\|_2^2\right)\\
&\geq4\|\varphi\|_g^2
-\alpha_4(\omega)
\left(\|\varphi\|_g^2+\|\varphi_s\|_2^2\right)\\
&=(4-\alpha_4(\omega))\|\varphi\|_g^2
-\alpha_4(\omega)\|\varphi_s\|_2^2.
\end{split}
\end{equation}
The uniform bounds on $\lambda$ and $r$ give
\begin{equation*}
\begin{split}
Q_0(\varphi)
&=\|\varphi_s\|_2^2
-\int_{\mathbb R}
\left(\frac{\lambda^2}{2}r^2+\lambda\omega^2r^4
+\frac{9}{32}\omega^4r^6\right)\varphi^2\,ds\\
&\geq\|\varphi_s\|_2^2-C\|\varphi\|_g^2.
\end{split}
\end{equation*}
In particular,
\begin{equation*}
\|\varphi_s\|_2^2\leq Q_0(\varphi)+C\|\varphi\|_g^2.
\end{equation*}
Substituting this bound into \eqref{Q0-2} gives
\begin{equation*}
\begin{split}
Q_0(\varphi)
&\geq(4-\alpha_4(\omega))\|\varphi\|_g^2
-\alpha_4(\omega)
\left(Q_0(\varphi)+C\|\varphi\|_g^2\right)\\
&=\left(4-(1+C)\alpha_4(\omega)\right)\|\varphi\|_g^2
-\alpha_4(\omega)Q_0(\varphi).
\end{split}
\end{equation*}
Moving the last term to the left and dividing by
$1+\alpha_4(\omega)$, we obtain
\begin{equation*}
Q_0(\varphi)
\geq
\frac{4-(1+C)\alpha_4(\omega)}{1+\alpha_4(\omega)}
\|\varphi\|_g^2.
\end{equation*}
Since $\alpha_4(\omega)\to0$, we may decrease $\omega_6$ so that
$\alpha_4(\omega)\leq1$ and $(1+C)\alpha_4(\omega)\leq2$
for $0<\omega<\omega_6$. The last estimate then gives
$Q_0(\varphi)\geq\|\varphi\|_g^2$, which proves the theorem.
\end{proof}

We can now combine the estimates for all angular modes to prove
Theorem \ref{main theorem1}.

\begin{proof}[Proof of Theorem \ref{main theorem1}]
For every nonzero mode, the uniform bound $r\leq2$ gives
$\|\varphi_j\|_g^2\leq4\|\varphi_j\|_2^2$.
Thus Theorems \ref{remark j geq 2}, \ref{Stability j=1}, and
\ref{stability j=0}, together with the Fourier decomposition, imply
that there exist constants $\omega^*>0$ and $c>0$ such that, for every
$0<\omega<\omega^*$ and every admissible $\varphi$,
\begin{equation*}
\begin{split}
Q(\varphi)
=\sum_{j\in\mathbb Z}Q_j(\varphi_j)
\geq c\sum_{j\in\mathbb Z}\|\varphi_j\|_g^2
=c\int_M\varphi^2\,d\sigma_M.
\end{split}
\end{equation*}
The explicit formula for the potential and the uniform bounds on
$\lambda$ and $r$ yield
\begin{equation*}
\begin{split}
\left\|
|A|^2-\frac{\omega^2}{2}\partial_\nu r^2
\right\|_{L^\infty(M)}
=\left\|
\frac{\lambda^2}{2}+\lambda\omega^2r^2
+\frac{9}{32}\omega^4r^4
\right\|_{L^\infty(M)}
\leq C.
\end{split}
\end{equation*}
Consequently, the definition of $Q$ and the preceding $L^2$ estimate give
\begin{equation*}
\begin{split}
\|\varphi\|_{H^1(M)}^2
&=Q(\varphi)+\int_M
\left(1+|A|^2-\frac{\omega^2}{2}\partial_\nu r^2\right)
\varphi^2\,d\sigma_M\\
&\leq Q(\varphi)+(1+C)\int_M\varphi^2\,d\sigma_M\\
&\leq\left(1+\frac{1+C}{c}\right)Q(\varphi).
\end{split}
\end{equation*}
Setting $c_0=(1+(1+C)/c)^{-1}$, we conclude that
\begin{equation*}
Q(\varphi)\geq c_0\|\varphi\|_{H^1(M)}^2.
\end{equation*}
\end{proof}
\subsection{Introduction to Delaunay surfaces}
\label{subsec:Delaunay-neck}
Delaunay surfaces are surfaces of revolution in $\mathbb R^3$
with constant mean curvature \cite{Delaunay1841}.
They arise naturally in capillary equilibrium: for a static fluid
with no body forces, the pressure jump is constant, and the
Young--Laplace law gives
\begin{equation*}
H=H_0=\frac{p_{\mathrm{in}}-p_{\mathrm{out}}}{\sigma}.
\end{equation*}
Here $\sigma>0$ is the surface tension coefficient, and $H$ is
the sum of the two principal curvatures, with the normal convention
fixed above. Thus these surfaces describe axisymmetric interfaces
with constant pressure jump.

Where the meridian is a graph $r=r(z)>0$, the equation is
\begin{equation*}
-\frac{r_{zz}}{(1+r_z^2)^{3/2}}
+\frac{1}{r\sqrt{1+r_z^2}}=H_0.
\end{equation*}
The two terms are the principal curvatures along the meridian
\begin{figure}[htbp]
\centering
\begingroup

\def\DelaunayProfile#1{%
  \def\DelaunayE{#1}%
  \def\DelaunayZ{0}%
  \pgfmathsetmacro{\DelaunayPrev}{(1-#1)/abs(1-#1)}%
  \expandafter\def\csname DelaunayZ0\endcsname{0}%
  \pgfplotsforeachungrouped \k in {1,...,96}{%
    \pgfmathsetmacro{\DelaunayR}
      {sqrt(1+#1*#1-2*#1*cos(7.5*\k))}%
    \pgfmathsetmacro{\DelaunayNext}
      {(1-#1*cos(7.5*\k))/\DelaunayR}%
    \pgfmathsetmacro{\DelaunayZ}
      {\DelaunayZ+pi/48*(\DelaunayPrev+\DelaunayNext)}%
    \expandafter\edef\csname DelaunayZ\k\endcsname{\DelaunayZ}%
    \let\DelaunayPrev\DelaunayNext
  }%
  \pgfmathsetmacro{\DelaunayCenter}{\DelaunayZ/2}%
}

\pgfmathdeclarefunction{DelaunayAxial}{1}{%
  \pgfmathparse{round(#1)}%
  \pgfmathfloattoint{\pgfmathresult}%
  \let\DelaunayIndex\pgfmathresult
  \pgfmathparse{%
    \csname DelaunayZ\DelaunayIndex\endcsname-\DelaunayCenter
  }%
}

\pgfplotsset{
  delaunay panel/.style={
    hide axis,
    z buffer=sort,
    x={(0.580cm,0.045cm)},
    y={(-0.155cm,0.169cm)},
    z={(0cm,0.574cm)},
    colormap={delaunaycolors}{
      color(0cm)=(blue!55!black);
      color(1cm)=(blue!35!white);
      color(2cm)=(blue!8!white)
    },
  },
  delaunay surface/.style={
    surf,
    shader=interp,
    draw=none,
    samples=17,
    samples y=17,
    y domain=0:360,
  },
}

\resizebox{\linewidth}{!}{%
\begin{tikzpicture}[font=\small]
\path[use as bounding box]
  (0,-4.35) rectangle (14.8,3.85);

\node at (2.4,3.6) {(a) Sphere};

\begin{axis}[
  delaunay panel,
  at={(2.4cm,1.65cm)},
  anchor=center,
  xmin=-2.2,xmax=2.2,
  ymin=-2.2,ymax=2.2,
  zmin=-2.2,zmax=2.2
]
\addplot3[delaunay surface,domain=0:180]
  ({2*cos(x)},
   {2*sin(x)*cos(y)},
   {2*sin(x)*sin(y)});
\end{axis}

\node at (2.4,-0.12) {$H_0=\frac{2}{R}$};

\node at (7.4,3.6) {(b) Cylinder};

\begin{axis}[
  delaunay panel,
  at={(7.4cm,1.65cm)},
  anchor=center,
  xmin=-3.2,xmax=3.2,
  ymin=-1.2,ymax=1.2,
  zmin=-1.2,zmax=1.2
]
\addplot3[delaunay surface,domain=-3:3]
  (x,{cos(y)},{sin(y)});
\end{axis}

\node at (7.4,-0.12) {$H_0=\frac{1}{R}$};

\node at (12.4,3.6) {(c) Unduloid};

\DelaunayProfile{0.55}
\begin{axis}[
  delaunay panel,
  at={(12.4cm,1.65cm)},
  anchor=center,
  x={(0.328cm,0.026cm)},
  y={(-0.088cm,0.096cm)},
  z={(0cm,0.325cm)},
  xmin=-6.1,xmax=6.1,
  ymin=-1.7,ymax=1.7,
  zmin=-1.7,zmax=1.7
]
\addplot3[delaunay surface,domain=0:96,samples=49]
  ({DelaunayAxial(x)},
   {sqrt(1+\DelaunayE^2-2*\DelaunayE*cos(7.5*x))*cos(y)},
   {sqrt(1+\DelaunayE^2-2*\DelaunayE*cos(7.5*x))*sin(y)});
\end{axis}

\node at (12.4,-0.12) {Periodic necks and bulges};

\node at (2.4,-0.9) {(d) Nodoid};

\DelaunayProfile{1.5}
\begin{axis}[
  delaunay panel,
  at={(2.4cm,-2.6cm)},
  anchor=center,
  x={(0.435cm,0.034cm)},
  y={(-0.116cm,0.127cm)},
  z={(0cm,0.430cm)},
  xmin=-3.5,xmax=3.5,
  ymin=-2.7,ymax=2.7,
  zmin=-2.7,zmax=2.7
]
\addplot3[delaunay surface,domain=0:96,samples=49]
  ({DelaunayAxial(x)},
   {sqrt(1+\DelaunayE^2-2*\DelaunayE*cos(7.5*x))*cos(y)},
   {sqrt(1+\DelaunayE^2-2*\DelaunayE*cos(7.5*x))*sin(y)});
\end{axis}

\node at (2.4,-4.25) {Self-intersecting};

\node at (7.4,-0.9) {(e) Catenoid};

\begin{axis}[
  delaunay panel,
  at={(7.4cm,-2.6cm)},
  anchor=center,
  xmin=-1.5,xmax=1.5,
  ymin=-2.1,ymax=2.1,
  zmin=-2.1,zmax=2.1
]
\addplot3[delaunay surface,domain=-1.3:1.3]
  (x,{cosh(x)*cos(y)},{cosh(x)*sin(y)});
\end{axis}

\node at (7.4,-4.25) {$H_0=0$};

\node at (12.4,-0.9) {(f) Plane};

\begin{scope}[shift={(12.4,-2.6)},rotate=15]
\draw[fill=blue!20,draw=blue!50!black,thin]
  (0,0) ellipse[x radius=0.72cm,y radius=1.1cm];
\draw[blue!40!black,thin]
  (-0.72,0)--(0.72,0);
\draw[blue!40!black,thin]
  (0,-1.1)--(0,1.1);
\end{scope}

\node at (12.4,-4.25) {$H_0=0$};

\end{tikzpicture}%
}

\endgroup
\caption{Rotational constant mean curvature surfaces.}
\label{fig:delaunay-types}
\end{figure}
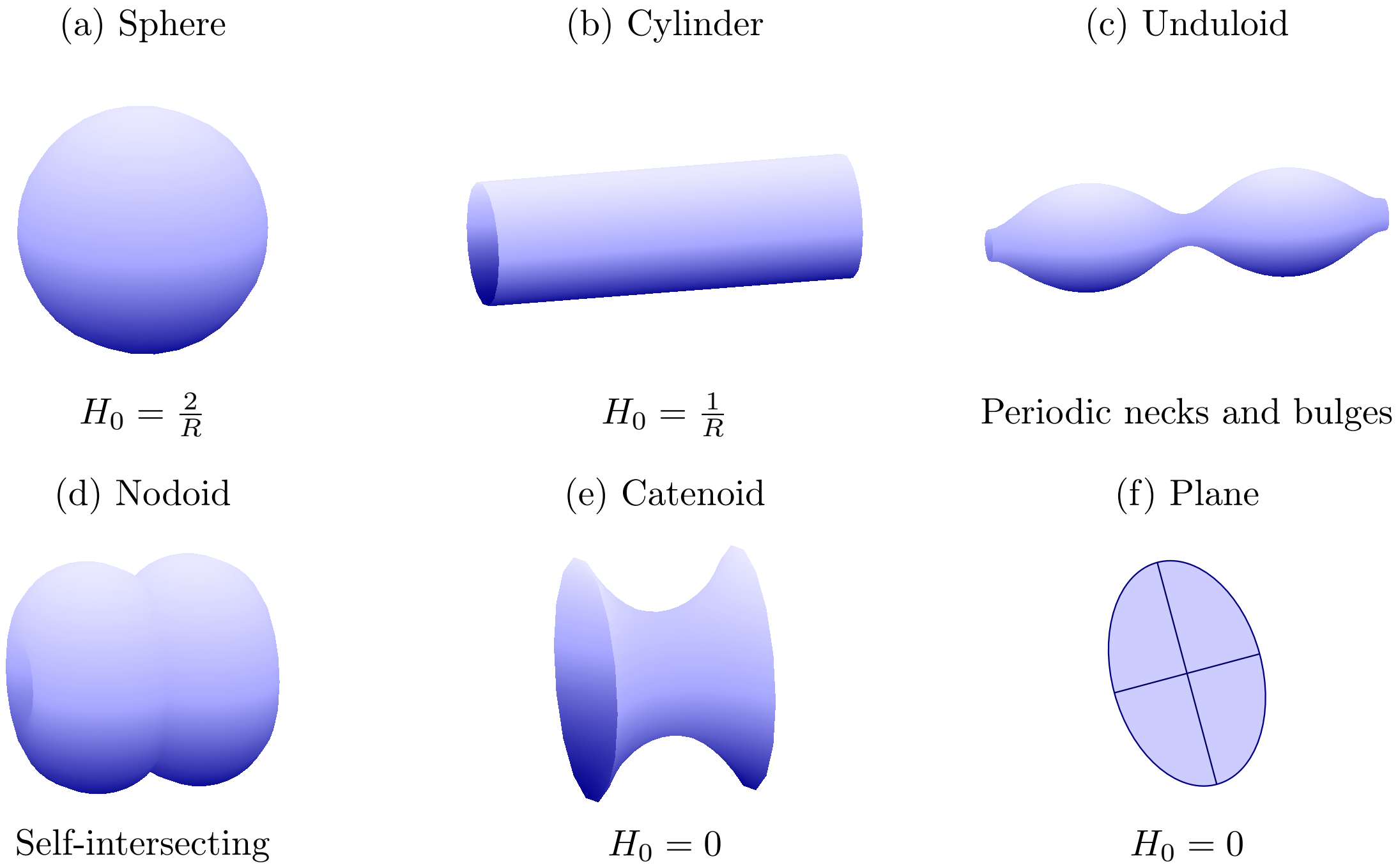

The rotational constant mean curvature surfaces are shown in
Figure~\ref{fig:delaunay-types}. For $H_0>0$, the simplest examples
are the sphere and cylinder, with radii $\frac{2}{H_0}$ and
$\frac{1}{H_0}$, respectively. An \emph{unduloid} is an embedded
periodic surface with alternating necks and bulges. A \emph{nodoid}
has a meridian that folds back, and the complete surface has
self-intersections. It therefore cannot be the boundary of a
fluid domain, although suitable finite portions can be embedded.
For $H_0=0$, the surfaces are the plane and the \emph{catenoid},
whose profile, after placing its neck at $z=0$, is
\begin{equation*}
r(z)=r_{\min}\cosh\left(\frac{z}{r_{\min}}\right).
\end{equation*}
A catenoid segment can describe a soap film spanning two coaxial
rings. The curves generating unduloids, nodoids, and catenoids
can also be obtained by tracing a focus of an ellipse, hyperbola,
or parabola rolling along a straight line, respectively
\cite{Delaunay1841}.

Delaunay surfaces play an important role in the study of
constant mean curvature surfaces without rotational symmetry.
Korevaar, Kusner, and Solomon proved that each end of a
complete, properly embedded surface of finite topology and
nonzero constant mean curvature is exponentially asymptotic
to a Delaunay surface \cite{KorevaarKusnerSolomon1989}.
They also provide models for constructing new surfaces.
Mazzeo and Pacard \cite{CMCPACARD} constructed complete
constant mean curvature surfaces by attaching half-Delaunay
surfaces to suitably scaled and truncated nondegenerate
minimal surfaces with catenoidal ends. They solve the
constant mean curvature equation on the individual pieces
and match their boundary values and normal derivatives.
The pieces then fit together to form a smooth surface
with Delaunay ends.

Delaunay surfaces also provide models for constructing
compact constant mean curvature surfaces in Riemannian
manifolds. Ma \cite{MSGCAG2021} constructed embedded
constant mean curvature surfaces of Delaunay type along
a nondegenerate simple closed geodesic in a
three dimensional Riemannian manifold.
The construction begins by arranging scaled Delaunay
unduloids along the geodesic, with an integer number of
periods fitting its length. These approximate surfaces
are then perturbed to have constant mean curvature.
The construction works along a sequence of scales tending
to zero and does not require rotational symmetry of the
ambient metric. Thus the periodic necks and bulges of
Delaunay surfaces also provide a model for compact
constant mean curvature surfaces in curved spaces.

For the rotating jets studied below, we use the geometry
near a Delaunay neck to analyze instability. We will show
that rescaling at a neck gives the catenoid as the local limit.
\subsection{The periodic jet branch}

We now study periodic profiles for the rotating equilibrium equation.
Fix $a_*>0$ and set $A:=[0,a_*]$, where $a=\frac{\omega^2}{2}$.
We use $\varepsilon>0$ to denote the neck radius and treat
$b=b(a,\varepsilon)$ as a prescribed parameter.
For some $\varepsilon_0>0$, we assume that
\begin{equation}\label{eq:b-uniform-bounds}
0<b_-\leq b(a,\varepsilon)\leq b_+<\infty
\end{equation}
for all $a\in A$ and $0<\varepsilon\leq\varepsilon_0$.
In the limiting case $a=0$, we normalize
$
b(0,\varepsilon)=2.
$
We consider the positive solutions $r=r(z)>0$ of
\begin{equation}\label{eq:ode}
\frac{1}{r\sqrt{1+r_z^2}}
-
\frac{r_{zz}}{(1+r_z^2)^{3/2}}
=
a r^2+b(a,\varepsilon),
\end{equation}
with initial conditions
\begin{equation}\label{eq:ic}
r(0)=\varepsilon,
\quad
r_z(0)=0.
\end{equation}
For sufficiently small $\varepsilon_0$, we will prove that these
solutions extend to smooth periodic jet profiles.
We also obtain bounds for the second turning radius and the period,
uniformly for $a\in A$ and $0<\varepsilon\leq\varepsilon_0$, and
identify the catenoidal limit after rescaling near the neck.

Setting $p=r_z$, equation \eqref{eq:ode} is equivalent to
\begin{equation}\label{eq:autonomous-local}
r_z=p,
\quad
p_z=
\frac{1+p^2}{r}
-
\bigl(ar^2+b(a,\varepsilon)\bigr)(1+p^2)^{3/2}.
\end{equation}
For fixed $(a,\varepsilon)$, the the right hand side of \eqref{eq:autonomous-local} is smooth, hence locally Lipschitz, on $(0,\infty)\times\mathbb R$, so every initial condition in this set determines a unique smooth local solution.
\begin{lem}\label{lem:ode-continuation}
Let $(r,p)$ be a solution of \eqref{eq:autonomous-local}
on $(z_-,z_+)$, where $z_+<\infty$. Suppose that
\begin{equation*}
\lim_{z\uparrow z_+}(r(z),p(z))
=
(\bar r,\bar p)
\in(0,\infty)\times\mathbb R.
\end{equation*}
Then there exists $\delta>0$ such that $(r,p)$ extends uniquely
to a smooth solution on $(z_-,z_++\delta)$, with
$(r(z_+),p(z_+))=(\bar r,\bar p)$.
\end{lem}

\begin{proof}
For fixed $a$ and $\varepsilon$, the vector field in
\eqref{eq:autonomous-local} is smooth on
$(0,\infty)\times\mathbb R$.
Since $z_+<\infty$ and $\bar r>0$, the continuation criterion
in \cite[Lemma~2.14]{Teschl2012} gives an extension across $z_+$.
Uniqueness and smoothness follow from
\cite[Theorem~2.2 and Lemma~2.3]{Teschl2012}.
\end{proof}
Let $(r,p)$ be the solution of \eqref{eq:autonomous-local}
with initial data $(r(0),p(0))=(\varepsilon,0)$.
Along this solution, equation \eqref{eq:ode} yields the
first integral
\begin{lem}\label{lem:first-integral}
Along every solution of \eqref{eq:ode}, the quantity
\begin{equation*}
\Phi(r,r_z)
:=
\frac{r}{\sqrt{1+r_z^2}}
-\frac{a}{4}r^4
-\frac{b(a,\varepsilon)}{2}r^2
\end{equation*}
is constant.
Consequently, the solution satisfying \eqref{eq:ic} obeys
\begin{equation}\label{eq:S}
\frac{r}{\sqrt{1+r_z^2}}
=
S_{a,\varepsilon}(r)
:=
c_{a,\varepsilon}
+\frac{a}{4}r^4
+\frac{b(a,\varepsilon)}{2}r^2,
\end{equation}
where
\begin{equation}\label{eq:chat}
c_{a,\varepsilon}
:=
\varepsilon
-\frac{a}{4}\varepsilon^4
-\frac{b(a,\varepsilon)}{2}\varepsilon^2.
\end{equation}
\end{lem}

\begin{proof}
Differentiating along a solution gives
\begin{equation*}
\begin{split}
\frac{d}{dz}\Phi(r,r_z)
&=
\frac{r_z}{\sqrt{1+r_z^2}}
-
\frac{r r_z r_{zz}}{(1+r_z^2)^{3/2}}
-
a r^3 r_z
-
b(a,\varepsilon)r r_z
\\
&=
r r_z
\left(
\frac{1}{r\sqrt{1+r_z^2}}
-
\frac{r_{zz}}{(1+r_z^2)^{3/2}}
-
a r^2
-
b(a,\varepsilon)
\right)
=0
\end{split}
\end{equation*}
by \eqref{eq:ode}.
Evaluating at $z=0$ and using \eqref{eq:ic} gives
\begin{equation*}
\Phi(r,r_z)
=
\varepsilon
-\frac{a}{4}\varepsilon^4
-\frac{b(a,\varepsilon)}{2}\varepsilon^2
=
c_{a,\varepsilon},
\end{equation*}
which proves \eqref{eq:S}.
\end{proof}
To establish periodicity, we first determine the possible turning
radii of the profile. By \eqref{eq:S}, the condition $r_z=0$
is equivalent to $S_{a,\varepsilon}(r)=r$. Besides the prescribed
neck radius $\varepsilon$, the following lemma identifies a unique
larger root and gives uniform bounds for it.
\begin{lem}\label{lem:turning}
After decreasing $\varepsilon_0$ if necessary, for every $a\in A$ and
$0<\varepsilon\leq\varepsilon_0$, the function
\begin{equation*}
G_{a,\varepsilon}(r):=r-S_{a,\varepsilon}(r)
\end{equation*}
satisfies $G_{a,\varepsilon}(\varepsilon)=0$ and has a unique zero
$R(a,\varepsilon)>\varepsilon$.
Moreover, there exist constants $R_*,R^*>0$, independent of
$a$ and $\varepsilon$, such that
\begin{equation}\label{eq:Rbounds}
\varepsilon_0<R_*
\leq R(a,\varepsilon)
\leq R^*.
\end{equation}
\end{lem}

\begin{proof}
Notice that
\begin{equation*}
G_{a,\varepsilon}(r)
=
(r-\varepsilon)F_{a,\varepsilon}(r),
\end{equation*}
where
\begin{equation*}
F_{a,\varepsilon}(r)
:=
1-\frac{b(a,\varepsilon)}{2}(r+\varepsilon)
-\frac{a}{4}
\left(r^3+r^2\varepsilon+r\varepsilon^2+\varepsilon^3\right).
\end{equation*}
So we only need to consider the zero point of $F_{a,\varepsilon}(r)$ for $r>\varepsilon$. For $r>0$, we have
\begin{equation*}
\partial_r F_{a,\varepsilon}(r)
=
-\frac{b(a,\varepsilon)}{2}
-\frac{a}{4}\left(3r^2+2r\varepsilon+\varepsilon^2\right)
\leq-\frac{b_-}{2}<0.
\end{equation*}
Choose $R_*>0$ so that
$
b_+R_*+a_*R_*^3\leq\frac12,
$
and decrease $\varepsilon_0$ so that $\varepsilon_0<R_*$.
For $a\in A$ and $0<\varepsilon\leq\varepsilon_0$, it follows that
\begin{equation*}
\begin{split}
F_{a,\varepsilon}(R_*)
&=
1-\frac{b(a,\varepsilon)}{2}(R_*+\varepsilon)
-\frac{a}{4}
\left(R_*^3+R_*^2\varepsilon+R_*\varepsilon^2+\varepsilon^3\right)
\\
&\geq
1-b_+R_*-a_*R_*^3
\geq\frac12.
\end{split}
\end{equation*}
Since $F_{a,\varepsilon}$ is strictly decreasing and tends to
$-\infty$ as $r\to+\infty$, it has a unique zero
$R(a,\varepsilon)>R_*>\varepsilon$. Writing $R=R(a,\varepsilon)$, the identity
$F_{a,\varepsilon}(R)=0$ gives
\begin{equation*}
\begin{split}
1
=
\frac{b(a,\varepsilon)}{2}(R+\varepsilon)
+\frac{a}{4}
\left(R^3+R^2\varepsilon+R\varepsilon^2+\varepsilon^3\right)
\geq
\frac{b_-}{2}R.
\end{split}
\end{equation*}
\end{proof}
The following lemma shows that the profile reaches
$R(a,\varepsilon)$ in finite time and extends to a smooth
periodic solution.
\begin{lem}\label{lem:periodic-extension}
Let $\varepsilon_0>0$ be as in Lemma~\ref{lem:turning}.
For every $a\in A$ and $0<\varepsilon\leq\varepsilon_0$, the solution
of \eqref{eq:ode}--\eqref{eq:ic} extends to a smooth periodic function
on $\mathbb R$ with period
\begin{equation}\label{eq:half-period}
P(a,\varepsilon)
=
2\int_{\varepsilon}^{R(a,\varepsilon)}
\frac{S_{a,\varepsilon}(r)}
{\sqrt{r^2-S_{a,\varepsilon}(r)^2}}\,dr.
\end{equation}
Moreover, there exist constants $0<P_*\leq P^*<\infty$,
independent of $a$ and $\varepsilon$, such that the period satisfies
\begin{equation}\label{eq:uniform-period-bounds-merged}
P_*\leq P(a,\varepsilon)\leq P^*.
\end{equation}
\end{lem}

\begin{proof}
Fix $a\in A$ and $0<\varepsilon\leq\varepsilon_0$.
We write $R,S,G,F$ for
$R(a,\varepsilon),S_{a,\varepsilon},G_{a,\varepsilon},
F_{a,\varepsilon}$.
Let $(r,p)$ be the unique maximal solution of
\eqref{eq:autonomous-local} with initial data $(\varepsilon,0)$. By the choice of $\varepsilon_0$, we have
$c_{a,\varepsilon}>0$, and hence $S(r)>0$ for every $r>0$.
The first integral gives
\begin{equation}\label{eq:Gpositive}
p^2
=r_z^2=
\frac{r^2-S(r)^2}{S(r)^2}
=
\frac{G(r)(r+S(r))}{S(r)^2}\geq0.
\end{equation}
Since $G(r)=(r-\varepsilon)F(r)$ and $F$ is strictly decreasing
with $F(R)=0$, we have $G(r)<0$ for $0<r<\varepsilon$ or $r>R$.
Thus \eqref{eq:Gpositive} implies
\begin{equation*}
\varepsilon\leq r(z)\leq R.
\end{equation*}
And for $\varepsilon_0$ small enough we also have
\[
p'(0)=\frac1\varepsilon-a\varepsilon^2-b(a,\varepsilon)>0
\]
Then the solution will enter the region
\[
p>0,\varepsilon<r<R.
\]
Define that
\[
\tau:=\sup\{\,T>0:\ p(z)>0\ \text{and}\ \varepsilon<r(z)<R\ \text{for all }0<z<T\,\},
\]
and we want to show that $\tau$ is finite and $r(\tau)=R$. For any $0<z<\tau$, 
\[
\frac{dz}{dr}
=p(z)=
\frac{S(r)}{\sqrt{r^2-S(r)^2}}
\quad\text{for }\varepsilon<r<R.
\]
Integrating from $\varepsilon$ to $r(z)$ we have
\[
z=\int_\varepsilon^{r(z)}
\frac{S(s)}{\sqrt{s^2-S(s)^2}}\,ds=
\int_{\varepsilon}^{r}
\frac{S(r)}{\sqrt{(r+S(r))G(r)}}\,dr=:T(r)
\leq T(R)\]
Since $F(R)=0$ and $-F'(r)\geq b_-/2$ for
$\varepsilon\leq r\leq R$, we have
\begin{equation}\label{G estimate}
\begin{split}
G(r)
=(r-\varepsilon)F(r)
=(r-\varepsilon)\int_r^R(-F'(t))\,dt
\geq\frac{b_-}{2}(R-r)(r-\varepsilon),
\end{split}
\end{equation}
we also notice that $0<S(r)\leq r$ on $[\varepsilon,R]$, then
\begin{equation}\label{l estimate}
\begin{split}
z\leq L:=T(R)
&=
\int_{\varepsilon}^{R}
\frac{S(r)}{\sqrt{(r+S(r))G(r)}}\,dr
\\
&\leq
\sqrt{\frac{2}{b_-}}
\int_{\varepsilon}^{R}
\frac{\sqrt r}{\sqrt{(R-r)(r-\varepsilon)}}\,dr
\\
&\leq
\sqrt{\frac{2R^*}{b_-}}
\int_{\varepsilon}^{R}
\frac{dr}{\sqrt{(R-r)(r-\varepsilon)}}
=
\pi\sqrt{\frac{2R^*}{b_-}}.
\end{split}
\end{equation}
Thus $\tau\leq L<\infty$.
Since $r$ is increasing and bounded above by $R$ on $(0,\tau)$,
the limit
$
\bar r:=\lim_{z\uparrow\tau}r(z)
$
exists and satisfies $\varepsilon<\bar r\leq R$. Suppose that $\bar r<R$.
The first integral then gives as for $z\rightarrow\tau$,
\begin{equation*}
p(z)\rightarrow
\bar p:=
\frac{\sqrt{\bar r^2-S(\bar r)^2}}{S(\bar r)}
>0.
\end{equation*}
Under the assumption $\bar r<R$, we have
\begin{equation*}
\lim_{z\uparrow\tau}(r(z),p(z))
=
(\bar r,\bar p)
\in(\varepsilon,R)\times(0,\infty).
\end{equation*}
Since $\tau<\infty$, Lemma~\ref{lem:ode-continuation}
gives a smooth extension across $z=\tau$.
For sufficiently small $\delta>0$, this extension satisfies
\begin{equation*}
p(z)>0,
\quad
\varepsilon<r(z)<R,
\quad
\tau\leq z<\tau+\delta.
\end{equation*}
Thus these inequalities hold on $(0,\tau+\delta)$,
contradicting the definition of $\tau$.
Hence $\bar r=R$.

Since $r(z)\to R$ as $z\uparrow\tau$ and $T$ is continuous
at $R$, the identity $z=T(r(z))$ gives
\begin{equation*}
\tau
=
\lim_{z\uparrow\tau}T(r(z))
=
T(R)
=
L.
\end{equation*}
Moreover, $S(R)=R>0$. Thus the first integral yields
\begin{equation*}
\lim_{z\uparrow L}p(z)^2
=
\lim_{z\uparrow L}
\frac{r(z)^2-S(r(z))^2}{S(r(z))^2}
=
\frac{R^2-S(R)^2}{S(R)^2}
=
0.
\end{equation*}
Therefore $(r(z),p(z))\to(R,0)$ as $z\uparrow L$.
Extend $(r,p)$ continuously to $z=L$ by setting
$(r(L),p(L))=(R,0)$. For $L\leq z\leq2L$, define
\begin{equation*}
\tilde r(z)=r(2L-z),
\quad
\tilde p(z)=-p(2L-z),
\end{equation*}
and set
\begin{equation*}
(r_{\mathrm{ext}}(z),p_{\mathrm{ext}}(z))
=
\begin{cases}
(r(z),p(z)), & 0\leq z\leq L,\\
(\tilde r(z),\tilde p(z)), & L<z\leq2L.
\end{cases}
\end{equation*}
Since $(\tilde r(L),\tilde p(L))=(R,0)$, this pair is continuous
at $z=L$.
For $L<z<2L$, direct differentiation gives
\begin{equation*}
\begin{split}
\tilde r'(z)
&=-p(2L-z)=\tilde p(z),\\
\tilde p'(z)
&=p'(2L-z)=\frac{1+\tilde p(z)^2}{\tilde r(z)}
-\bigl(a\tilde r(z)^2+b(a,\varepsilon)\bigr)
\bigl(1+\tilde p(z)^2\bigr)^{3/2}.
\end{split}
\end{equation*}
Thus the reflected pair solves \eqref{eq:autonomous-local}.
It remains to verify that the two pieces join smoothly at $z=L$.

Since $L<\infty$ and $R>0$, Lemma~\ref{lem:ode-continuation}
gives a smooth continuation of the original solution across
$z=L$, with initial data $(R,0)$ there.
This continuation and the reflected pair solve the same system
and have the same initial data at $z=L$.
By local uniqueness, they agree on $[L,L+\delta)$ for some
$0<\delta<L$.
Consequently, $(r_{\mathrm{ext}},p_{\mathrm{ext}})$ coincides
with this smooth continuation on a neighborhood of $L$.
It is therefore a smooth solution on $[0,2L]$. We still denote the extended solution by $(r,p)$.
Since
\begin{equation*}
(r(2L),p(2L))=(\varepsilon,0)=(r(0),p(0)),
\end{equation*}
we define its periodic extension by
\begin{equation*}
(r(z+2kL),p(z+2kL))=(r(z),p(z)),
\quad 0\leq z\leq2L,\quad k\in\mathbb Z.
\end{equation*}
Each translated pair solves \eqref{eq:autonomous-local}.
At $z=2kL$, the solutions on both sides have the same
value $(\varepsilon,0)$.
As above, Lemma~\ref{lem:ode-continuation} gives a smooth
continuation from the left, and local uniqueness shows that
it agrees with the solution on the right.
Thus the periodic extension is a smooth solution on $\mathbb R$.

It remains to establish the uniform period bounds.
The upper bound follows directly from \eqref{l estimate}.
For the lower bound, observe that, for $\varepsilon<r<R$,
\begin{equation*}
\frac{S(r)}{\sqrt{r^2-S(r)^2}}
\geq
\frac{S(r)}{r}
\geq
\frac{b_-}{2}r.
\end{equation*}
Therefore,
\begin{equation*}
\begin{split}
P=2L
\geq
b_-\int_{\varepsilon}^{R}r\,dr
=
\frac{b_-}{2}(R^2-\varepsilon^2)
\geq
\frac{b_-}{2}(R_*^2-\varepsilon_0^2)
>0.
\end{split}
\end{equation*}
Taking $P_*:=\frac{b_-}{2}(R_*^2-\varepsilon_0^2)$ and $P^*:=2\pi\sqrt{\frac{2R^*}{b_-}}$ then we get \eqref{eq:uniform-period-bounds-merged}.
\end{proof}
We next prove uniform positive lower bounds for the width and area of a band around each bulge. Let $r_{a,\varepsilon}$ denote the periodic profile constructed
above. The corresponding surface of revolution is parametrized by
\begin{equation*}
X_{a,\varepsilon}(z,\theta)
=
\left(
r_{a,\varepsilon}(z)\cos\theta,
r_{a,\varepsilon}(z)\sin\theta,
z
\right),
\quad (z,\theta)\in\mathbb R\times S^1.
\end{equation*}

\begin{lem}\label{lem:macro-bulge}
There exist constants $\delta_B,A_*>0$, independent of $a$ and
$\varepsilon$, such that for every $a\in A$ and
$0<\varepsilon\leq\varepsilon_0$, the band
\begin{equation*}
B_{a,\varepsilon}
:=
\left\{
X_{a,\varepsilon}(z,\theta):
|z-L(a,\varepsilon)|\leq\delta_B,\ 
\theta\in[0,2\pi)
\right\}
\end{equation*}
is contained in the period $0<z<P(a,\varepsilon)$.
Moreover, the following estimates hold
\begin{equation}\label{eq:bulge-lower}
r_{a,\varepsilon}(z)\geq\frac{R_*}{2}
\end{equation}
whenever $|z-L(a,\varepsilon)|\leq\delta_B$, and
\begin{equation}\label{eq:bulge-area}
\operatorname{Area}(B_{a,\varepsilon})\geq A_*.
\end{equation}
\end{lem}

\begin{proof}
Fix $(a,\varepsilon)$ and write
$r=r_{a,\varepsilon}$, $L=L(a,\varepsilon)$ and
$R=R(a,\varepsilon)$.
Set $Y=(r,p)$, where $p=r_z$, and define
\begin{equation*}
\mathcal F_{a,\varepsilon}(r,p)
:=
\left(
p,
\frac{1+p^2}{r}
-
\bigl(ar^2+b(a,\varepsilon)\bigr)(1+p^2)^{3/2}
\right).
\end{equation*}
Then
$
Y_z=\mathcal F_{a,\varepsilon}(Y),
Y(L)=(R,0).
$
Let
$
U=
\left[\frac{R_*}{2},2R^*\right]\times[-1,1].
$
By \eqref{eq:b-uniform-bounds}, for every $(r,p)\in U$,
\begin{equation*}
\left|\mathcal F_{a,\varepsilon}(r,p)\right|
\leq
1+\frac{4}{R_*}
+2\sqrt{2}\left(4a_*(R^*)^2+b_+\right)
=:C_0.
\end{equation*}
Thus $C_0$ is independent of $a$ and $\varepsilon$.
Since $R\in[R_*,R^*]$, we also have
\begin{equation*}
\operatorname{dist}\bigl(Y(L),\partial U\bigr)
\geq
d_0:=
\min\left\{\frac{R_*}{2},R^*,1\right\}
>0.
\end{equation*}
Choose
$
\delta_B
:=
\min\left\{\frac{P_*}{8},\frac{d_0}{2C_0}\right\}.
$
We claim that $Y(z)\in\operatorname{int}U$ whenever
$|z-L|\leq\delta_B$.
Otherwise, since $Y(L)\in\operatorname{int}U$, there is a first exit
point $z_*$ in one of the two directions from $L$ such that
$|z_*-L|\leq\delta_B$ and $Y(z_*)\in\partial U$.
The trajectory remains in $U$ between $L$ and $z_*$, so
\begin{equation*}
\begin{split}
|Y(z_*)-Y(L)|
=
\left|
\int_L^{z_*}
\mathcal F_{a,\varepsilon}(Y(s))\,ds
\right|
\leq
C_0|z_*-L|
\leq C_0\delta_B
\leq\frac{d_0}{2}
<d_0.
\end{split}
\end{equation*}
This contradicts the lower bound for the distance from $Y(L)$ to
$\partial U$.
Hence $Y(z)\in U$ throughout $[L-\delta_B,L+\delta_B]$, and in
particular
\begin{equation*}
r(z)\geq\frac{R_*}{2}.
\end{equation*}
This proves \eqref{eq:bulge-lower}.
Since $\delta_B\leq P_*/8\leq P/8$ and $L=P/2$, the interval
$[L-\delta_B,L+\delta_B]$ lies inside $(0,P)$. For the rotational parametrization, the area element is
$
d\sigma=r(z)\sqrt{1+r_z(z)^2}\,dz\,d\theta.
$
Consequently,
\begin{equation*}
\begin{split}
\operatorname{Area}(B_{a,\varepsilon})
&=
2\pi\int_{L-\delta_B}^{L+\delta_B}
r(z)\sqrt{1+r_z(z)^2}\,dz
\\
&\geq
2\pi\int_{L-\delta_B}^{L+\delta_B}r(z)\,dz
\\
&\geq
2\pi\frac{R_*}{2}(2\delta_B)
=
2\pi R_*\delta_B.
\end{split}
\end{equation*}
Taking $A_*:=2\pi R_*\delta_B$ we get \eqref{eq:bulge-area}.
\end{proof}
Having controlled the bulge region, we now examine the neck at $z=0$.
After rescaling by the neck radius, the profiles converge locally to
the catenoidal profile.

\begin{lem}\label{lem:neck-blowup}
Let $r_{a,\varepsilon}$ be the global solution of
\eqref{eq:ode}--\eqref{eq:ic}, and define
\begin{equation}\label{eq:blowup}
z=\varepsilon\xi,
\quad
r_{a,\varepsilon}(z)
=
\varepsilon\rho_{a,\varepsilon}(\xi).
\end{equation}
Then, for every $T>0$, as $\varepsilon\to0$, we have
\begin{equation*}
\sup_{a\in A}
\|\rho_{a,\varepsilon}-\cosh\|_{C^2([-T,T])}
\longrightarrow0
\end{equation*}
\end{lem}

\begin{proof}
Write $\rho=\rho_{a,\varepsilon}$, with primes denoting derivatives
with respect to $\xi$.
Substituting \eqref{eq:blowup} into \eqref{eq:ode} gives
\begin{equation}\label{eq:rescaled-ode}
\frac{1}{\rho\sqrt{1+\rho'^2}}
-
\frac{\rho''}{(1+\rho'^2)^{3/2}}
=
\varepsilon b(a,\varepsilon)
+
a\varepsilon^3\rho^2,
\end{equation}
with initial conditions
\begin{equation}\label{eq:rescaled-ic}
\rho(0)=1,
\quad
\rho'(0)=0.
\end{equation}
By the first integral \eqref{eq:S},
\begin{equation*}
\begin{split}
\frac{\rho}{\sqrt{1+\rho'^2}}
&=
\frac{c_{a,\varepsilon}}{\varepsilon}
+
\frac{b(a,\varepsilon)}{2}\varepsilon\rho^2
+
\frac{a}{4}\varepsilon^3\rho^4
\\
&\geq
\frac{c_{a,\varepsilon}}{\varepsilon}
=
1-\frac{b(a,\varepsilon)}{2}\varepsilon
-\frac{a}{4}\varepsilon^3
\geq\frac12,
\end{split}
\end{equation*}
where the last inequality follows from the choice of
$\varepsilon_0$ in Lemma~\ref{lem:turning}.
Consequently,
\begin{equation*}
\rho\geq\frac12,
\quad
|\rho'|\leq2\rho.
\end{equation*}
The rescaled equation is invariant under $\xi\mapsto-\xi$.
Uniqueness and the initial conditions therefore imply that $\rho$ is
even.
For $\xi\geq0$,
\begin{equation*}
\rho(\xi)=1+\int_0^\xi\rho^\prime(t)dt
\leq
1+2\int_0^\xi\rho(t)\,dt.
\end{equation*}
Gronwall's inequality and evenness give
\begin{equation*}
\frac12\leq\rho(\xi)\leq e^{2|\xi|},
\quad
|\rho'(\xi)|\leq2e^{2|\xi|}.
\end{equation*}
These bounds are independent of $a$ and $\varepsilon$. Fix $T>0$ and set
$
K_T
:=
\left[\frac12,e^{2T}\right]
\times
\left[-2e^{2T},2e^{2T}\right].
$  
Define
$
Y_{a,\varepsilon}
:=
(\rho_{a,\varepsilon},\rho_{a,\varepsilon}').
$
Then $Y_{a,\varepsilon}$ remains in $K_T$ on $[-T,T]$ and satisfies
$
Y_{a,\varepsilon}'
=
V_{a,\varepsilon}(Y_{a,\varepsilon}),
$
where
\begin{equation*}
V_{a,\varepsilon}(\rho,p)
:=
\left(
p,
\frac{1+p^2}{\rho}
-
\bigl(\varepsilon b(a,\varepsilon)
+a\varepsilon^3\rho^2\bigr)(1+p^2)^{3/2}
\right).
\end{equation*}
The limiting vector field is
$
V_0(\rho,p)
=
\left(p,\frac{1+p^2}{\rho}\right).
$
The function
$
Y_0(\xi):=(\cosh\xi,\sinh\xi)
$
solves $Y_0'=V_0(Y_0)$ with the same initial data
$Y_0(0)=(1,0)$, and also remains in $K_T$ on $[-T,T]$. The parameter bounds and the positive lower bound for $\rho$ on
$K_T$ give a common Lipschitz bound for $V_{a,\varepsilon}$ and
$V_0$ on $K_T$.
Moreover, the bounds defining $K_T$ give
\begin{equation*}
\begin{split}
\sup_{a\in A}
\sup_{(\rho,p)\in K_T}
|V_{a,\varepsilon}(\rho,p)-V_0(\rho,p)|
&\leq
\bigl(b_+\varepsilon+a_*e^{4T}\varepsilon^3\bigr)
(1+4e^{4T})^{3/2}
\\
&\leq C_T(\varepsilon+\varepsilon^3),
\end{split}
\end{equation*}
where $C_T$ is independent of $a$ and $\varepsilon$.

Since $Y_{a,\varepsilon}(0)=Y_0(0)$,
Lemma~\ref{ODE LEMMA} gives
\begin{equation*}
\sup_{a\in A}
\sup_{|\xi|\leq T}
|Y_{a,\varepsilon}(\xi)-Y_0(\xi)|
\leq
C_T(\varepsilon+\varepsilon^3)
\longrightarrow0.
\end{equation*}
after enlarging $C_T$ if necessary.
This proves the uniform $C^1([-T,T])$ convergence. Finally, for $|\xi|\leq T$,
\begin{equation*}
\begin{split}
|\rho_{a,\varepsilon}''(\xi)-\cosh\xi|
&\leq
|V_{a,\varepsilon}(Y_{a,\varepsilon}(\xi))
-V_0(Y_0(\xi))|
\\
&\leq
C_T|Y_{a,\varepsilon}(\xi)-Y_0(\xi)|
+
C_T(\varepsilon+\varepsilon^3).
\end{split}
\end{equation*}
Taking the supremum over $a\in A$ and $|\xi|\leq T$ proves the
uniform convergence of the second derivatives.
Together with the preceding estimate, this gives the asserted
$C^2([-T,T])$ convergence.
\end{proof}
\section{Instability of the Jet Branch}
\subsection{Introduction to Morse index}
\label{subsec:Morse-index}
In this subsection, we define the Morse index under the
volume constraint and explain its geometric meaning.

Let $\Sigma$ be a rotating equilibrium surface, and $Q_{\Sigma,a}$ denote in \eqref{eq:Q}.
A normal perturbation of $\Sigma$ is described by a scalar displacement $\varphi$. We consider smooth compactly supported displacements satisfying the linearized volume constraint and set
\begin{equation*}
\mathcal V_0(\Sigma)
=
\left\{
\varphi\in C_c^\infty(\Sigma):
\int_\Sigma\varphi\,d\sigma=0
\right\}.
\end{equation*}
The constrained Morse index is defined by
\begin{equation*}
\operatorname{ind}(\Sigma)
=
\sup
\left\{
\dim W:
W\subset\mathcal V_0(\Sigma),
\quad
Q_{\Sigma,a}[\varphi]<0
\text{ for every }0\neq\varphi\in W
\right\},
\end{equation*}
where $W$ ranges over finite dimensional linear subspaces
of $\mathcal V_0(\Sigma)$.

For $\mathcal C_{a,\varepsilon}$ defined
above, we restrict the support of the perturbations to
this period and set
\begin{equation*}
\mathcal X_{a,\varepsilon}
=
\left\{
\varphi\in\mathcal V_0(\Sigma_{a,\varepsilon}):
\operatorname{supp}\varphi\Subset\mathcal C_{a,\varepsilon}
\right\}.
\end{equation*}
The constrained Morse index of this period is
\begin{equation}
\operatorname{ind}_{\mathcal C_{a,\varepsilon}}
=
\sup
\left\{
\dim E:
E\subset\mathcal X_{a,\varepsilon},
\quad
Q_{\Sigma_{a,\varepsilon},a}[\varphi]<0
\text{ for every }0\neq\varphi\in E
\right\},
\label{eq:one-cell-index}
\end{equation}
where $E$ ranges over finite dimensional linear subspaces
of $\mathcal X_{a,\varepsilon}$.

The Morse index counts the independent negative directions
in the following precise sense.
For linearly independent
$\varphi_1,\ldots,\varphi_m\in\mathcal V_0(\Sigma)$,
their span is negative definite exactly when
\begin{equation*}
Q_{\Sigma,a}\left[\sum_{j=1}^m c_j\varphi_j\right]<0
\quad
\text{for every }(c_1,\ldots,c_m)\neq(0,\ldots,0).
\end{equation*}
Thus every nonzero combination of these perturbations
must have negative second variation.
This is the analogue of counting the negative eigenvalues
of the Hessian, with multiplicity, in a finite dimensional
variational problem.

An index of zero means that
\begin{equation*}
Q_{\Sigma,a}[\varphi]\geq0
\quad
\text{for every }\varphi\in\mathcal V_0(\Sigma).
\end{equation*}
This is stability in the sense of the second variation.

An infinite index means that, for every positive integer
$N$, there exists an $N$-dimensional admissible subspace
on which the second variation is negative definite.
There is therefore no finite upper bound on the dimension
of such negative subspaces.
We use the term strong instability in this sense of
infinite constrained Morse index.

\subsection{Instability Analysis}
\begin{lem}\label{lem:catenoid-mode}
Let $Q_{\mathrm{cat}}$ denote the quadratic form
\[
Q_{\mathrm{cat}}[v] = 2\pi\int_\R \bigl(v'(\xi)^2 - 2\operatorname{sech}^2\xi\,v(\xi)^2\bigr)\,d\xi.
\]
Then $v_*(\xi)=\operatorname{sech}\xi$ satisfies
\[
Q_{\mathrm{cat}}[v_*] = -4\pi < 0.
\]
In particularly, there exist $T_0>0$, $\delta_0>0$, and a cutoff $w \in C_c^\infty(\R)$ support on $[-2T_0,2T_0]$ such that
\[
Q_{\mathrm{cat}}[w] \le -3\delta_0 < 0.
\]
\end{lem}

\begin{proof}
For $v_* = \operatorname{sech}\xi$, a direct computation gives
\[
-v_*'' - 2\operatorname{sech}^2\xi\,v_* = -v_*.
\]
Integrating by parts yields
\[
Q_{\mathrm{cat}}[v_*]
= 2\pi\int_\R v_*(-v_*'' - 2\operatorname{sech}^2\xi\,v_*)\,d\xi
= -2\pi\int_\R \operatorname{sech}^2\xi\,d\xi
= -4\pi.
\]
Choose a smooth cutoff $\chi_T$ with $\chi_T\equiv 1$ on $[-T,T]$ and $\chi_T\equiv 0$ on $|\xi|\ge 2T$, and set $w_T = \chi_T\operatorname{sech}\xi$. Since $w_T \to v_*$ in $H^1(\R)$, we have $Q_{\mathrm{cat}}[w_T] \to -4\pi$. Choosing $T$ large gives the desired $w$.
\end{proof}

We now transfer this negative direction to the true neck.
\begin{thm}\label{prop:localized-negative}
For
\begin{equation}
Q_{\Sigma_{a,\eps},a}(\varphi)=\int_{\Sigma_{a,\eps}}\left(|\nabla_{\Sigma_{a,\eps}}\varphi|^2-\left(|A|^2-2ar\frac{\partial r}{\partial \nu}\right)\varphi^2\right)\,d\sigma_{\Sigma_{a,\eps}}.
\label{eq:Q}
\end{equation}
There exist a small $\eps_0>0$ and $\delta_1 >0$ such that for every $a \in [0,a_*]$, $0 < \eps \le \eps_1$ there exists a  function $u_{a,\eps} \in C_c^\infty(\Sigma_{a,\eps})$ satisfies
\begin{equation}
Q_{\Sigma_{a,\eps},a}[u_{a,\eps}] \le -2\delta_1 < 0.
\label{eq:u-negative}
\end{equation}
and
\begin{equation}
\int_{\Sigma_{a,\eps}} u_{a,\eps}\,dA = O(\eps^2)
\label{eq:u-mass}
\end{equation}
uniformly in $a \in [0,a_*]$.
\end{thm}
\begin{proof}
For any fixed $T_0>0$, let $\omega$ defined as Lemma \ref{lem:catenoid-mode}.  
Define that
\begin{equation}
u_{a,\eps}\circ X_{a,\eps}(z,\theta) := w(\frac{z}{\eps}),
(z,\theta)\in \R\times \mathbb S^1,
\label{eq:u-def}
\end{equation}
Since $\operatorname{supp} w \subset [-2T_0,2T_0]$, $u_{a,\eps}\in C_c^\infty(\Sigma_{a,\eps})$ with
$
\operatorname{supp}u_{a,\eps}\subset \{|z|\le 2T_0\eps\}.
$
Since
$
X_{a,\eps}(z,\theta)
=
\bigl(r_{a,\eps}(z)\cos\theta,\; r_{a,\eps}(z)\sin\theta,\; z\bigr),
$
By direct calculate, the metric tensor is given by
\begin{equation*}
    (1+r_{a,\eps}'(z)^2)\,dz^2+r_{a,\eps}(z)^2\,d\theta^2,
\end{equation*}
and the area element is
$
d\sigma_{\Sigma_{a,\eps}}=r_{a,\eps}(z)\sqrt{1+r_{a,\eps}'(z)^2}\,dz\,d\theta.
$
Notice that $u_{a,\eps}$ is axisymmetric, then
\[
\partial_z\bigl(u_{a,\eps}\circ X_{a,\eps}\bigr)(z,\theta)=\frac1\eps w'(\frac{z}{\eps}),
\partial_\theta\bigl(u_{a,\eps}\circ X_{a,\eps}\bigr)(z,\theta)=0.
\]
Therefore,
\begin{equation*}
\begin{split}
&\int_{\Sigma_{a,\eps}}
|\nabla_{\Sigma_{a,\eps}}u_{a,\eps}|^2
\,d\sigma_{\Sigma_{a,\eps}}\\
&=\int_{\R}\int_0^{2\pi}
\Bigg[
\frac{r_{a,\eps}(z)}
{\sqrt{1+r_{a,\eps}'(z)^2}}
\left|\partial_z(u_{a,\eps}\circ X_{a,\eps})\right|^2
+\frac{\sqrt{1+r_{a,\eps}'(z)^2}}
{r_{a,\eps}(z)}
\left|\partial_\theta(u_{a,\eps}\circ X_{a,\eps})\right|^2
\Bigg]\,d\theta\,dz\\
&=2\pi\int_{\R}
\frac{r_{a,\eps}(z)}
{\sqrt{1+r_{a,\eps}'(z)^2}}
\left|\frac1\eps w'\left(\frac z\eps\right)\right|^2\,dz\\
&=2\pi\int_{\R}
\frac{r_{a,\eps}(z)}
{\eps^2\sqrt{1+r_{a,\eps}'(z)^2}}
|w'(\frac z\eps)|^2\,dz.
\end{split}
\end{equation*}
Now set $z=\eps\xi$ , notice that
$r_{a,\eps}(z)=\eps\rho_{a,\eps}(\xi)$
and
$r_{a,\eps}'(z)=\rho_{a,\eps}'(\xi)$. Since that $\operatorname{supp}w\subset[-2T_0,2T_0]$, we have
\begin{equation}
\int_{\Sigma_{a,\eps}} |\nabla_{\Sigma_{a,\eps}}u_{a,\eps}|^2\,d\sigma_{\Sigma_{a,\eps}}
=
2\pi\int_{-2T_0}^{2T_0}
\frac{\rho_{a,\eps}(\xi)}{\sqrt{1+\rho_{a,\eps}'(\xi)^2}}
|w'(\xi)|^2\,d\xi.
\label{eq:grad-local}
\end{equation}
Let $\widehat\Sigma_{a,\eps}$ denote the rescaled neck surface with parametrization
\[
\widehat X_{a,\eps}(\xi,\theta)
=
\bigl(\rho_{a,\eps}(\xi)\cos\theta,\; \rho_{a,\eps}(\xi)\sin\theta,\; \xi\bigr).
\]
Then $|A_{\Sigma_{a,\eps}}|^2=\eps^{-2}|A_{\widehat\Sigma_{a,\eps}}|^2$ and
\begin{equation}
\int_{\Sigma_{a,\eps}} |A_{\Sigma_{a,\eps}}|^2u_{a,\eps}^2\,d\sigma_{\Sigma_{a,\eps}}
=
2\pi\int_{-2T_0}^{2T_0}
|A_{\widehat\Sigma_{a,\eps}}|^2
\rho_{a,\eps}(\xi)\sqrt{1+\rho_{a,\eps}'(\xi)^2}\,w(\xi)^2\,d\xi.
\label{eq:A-local}
\end{equation}
Moreover, changing variables $z=\eps\xi$,
we also obtain
\begin{equation}
\begin{split}
&\int_{\Sigma_{a,\eps}}
2ar_{a,\eps}(z)\frac{\partial r_{a,\eps}(z)}{\partial\nu}
u_{a,\eps}^2\,d\sigma_{\Sigma_{a,\eps}}\\
&=-4\pi a\int_{-2T_0\eps}^{2T_0\eps}
\frac{r_{a,\eps}(z)}{\sqrt{1+r_{a,\eps}'(z)^2}}
r_{a,\eps}(z)\sqrt{1+r_{a,\eps}'(z)^2}
\,w\left(\frac{z}{\eps}\right)^2\,dz\\
&=-4\pi a\int_{-2T_0\eps}^{2T_0\eps}
r_{a,\eps}(z)^2w\left(\frac{z}{\eps}\right)^2\,dz\\
&=-4\pi a\eps^3\int_{-2T_0}^{2T_0}
\rho_{a,\eps}(\xi)^2w(\xi)^2\,d\xi.
\end{split}
\label{eq:potential-local}
\end{equation}
By Lemma~\ref{lem:neck-blowup}, we have
$
\rho_{a,\eps}\to \cosh\xi
$
in $C^2([-2T_0,2T_0])$, uniformly for $a\in[0,a_*]$. Then,
\begin{equation}\label{con:1}
\frac{\rho_{a,\eps}}{\sqrt{1+\rho_{a,\eps}'{}^2}}\to 1,  
\end{equation}
uniformly on $[-2T_0,2T_0]$. Notice that,
\[
|A_{\widehat\Sigma_{a,\eps}}|^2
=
\frac{1}{\rho_{a,\eps}^2(1+\rho_{a,\eps}'{}^2)}
+
\frac{\rho_{a,\eps}''{}^2}{(1+\rho_{a,\eps}'{}^2)^3},
\]
Therefore,
\begin{equation}\label{con:2}
   |A_{\widehat\Sigma_{a,\eps}}|^2
\rho_{a,\eps}\sqrt{1+\rho_{a,\eps}'{}^2}
=
\frac{1}{\rho_{a,\eps}\sqrt{1+\rho_{a,\eps}'{}^2}}
+
\frac{\rho_{a,\eps}\rho_{a,\eps}''{}^2}{(1+\rho_{a,\eps}'{}^2)^{5/2}}
\to 2\operatorname{sech}^2\xi 
\end{equation}
uniformly on $[-2T_0,2T_0]$. Then by \eqref{eq:grad-local}--\eqref{eq:potential-local}, we obtain that
\begin{equation*}
    \begin{split}
&\left|Q_{\Sigma_{a,\eps},a}[u_{a,\eps}]-Q_{\mathrm{cat}}[w]\right|
\\&=\Bigg|\int_{\Sigma_{a,\eps}}\left(|\nabla_{\Sigma_{a,\eps}}u_{a,\eps}|^2-\left(|A|^2-2ar_{a,\eps}(z)\frac{\partial r_{a,\eps}(z)}{\partial \nu}\right)u_{a,\eps}^2\right)\,d\sigma_{\Sigma_{a,\eps}}
\\&\quad\quad-2\pi\int_{-2T_0}^{2T_0}
\left(w'(\xi)^2-2\operatorname{sech}^2\xi\,w(\xi)^2\right)\,d\xi\Bigg|
\\&\leq2\pi\int_{-2T_0}^{2T_0}\left|\frac{\rho_{a,\eps}}{\sqrt{1+\rho_{a,\eps}'{}^2}}-1\right||w^\prime(\xi)|^2+4\pi a\eps^3\int_{-2T_0}^{2T_0}\rho_{a,\eps}(\xi)^2 w(\xi)^2\,d\xi
\\&\quad\quad+2\pi\int_{-2T_0}^{2T_0}\left|\frac{1}{\rho_{a,\eps}\sqrt{1+\rho_{a,\eps}'{}^2}}
+
\frac{\rho_{a,\eps}\rho_{a,\eps}''{}^2}{(1+\rho_{a,\eps}'{}^2)^{5/2}}
- 2\operatorname{sech}^2\xi\right||w(\xi)|^2
\\&\leq 2\pi\left\|\frac{\rho_{a,\eps}}{\sqrt{1+\rho_{a,\eps}'{}^2}}-1\right\|_\infty\int_{-2T_0}^{2T_0}|w^\prime(\xi)|^2++4\pi\|\rho_{a,\eps}(\xi)^2\|_\infty a\eps^3\int_{-2T_0}^{2T_0} w(\xi)^2\,d\xi
\\&\quad\quad+2\pi\left\|\frac{1}{\rho_{a,\eps}\sqrt{1+\rho_{a,\eps}'{}^2}}
+
\frac{\rho_{a,\eps}\rho_{a,\eps}''{}^2}{(1+\rho_{a,\eps}'{}^2)^{5/2}}
- 2\operatorname{sech}^2\xi\right\|_\infty\int_{-2T_0}^{2T_0}|w(\xi)|^2
    \end{split}
\end{equation*}
Then by \eqref{con:1} and \eqref{con:2}, Notice that $Q_{\mathrm{cat}}[w]\le -3\delta_0$, Then for $\varepsilon_0$ small enough, we have
\[
Q_{\Sigma_{a,\eps},a}[u_{a,\eps}]\leq -2\delta_0 ,
\]
for all $a\in[0,a_*],\ 0<\eps\le\eps_0$. Thus \eqref{eq:u-negative} holds with $\delta_1:=\delta_0$. Finally,
\[
\int_{\Sigma_{a,\eps}} u_{a,\eps}\,d\sigma_{\Sigma_{a,\eps}}
=
2\pi\eps^2\int_{-2T_0}^{2T_0}
\rho_{a,\eps}(\xi)\sqrt{1+\rho_{a,\eps}'(\xi)^2}\,w(\xi)\,d\xi,
\]
and the integral in $\xi$ is uniformly bounded by the $C^1$ convergence from Lemma~\ref{lem:neck-blowup}. This proves \eqref{eq:u-mass}.
\end{proof}

We now prove Theorem~\ref{main theorem2}.
\begin{proof}[Proof of Theorem~\ref{main theorem2}]
Write $r=r_{a,\varepsilon}$ and $b=b(a,\varepsilon)$.
Recall that $0\leq a\leq a_*$ and $0<b_-\leq b\leq b_+$.
All constants below are independent of $a$ and sufficiently
small $\varepsilon$.

We first prove that the index is at most one. We consider the axisymmetric perturbation first. For
$f\in C_c^\infty(-L,L)$, define
\begin{equation*}
Q_1[f]
=\int_{-L}^{L}\left[
\frac{r}{\sqrt{1+r_z^2}}f_z^2
+\left(
\frac{\sqrt{1+r_z^2}}r
-r\sqrt{1+r_z^2}
\left(|A|^2-2ar\frac{\partial r}{\partial\nu}\right)
\right)f^2\right]dz.
\end{equation*}
Thus
\begin{equation*}
Q_{\Sigma_{a,\varepsilon},a}[f(z)\cos\theta]
=Q_{\Sigma_{a,\varepsilon},a}[f(z)\sin\theta]
=\pi Q_1[f],
\end{equation*}
and
\begin{equation*}
Q_1[f]
=\frac{1}{2\pi}Q_{\Sigma_{a,\varepsilon},a}[f(z)]
+\int_{-L}^{L}\frac{\sqrt{1+r_z^2}}r f^2\,dz.
\end{equation*}

We first assume that $f(0)=0$ and show that
$Q_{\Sigma_{a,\varepsilon},a}[f(z)]\geq0$. Define
\begin{equation*}
h(z)=\frac{r_z(z)}{\sqrt{1+r_z(z)^2}},
\quad z\in(-L,L).
\end{equation*}
By \eqref{eq:ode},
\begin{equation*}
h_z=\frac{r_{zz}}{(1+r_z^2)^{3/2}}
=\frac{1}{r\sqrt{1+r_z^2}}-ar^2-b.
\end{equation*}
Differentiating \eqref{eq:ode} gives
\begin{equation}
-\frac{d}{dz}\left(\frac{r}{\sqrt{1+r_z^2}}h_z\right)
-r\sqrt{1+r_z^2}
\left(|A|^2-2ar\frac{\partial r}{\partial\nu}\right)h=0.
\label{eq:axial-translation-jacobi}
\end{equation}
By the monotonicity of $r$, the function $h$ is nonzero
on $(-L,0)$ and $(0,L)$. Moreover,
\begin{equation*}
h(0)=0,
\quad
h_z(0)=\frac1\varepsilon-a\varepsilon^2-b>0
\end{equation*}
for sufficiently small $\varepsilon$.
If $f(0)=0$, then $f/h$ extends smoothly across $0$.
Multiplying \eqref{eq:axial-translation-jacobi} by $f^2/h$
and integrating by parts, we obtain
\begin{equation*}
\begin{split}
\int_{-L}^{L}
r\sqrt{1+r_z^2}
\left(|A|^2-2ar\frac{\partial r}{\partial\nu}\right)f^2\,dz
=
-\int_{-L}^{L}
\frac{d}{dz}\left(\frac{r}{\sqrt{1+r_z^2}}h_z\right)
\frac{f^2}{h}\,dz
=
\int_{-L}^{L}\frac{r}{\sqrt{1+r_z^2}}
h_z\left(\frac{f^2}{h}\right)_z\,dz.
\end{split}
\end{equation*}
There are no boundary terms, since $f$ vanishes near $\pm L$.
Substituting this identity into
$Q_{\Sigma_{a,\varepsilon},a}[f(z)]$, we obtain
\begin{equation}
\begin{split}
\frac{1}{2\pi}Q_{\Sigma_{a,\varepsilon},a}[f(z)]
&=\int_{-L}^{L}\left[
\frac{r}{\sqrt{1+r_z^2}}f_z^2
-r\sqrt{1+r_z^2}
\left(|A|^2-2ar\frac{\partial r}{\partial\nu}\right)f^2
\right]dz\\
&=\int_{-L}^{L}\frac{r}{\sqrt{1+r_z^2}}
\left[f_z^2-h_z\left(\frac{f^2}{h}\right)_z\right]dz\\
&=\int_{-L}^{L}\frac{rh^2}{\sqrt{1+r_z^2}}
\left|\left(\frac fh\right)_z\right|^2dz
\geq0.
\end{split}
\label{eq:one-cell-ground-state}
\end{equation}
Then,
\begin{equation}
Q_1[f]\geq
\int_{-L}^{L}\frac{\sqrt{1+r_z^2}}r f^2\,dz
\label{eq:one-cell-first-mode-neck-zero}
\end{equation}

We now prove that $Q_1[f]>0$ for every nonzero
$f\in C_c^\infty(-L,L)$.
Let $f_\varepsilon\in C_c^\infty(-L,L)$, to be chosen below, satisfy $f_\varepsilon(0)=1$, then we can find a function $g\in C_c^\infty(-L,L)$ and
$
g(0)=0.
$
such that
\begin{equation*}
f=f(0)f_\varepsilon+g.
\end{equation*}
The preceding estimate gives
\begin{equation*}
Q_1[g]\geq
\int_{-L}^{L}\frac{\sqrt{1+r_z^2}}r g^2\,dz.
\end{equation*}
It remains to estimate $Q_1[f_\varepsilon]$ and the mixed
term. Define that
\begin{equation*}
\mathcal L_1 v
=-\frac r{\sqrt{1+r_z^2}}
\frac{d}{dz}\left(
\frac r{\sqrt{1+r_z^2}}v_z
\right)
+\left[
1-r^2\left(|A|^2-2ar\frac{\partial r}{\partial\nu}\right)
\right]v.
\end{equation*}
Expanding $Q_1[f]$ and integrating by parts we obtain
\begin{equation*}
\begin{split}
Q_1[f]
&=f(0)^2Q_1[f_\varepsilon]+Q_1[g]\\
&\quad+2f(0)\int_{-L}^{L}
\left[
\frac r{\sqrt{1+r_z^2}}(f_\varepsilon)_zg_z
+\left(
\frac{\sqrt{1+r_z^2}}r
-r\sqrt{1+r_z^2}
\left(|A|^2-2ar\frac{\partial r}{\partial\nu}\right)
\right)f_\varepsilon g
\right]dz\\
&=f(0)^2Q_1[f_\varepsilon]+Q_1[g]
+2f(0)\int_{-L}^{L}
\frac{\sqrt{1+r_z^2}}r
(\mathcal L_1f_\varepsilon)g\,dz.
\end{split}
\end{equation*}
By Cauchy--Schwarz and Young's inequalities,
\begin{equation*}
\begin{split}
&2|f(0)|\left|
\int_{-L}^{L}\frac{\sqrt{1+r_z^2}}r
(\mathcal L_1f_\varepsilon)g\,dz
\right|\\
&\quad\leq
2|f(0)|
\left(
\int_{-L}^{L}\frac{\sqrt{1+r_z^2}}r
|\mathcal L_1f_\varepsilon|^2\,dz
\right)^{1/2}
\left(
\int_{-L}^{L}\frac{\sqrt{1+r_z^2}}r g^2\,dz
\right)^{1/2}\\
&\quad\leq
2f(0)^2\int_{-L}^{L}
\frac{\sqrt{1+r_z^2}}r
|\mathcal L_1f_\varepsilon|^2\,dz
+\frac12\int_{-L}^{L}
\frac{\sqrt{1+r_z^2}}r g^2\,dz.
\end{split}
\end{equation*}
Combining this with
$Q_1[g]\geq\int_{-L}^{L}\frac{\sqrt{1+r_z^2}}r g^2\,dz$,
we obtain
\begin{equation*}
\begin{split}
Q_1[f]
\geq f(0)^2\left(
Q_1[f_\varepsilon]
-2\int_{-L}^{L}\frac{\sqrt{1+r_z^2}}r
|\mathcal L_1f_\varepsilon|^2\,dz
\right)+\frac12
\int_{-L}^{L}\frac{\sqrt{1+r_z^2}}r g^2\,dz.
\end{split}
\end{equation*}
Thus it suffices to construct $f_\varepsilon$ such that
\begin{equation*}
Q_1[f_\varepsilon]\geq\frac{b_-}{4}\varepsilon,
\quad
\int_{-L}^{L}\frac{\sqrt{1+r_z^2}}r
|\mathcal L_1f_\varepsilon|^2\,dz
\leq C\varepsilon^2(1+|\log\varepsilon|).
\end{equation*}

Choose a fixed $\delta>0$ sufficiently small that
$2\delta<r(\pm L)$ uniformly and $2b_+\delta+8a_*\delta^3\leq\frac12.
$Take
$\chi\in C^\infty([0,\infty))$ such that
$0\leq\chi\leq1$, $\chi=1$ on $[0,\delta]$, and
$\chi=0$ on $[2\delta,\infty)$. For
$\varepsilon<\delta/2$, define
\begin{equation*}
f_\varepsilon(z)=\frac{\varepsilon\chi(r(z))}{r(z)}.
\end{equation*}
Then $f_\varepsilon\in C_c^\infty(-L,L)$,
 $0\leq f_\varepsilon\leq1$, and $f_\varepsilon(0)=1$. 
 
 We first compute $Q_1[f_\varepsilon]$.
Since $\chi(r(z))$ vanishes near $z=\pm L$, integration
by parts produces no boundary term. Using the definition
of $f_\varepsilon$, \eqref{eq:S}, and \eqref{eq:ode}, we have
\begin{equation*}
\begin{split}
&Q_1[f_\varepsilon]
-\varepsilon^2\int_{-L}^{L}
\frac{|(\chi(r))_z|^2}{r\sqrt{1+r_z^2}}\,dz\\
&=\varepsilon^2\int_{-L}^{L}
\Bigg[
\frac{\chi(r)^2r_z^2}{r^3\sqrt{1+r_z^2}}
-\frac{(\chi(r)^2)_zr_z}{r^2\sqrt{1+r_z^2}}+
\frac{\chi(r)^2\sqrt{1+r_z^2}}{r^3}
\left(
1-r^2\left(|A|^2-2ar\frac{\partial r}{\partial\nu}\right)
\right)
\Bigg]dz\\
&=\varepsilon^2\int_{-L}^{L}\chi(r)^2
\Bigg[
\left(\frac{r_z}{r^2\sqrt{1+r_z^2}}\right)_z
+\frac{r_z^2}{r^3\sqrt{1+r_z^2}}+
\frac{\sqrt{1+r_z^2}}{r^3}
\left(
1-r^2\left(|A|^2-2ar\frac{\partial r}{\partial\nu}\right)
\right)
\Bigg]dz\\
&=\varepsilon^2\int_{-L}^{L}\chi(r)^2
\left[
\frac{r_{zz}}{r^2(1+r_z^2)^{3/2}}
-\frac{r_{zz}^2}{r(1+r_z^2)^{5/2}}
-2a
\right]dz\\
&=\varepsilon^2\int_{-L}^{L}\chi(r)^2
\Bigg[
\frac1{r^2}
\left(\frac1{r\sqrt{1+r_z^2}}-ar^2-b\right)-
\frac{\sqrt{1+r_z^2}}r
\left(\frac1{r\sqrt{1+r_z^2}}-ar^2-b\right)^2
-2a
\Bigg]dz\\
&=\varepsilon^2\int_{-L}^{L}
\frac{\chi(r)^2\sqrt{1+r_z^2}}r
\left[
\frac{b-ar^2}{r\sqrt{1+r_z^2}}-(ar^2+b)^2
\right]dz.
\end{split}
\end{equation*}
Write $c=c_{a,\varepsilon}$, \eqref{eq:S} gives that
\begin{equation*}
\begin{split}
\frac{b-ar^2}{r\sqrt{1+r_z^2}}-(ar^2+b)^2
&=(b-ar^2)
\left(\frac c{r^2}+\frac b2+\frac a4r^2\right)
-(ar^2+b)^2\\
&=\frac{bc}{r^2}
-\left(
\frac{b^2}{2}+ac+\frac{9ab}{4}r^2+\frac{5a^2}{4}r^4
\right).
\end{split}
\end{equation*}
Substituting this into the preceding identity and recalling
$f_\varepsilon=\varepsilon\chi(r)/r$, we obtain
\begin{equation*}
\begin{split}
Q_1[f_\varepsilon]
&=bc\int_{-L}^{L}
\frac{\sqrt{1+r_z^2}}r f_\varepsilon^2\,dz\\
&\quad-\varepsilon^2\int_{-L}^{L}
\frac{\sqrt{1+r_z^2}}r
\left(
\frac{b^2}{2}+ac+\frac{9ab}{4}r^2+\frac{5a^2}{4}r^4
\right)\chi(r)^2\,dz
+\varepsilon^2\int_{-L}^{L}
\frac{|(\chi(r))_z|^2}{r\sqrt{1+r_z^2}}\,dz.
\end{split}
\end{equation*}
 The last term is nonnegative.
We estimate the first term from below and the integral
subtracted in the second term from above. By \eqref{eq:S} and \eqref{eq:chat}
\begin{equation*}
1-\frac1{\sqrt{1+r_z^2}}
=\frac{r-\varepsilon}{r}
\left[1-\frac b2(r+\varepsilon)
-\frac a4(r^3+r^2\varepsilon+r\varepsilon^2+\varepsilon^3)
\right].
\end{equation*}
For $\varepsilon\leq r\leq2\delta$, the choice of $\delta$ gives
\begin{equation*}
\begin{split}
1-\frac b2(r+\varepsilon)
-\frac a4(r^3+r^2\varepsilon+r\varepsilon^2+\varepsilon^3)
\geq1-2b_+\delta-8a_*\delta^3
\geq\frac12.
\end{split}
\end{equation*}
Hence
\begin{equation*}
h^2=1-\frac1{1+r_z^2}
\geq\frac{r-\varepsilon}{2r}
\quad\text{on }\{r\leq2\delta\}.
\end{equation*}
On $(0,L)$, we have
$\sqrt{1+r_z^2}\,dz/r=dr/(rh)$.
Using the symmetry of $r$ and changing variables on $(0,L)$,
we obtain
\begin{equation}
\begin{split}
\int_{\{r\leq2\delta\}}\frac{\sqrt{1+r_z^2}}r\,dz
&=2\int_\varepsilon^{2\delta}\frac{dr}{rh}
\leq2\sqrt2\int_\varepsilon^{2\delta}
\frac{dr}{\sqrt{r(r-\varepsilon)}}\\
&=2\sqrt2\left(
\int_\varepsilon^{2\varepsilon}
\frac{dr}{\sqrt{r(r-\varepsilon)}}
+\int_{2\varepsilon}^{2\delta}
\frac{dr}{\sqrt{r(r-\varepsilon)}}
\right)\\
&=2\sqrt2\int_1^2\frac{dt}{\sqrt{t(t-1)}}
+2\sqrt2\int_{2\varepsilon}^{2\delta}
\frac{dr}{\sqrt{r(r-\varepsilon)}}\\
&\leq2\sqrt2\int_1^2\frac{dt}{\sqrt{t-1}}
+4\int_{2\varepsilon}^{2\delta}\frac{dr}{r}=4\sqrt2+4\log\frac{\delta}{\varepsilon}\\
&\leq C(1+|\log\varepsilon|).
\end{split}
\label{eq:one-cell-first-mode-support-bound}
\end{equation} 
Since $2\varepsilon<\delta$, we have $\chi(r)=1$ for
$\varepsilon\leq r\leq2\varepsilon$.
Using the symmetry of $r$ and $0<h\leq1$ on $(0,L)$,
we obtain
\begin{equation*}
\begin{split}
\int_{-L}^{L}\frac{\sqrt{1+r_z^2}}r f_\varepsilon^2\,dz
&=2\int_0^L\frac{\sqrt{1+r_z^2}}r f_\varepsilon^2\,dz
\geq2\varepsilon^2
\int_{\{0<z<L:\,r(z)\leq2\varepsilon\}}
\frac{\sqrt{1+r_z^2}}{r^3}\,dz\\
&=2\varepsilon^2\int_\varepsilon^{2\varepsilon}
\frac{dr}{r^3h}\geq2\varepsilon^2\int_\varepsilon^{2\varepsilon}
\frac{dr}{r^3}
=\frac34.
\end{split}
\end{equation*}
Combining these estimates and taking $\varepsilon_0$
sufficiently small, notice that on the support of $\chi(r)$ $b^2/2+ac+(9ab/4)r^2+(5a^2/4)r^4$ is uniform bounded and By \eqref{eq:chat},
$\varepsilon/2\leq c\leq\varepsilon$ for sufficiently
small $\varepsilon$, we obtain
\begin{equation}
Q_1[f_\varepsilon]
\geq\frac{3b_-}{8}\varepsilon
-C\varepsilon^2(1+|\log\varepsilon|)
\geq\frac{b_-}{4}\varepsilon.
\label{eq:one-cell-first-mode-trial-positive}
\end{equation}

We next estimate $\mathcal L_1f_\varepsilon$.
Expanding the derivatives and using the profile equation
and its first integral, we obtain
\begin{equation*}
\begin{split}
\mathcal L_1f_\varepsilon
&=\varepsilon\chi(r)
\left[
\frac{bc}{r}
-\left(\frac{b^2}{2}+ac\right)r
-\frac{9ab}{4}r^3-\frac{5a^2}{4}r^5
\right]\\
&\quad-\frac{\varepsilon}{\sqrt{1+r_z^2}}
\frac{d}{dz}\left[
\frac r{\sqrt{1+r_z^2}}(\chi(r))_z
\right]
+\frac{2\varepsilon r_z}{1+r_z^2}(\chi(r))_z.
\end{split}
\end{equation*}
Then the first term is bounded in absolute value by $C\varepsilon$
on $\{r\leq2\delta\}$.
The last two terms are supported where
$\delta\leq r\leq2\delta$. On this set, the first integral gives
\begin{equation*}
\sqrt{1+r_z^2}
\leq\frac{2}{b_-r}
\leq\frac{2}{b_-\delta},
\end{equation*}
and \eqref{eq:ode} yields
\begin{equation*}
|r_{zz}|
\leq\frac{1+r_z^2}{r}
+(b+ar^2)(1+r_z^2)^{3/2}
\leq C.
\end{equation*}
Consequently,
\begin{equation*}
\begin{split}
\left|\frac{d}{dz}
\left(\frac r{\sqrt{1+r_z^2}}\right)\right|
&\leq
\frac{|r_z|}{\sqrt{1+r_z^2}}
+\frac{r|r_zr_{zz}|}{(1+r_z^2)^{3/2}}
\leq C,\\
\left|\frac{d}{dz}\chi(r(z))\right|
+\left|\frac{d^2}{dz^2}\chi(r(z))\right|
&\leq
\|\chi'\|_\infty(|r_z|+|r_{zz}|)
+\|\chi''\|_\infty r_z^2
\leq C.
\end{split}
\end{equation*}
Thus
\begin{equation*}
\begin{split}
&\frac{\varepsilon}{\sqrt{1+r_z^2}}
\left|
\frac{d}{dz}\left(
\frac r{\sqrt{1+r_z^2}}
\frac{d}{dz}\chi(r(z))
\right)
\right|\leq C\varepsilon\left(
\left|\frac{d}{dz}\chi(r(z))\right|
+\left|\frac{d^2}{dz^2}\chi(r(z))\right|
\right)
\leq C\varepsilon,
\end{split}
\end{equation*}
and
\begin{equation*}
\frac{2\varepsilon|r_z|}{1+r_z^2}
\left|\frac{d}{dz}\chi(r(z))\right|
\leq
\varepsilon\left|\frac{d}{dz}\chi(r(z))\right|
\leq C\varepsilon.
\end{equation*}
Here $C$ may depend on the fixed $\delta$ and $\chi$,
but is independent of $a$ and $\varepsilon$. Thus these two terms are bounded in absolute value by $C\varepsilon$. All terms vanish where $r\geq2\delta$, so
\eqref{eq:one-cell-first-mode-support-bound} gives
\begin{equation}
\int_{-L}^{L}\frac{\sqrt{1+r_z^2}}r
|\mathcal L_1f_\varepsilon|^2\,dz
\leq C\varepsilon^2(1+|\log\varepsilon|).
\label{eq:one-cell-first-mode-error}
\end{equation}
Returning to the lower bound for $Q_1[f]$, we conclude that
\begin{equation}
\begin{split}
Q_1[f]
&\geq
\left[
\frac{b_-}{4}\varepsilon
-C\varepsilon^2(1+|\log\varepsilon|)
\right]f(0)^2+\frac12
\int_{-L}^{L}\frac{\sqrt{1+r_z^2}}r g^2\,dz\\
&\geq
\frac{b_-}{8}\varepsilon f(0)^2+\frac12
\int_{-L}^{L}\frac{\sqrt{1+r_z^2}}r g^2\,dz
>0
\label{eq:one-cell-first-mode-positive}
\end{split}
\end{equation}
for sufficiently small $\varepsilon$ and every nonzero $f$,
since $f(0)$ and $g$ cannot both vanish.

We now consider $\varphi\in\mathcal X_{a,\varepsilon}$.
Define
\begin{equation*}
f(z)=\frac1{2\pi}\int_0^{2\pi}
\varphi\bigl(X_{a,\varepsilon}(z,\theta)\bigr)\,d\theta,
\quad
\psi\bigl(X_{a,\varepsilon}(z,\theta)\bigr)
=\varphi\bigl(X_{a,\varepsilon}(z,\theta)\bigr)-f(z).
\end{equation*}
We identify $f$ with the corresponding axisymmetric function
on this period. Both $f$ and $\psi$ are smooth and compactly
supported in this period. Since the angular integrals of
$\psi$ and $\psi_z$ are zero, all mixed terms vanish, and
\begin{equation*}
Q_{\Sigma_{a,\varepsilon},a}[\varphi]
=Q_{\Sigma_{a,\varepsilon},a}[f]
+Q_{\Sigma_{a,\varepsilon},a}[\psi].
\end{equation*}
The Poincar\'e inequality on the circle gives
$\int_0^{2\pi}\psi_\theta^2\,d\theta
\geq\int_0^{2\pi}\psi^2\,d\theta$.
Thus, we obtain
\begin{equation*}
\begin{split}
Q_{\Sigma_{a,\varepsilon},a}[\psi]
&=\int_{-L}^{L}\int_0^{2\pi}
\Bigg[
\frac r{\sqrt{1+r_z^2}}\psi_z^2
+\frac{\sqrt{1+r_z^2}}r\psi_\theta^2-r\sqrt{1+r_z^2}
\left(|A|^2-2ar\frac{\partial r}{\partial\nu}\right)
\psi^2
\Bigg]\,d\theta\,dz\\
&\geq\int_{-L}^{L}\int_0^{2\pi}
\Bigg[
\frac r{\sqrt{1+r_z^2}}\psi_z^2+\left(
\frac{\sqrt{1+r_z^2}}r
-r\sqrt{1+r_z^2}
\left(|A|^2-2ar\frac{\partial r}{\partial\nu}\right)
\right)\psi^2
\Bigg]\,d\theta\,dz\\
&=\int_0^{2\pi}Q_1[\psi(\cdot,\theta)]\,d\theta.
\end{split}
\end{equation*}
For every fixed $\theta$, the function
$z\mapsto\psi(z,\theta)$ belongs to $C_c^\infty(-L,L)$,
since $\psi$ is smooth and compactly supported this period.
Thus \eqref{eq:one-cell-first-mode-positive} applies and gives
\begin{equation*}
Q_1[\psi(\cdot,\theta)]\geq0,
\end{equation*}
for every $\theta\in[0,2\pi]$. Consequently,
\begin{equation*}
Q_{\Sigma_{a,\varepsilon},a}[\psi]
\geq\int_0^{2\pi}Q_1[\psi(\cdot,\theta)]\,d\theta
\geq0.
\end{equation*}
Since $Q_{\Sigma_{a,\varepsilon},a}[\psi]\geq0$,
the decomposition gives
\begin{equation*}
Q_{\Sigma_{a,\varepsilon},a}[\varphi]
\geq Q_{\Sigma_{a,\varepsilon},a}[f].
\end{equation*}
To apply the axisymmetric estimate to $f$, suppose that
$\varphi$ satisfies the linear condition
\begin{equation*}
\int_0^{2\pi}
\varphi\bigl(X_{a,\varepsilon}(0,\theta)\bigr)\,d\theta=0.
\end{equation*}
By the definition of the angular average $f$, this gives
\begin{equation*}
f(0)=\frac1{2\pi}\int_0^{2\pi}
\varphi\bigl(X_{a,\varepsilon}(0,\theta)\bigr)\,d\theta=0.
\end{equation*}
Therefore, \eqref{eq:one-cell-ground-state} yields
\begin{equation*}
Q_{\Sigma_{a,\varepsilon},a}[\varphi]
\geq Q_{\Sigma_{a,\varepsilon},a}[f]
\geq0.
\end{equation*}
Define the linear functional
\begin{equation*}
\ell(\varphi)
=\int_0^{2\pi}
\varphi\bigl(X_{a,\varepsilon}(0,\theta)\bigr)\,d\theta.
\end{equation*}
Let $E\subset\mathcal X_{a,\varepsilon}$ be any
finite dimensional subspace in which the quadratic form
is negative definite, so that for every $\varphi\in E\setminus\{0\}$.
\begin{equation*}
Q_{\Sigma_{a,\varepsilon},a}[\varphi]<0
\end{equation*}
Therefore, for any $\varphi\in\ker(\ell|_E)$, $Q_{\Sigma_{a,\varepsilon},a}[\varphi]\geq0$ then $\varphi=0.$Thus $\ker(\ell|_E)=\{0\}$, and the rank-nullity formula gives
\begin{equation*}
\dim E
=\dim\ker(\ell|_E)+\dim\ell(E)
=0+\dim\ell(E)
\leq\dim\mathbb R
=1.
\end{equation*}
Taking the supremum over all such negative definite
subspaces $E$, we conclude that
\begin{equation}
\operatorname{ind}_{\mathcal C_{a,\varepsilon}}
=\sup_E\dim E
\leq1.
\label{eq:one-cell-index-upper}
\end{equation}

We next construct a negative direction in
$\mathcal X_{a,\varepsilon}$. Let $u_{a,\varepsilon}$ be
the function defined in \eqref{eq:u-def}. By
\eqref{eq:u-negative} and \eqref{eq:u-mass},
\begin{equation}
\begin{split}
\operatorname{supp}u_{a,\varepsilon}
&\subset\{|z|\leq2T_0\varepsilon\},\\
Q_{\Sigma_{a,\varepsilon},a}[u_{a,\varepsilon}]
&\leq-2\delta_1,
\quad
\left|\int_{\Sigma_{a,\varepsilon}}u_{a,\varepsilon}\,dA\right|
\leq C\varepsilon^2.
\end{split}
\label{eq:one-cell-neck-input}
\end{equation}
Let $\delta_B$ be given by Lemma~\ref{lem:macro-bulge}.
Choose $\eta_-\in C_c^\infty((-3/4,-1/4))$ such that
$0\leq\eta_-\leq1$ and $\eta_-=1$ on $[-5/8,-3/8]$.
Define
\begin{equation}
\psi^-_{a,\varepsilon}
\bigl(X_{a,\varepsilon}(z,\theta)\bigr)
=\eta_-\left(\frac{z-L}{\delta_B}\right).
\label{eq:one-cell-one-sided-cutoff}
\end{equation}
Its support lies in
$L-3\delta_B/4<z<L-\delta_B/4$.
On this set, \eqref{eq:bulge-lower} and the uniform upper
bound for $r$ give $R_*/2\leq r\leq2R^*$.
Since $\eta_-=1$ on $[-5/8,-3/8]$,
\begin{equation}
\int_{\Sigma_{a,\varepsilon}}\psi^-_{a,\varepsilon}\,dA
\geq2\pi\int_{L-5\delta_B/8}^{L-3\delta_B/8}
r\sqrt{1+r_z^2}\,dz
\geq\frac{\pi R_*\delta_B}{4}.
\label{eq:one-cell-bulge-input}
\end{equation}
Moreover,
$|A|^2-2ar\partial_\nu r
=|A|^2+2ar/\sqrt{1+r_z^2}\geq0$, and hence
\begin{equation}
\begin{split}
Q_{\Sigma_{a,\varepsilon},a}[\psi^-_{a,\varepsilon}]
&\leq\int_{\Sigma_{a,\varepsilon}}
|\nabla_{\Sigma_{a,\varepsilon}}\psi^-_{a,\varepsilon}|^2\,dA\\
&=\frac{2\pi}{\delta_B^2}
\int_{L-3\delta_B/4}^{L-\delta_B/4}
\frac{r}{\sqrt{1+r_z^2}}
\left|\eta_-'\left(\frac{z-L}{\delta_B}\right)\right|^2dz
\leq C.
\end{split}
\label{eq:one-cell-bulge-energy}
\end{equation}
Since $\delta_B<L$ and $L\geq P_*/2$,
\begin{equation*}
L-\frac{3\delta_B}{4}>\frac L4\geq\frac{P_*}{8}.
\end{equation*}
Choose $\varepsilon_{\mathrm{ax}}$ small enough to satisfy
the preceding estimates and
$2T_0\varepsilon_{\mathrm{ax}}<P_*/8$.
Then the supports of $u_{a,\varepsilon}$ and
$\psi^-_{a,\varepsilon}$ are disjoint and compactly contained
in $\mathcal C_{a,\varepsilon}$.

To make the integral zero, define
\begin{equation*}
\lambda^-_{a,\varepsilon}
=\frac{\displaystyle\int_{\Sigma_{a,\varepsilon}}
u_{a,\varepsilon}\,dA}
{\displaystyle\int_{\Sigma_{a,\varepsilon}}
\psi^-_{a,\varepsilon}\,dA},
\quad
\widetilde u^-_{a,\varepsilon}
=u_{a,\varepsilon}
-\lambda^-_{a,\varepsilon}\psi^-_{a,\varepsilon}.
\end{equation*}
By \eqref{eq:one-cell-neck-input} and
\eqref{eq:one-cell-bulge-input},
\begin{equation*}
|\lambda^-_{a,\varepsilon}|\leq C\varepsilon^2,
\quad
\int_{\Sigma_{a,\varepsilon}}\widetilde u^-_{a,\varepsilon}\,dA
=0.
\end{equation*}
Thus $\widetilde u^-_{a,\varepsilon}\in\mathcal X_{a,\varepsilon}$.
The supports are disjoint, so
\begin{equation*}
\begin{split}
Q_{\Sigma_{a,\varepsilon},a}[\widetilde u^-_{a,\varepsilon}]
&=Q_{\Sigma_{a,\varepsilon},a}[u_{a,\varepsilon}]
+(\lambda^-_{a,\varepsilon})^2
Q_{\Sigma_{a,\varepsilon},a}[\psi^-_{a,\varepsilon}]\\
&\leq-2\delta_1+C\varepsilon^4<0
\end{split}
\end{equation*}
after decreasing $\varepsilon_{\mathrm{ax}}$ further.
Together with \eqref{eq:one-cell-index-upper}, this proves
\begin{equation}
\operatorname{ind}_{\mathcal C_{a,\varepsilon}}=1.
\label{eq:one-cell-full-index}
\end{equation}

It remains to prove that the complete jet has infinite
constrained Morse index. For each $k\in\mathbb Z$, define
\begin{equation*}
\varphi_{a,\varepsilon}^{(k)}
\bigl(X_{a,\varepsilon}(z,\theta)\bigr)
=\widetilde u^-_{a,\varepsilon}
\bigl(X_{a,\varepsilon}(z-kP(a,\varepsilon),\theta)\bigr).
\end{equation*}
By periodicity and a change of variables,
\begin{equation*}
\int_{\Sigma_{a,\varepsilon}}\varphi_{a,\varepsilon}^{(k)}\,dA=0,
\quad
Q_{\Sigma_{a,\varepsilon},a}[\varphi_{a,\varepsilon}^{(k)}]
=Q_{\Sigma_{a,\varepsilon},a}[\widetilde u^-_{a,\varepsilon}]<0.
\end{equation*}
Since $\widetilde u^-_{a,\varepsilon}$ is compactly supported
in one period, these translated functions have pairwise
disjoint supports. Therefore, for every $N\geq1$ and every
nonzero $(c_0,\ldots,c_{N-1})\in\mathbb R^N$,
\begin{equation*}
\begin{split}
Q_{\Sigma_{a,\varepsilon},a}
\left[\sum_{k=0}^{N-1}c_k\varphi_{a,\varepsilon}^{(k)}\right]
&=\sum_{k=0}^{N-1}c_k^2
Q_{\Sigma_{a,\varepsilon},a}[\varphi_{a,\varepsilon}^{(k)}]\\
&=Q_{\Sigma_{a,\varepsilon},a}[\widetilde u^-_{a,\varepsilon}]
\sum_{k=0}^{N-1}c_k^2<0.
\end{split}
\end{equation*}
These functions span an $N$-dimensional negative subspace
of $\mathcal V_0(\Sigma_{a,\varepsilon})$. Since $N$ is arbitrary,
\begin{equation*}
\operatorname{ind}(\Sigma_{a,\varepsilon})=+\infty.
\end{equation*}
This completes the proof.
\end{proof}
We now construct a single negative direction with connected support across any prescribed periods. 
\begin{prop}
\label{prop:spanning-negative-direction}
Let $\Sigma=\Sigma_{a,\varepsilon}$ be the rotating jet in Theorem~\ref{main theorem2}. For each integer $N\geq2$, set
$
I_N=(-L,(N-1)P+L)
$
and
$
\mathcal C^{(N)}_{a,\varepsilon}
=\left\{X_{a,\varepsilon}(z,\theta):
z\in I_N,\ 0\leq\theta<2\pi\right\}.
$
Then, there exist a real-valued function $f_N\in C_c^\infty(I_N)$, such that
the axisymmetric perturbation
$
\varphi_N\bigl(X_{a,\varepsilon}(z,\theta)\bigr):=f_N(z)
$
satisfies
\begin{equation}
\int_\Sigma\varphi_N\,d\sigma_\Sigma=0,
\quad
Q_{\Sigma,a}[\varphi_N]<0.
\label{eq:spanning-negative-conclusion}
\end{equation}
Moreover,
\begin{equation}
\operatorname{supp}f_N=[\alpha,\beta],
\quad
\#\{z\in(\alpha,\beta):f_N(z)=0\}<\infty,
\label{eq:spanning-support-conclusion}
\end{equation}
where $\alpha,\beta$ are two constants satisfies
\begin{equation*}
-L<\alpha<0,
\quad
(N-1)P<\beta<(N-1)P+L.
\end{equation*}
In particular, $\operatorname{supp}\varphi_N$ is connected,
and $\varphi_N$ is not identically zero in any of the $N$ periods.
\end{prop}

\begin{proof}
By the construction in the proof of Theorem~\ref{main theorem2}, there exists a real-valued function $f_*\in C_c^\infty(-L,L)$ satisfying
\begin{equation}
\int_{-L}^{L}r\sqrt{1+r_z^2}f_*\,dz=0,
\quad
Q_{\Sigma,a}[f_*]=-\kappa<0,
\label{eq:spanning-one-cell-input}
\end{equation}
where $\kappa>0$ may depend on $a$ and $\varepsilon$. Extend $f_*$ by zero to $\mathbb R$ and set
\begin{equation*}
F_N(z)=\sum_{j=0}^{N-1}f_*(z-jP).
\end{equation*}
The translated functions have disjoint supports contained in $(jP-L,jP+L)$. By periodicity,
\begin{equation}
\begin{split}
\int_{I_N}r\sqrt{1+r_z^2}F_N\,dz
&=\sum_{j=0}^{N-1}\int_{jP-L}^{jP+L}
r\sqrt{1+r_z^2}f_*(z-jP)\,dz\\
&=N\int_{-L}^{L}r\sqrt{1+r_z^2}f_*\,dz=0,\\
Q_{\Sigma,a}[F_N]
&=\sum_{j=0}^{N-1}Q_{\Sigma,a}[f_*(\cdot-jP)]
=NQ_{\Sigma,a}[f_*]=-N\kappa.
\end{split}
\label{eq:spanning-repeated-test}
\end{equation}
We will modify $F_N$ while preserving the first equality and the
strict negativity in the second.

Choose $\alpha,\beta$ as in the statement so that
$\operatorname{supp}F_N\subset(\alpha,\beta)$, and put
$I=(\alpha,\beta)$.
Choose $\chi\in C_c^\infty(\mathbb R)$ satisfying
$
0\leq\chi\leq1,
$
$\operatorname{supp}\chi=[\alpha,\beta],$
$
\chi>0\text{ on }I,
$
with $\chi=1$ on a neighborhood of $\operatorname{supp}F_N$.
Then
\begin{equation}
\chi F_N=F_N,
\quad
\int_Ir\sqrt{1+r_z^2}\chi F_N\,dz=0.
\label{eq:spanning-cutoff}
\end{equation}

Let $\delta>0$ be chosen below. By polynomial approximation, there
is a real polynomial $P_\delta$ such that
\begin{equation}
\|P_\delta-F_N\|_{L^\infty(I)}\leq\delta,
\quad
\|P_\delta'-F_N'\|_{L^\infty(I)}\leq\delta.
\label{eq:spanning-polynomial-approximation}
\end{equation}
To impose the volume constraint, set
\begin{equation*}
c_\delta=\frac{\int_I r\sqrt{1+r_z^2}\chi P_\delta\,dz}
{\int_I r\sqrt{1+r_z^2}\chi\,dz}.
\end{equation*}
Since $r\sqrt{1+r_z^2}\chi>0$ on $I$, the denominator is positive.
By \eqref{eq:spanning-cutoff},
\begin{equation}
\begin{split}
|c_\delta|
&=\left|\frac{\int_I r\sqrt{1+r_z^2}\chi(P_\delta-F_N)\,dz}
{\int_I r\sqrt{1+r_z^2}\chi\,dz}\right|
\leq\|P_\delta-F_N\|_{L^\infty(I)}
\leq\delta,\\
&\int_I r\sqrt{1+r_z^2}\chi(P_\delta-c_\delta)\,dz=0.
\end{split}
\label{eq:spanning-mean-correction}
\end{equation}
Define
\begin{equation}
f_N(z)=\chi(z)\bigl(P_\delta(z)-c_\delta\bigr),
\quad z\in\mathbb R,
\label{eq:spanning-final-function}
\end{equation}
and define the axisymmetric function
$\varphi_N\in C_c^\infty(\Sigma)$ by
\begin{equation*}
\varphi_N\bigl(X_{a,\varepsilon}(z,\theta)\bigr)=f_N(z).
\end{equation*}
By \eqref{eq:spanning-mean-correction},
\begin{equation*}
\begin{split}
\int_\Sigma\varphi_N\,d\sigma_\Sigma
&=2\pi\int_I r\sqrt{1+r_z^2}f_N\,dz\\
&=2\pi\int_I r\sqrt{1+r_z^2}
\chi(P_\delta-c_\delta)\,dz
=0.
\end{split}
\end{equation*}

It remains to check the negative sign of the quadratic form.
Set $e=f_N-F_N$. Since $\chi F_N=F_N$,
\begin{equation*}
\begin{split}
e&=\chi(P_\delta-F_N-c_\delta),\\
e'&=\chi'(P_\delta-F_N-c_\delta)
+\chi(P_\delta'-F_N').
\end{split}
\end{equation*}
Consequently,
\begin{equation*}
\begin{split}
\|e\|_{L^\infty(I)}
&\leq
\|P_\delta-F_N\|_{L^\infty(I)}+|c_\delta|
\leq2\delta,\\
\|e'\|_{L^\infty(I)}
&\leq
\|\chi'\|_{L^\infty(I)}
\left(\|P_\delta-F_N\|_{L^\infty(I)}+|c_\delta|\right)
+\|P_\delta'-F_N'\|_{L^\infty(I)}\\
&\leq
\bigl(2\|\chi'\|_{L^\infty(I)}+1\bigr)\delta.
\end{split}
\end{equation*}
Therefore,
\begin{equation}
\begin{split}
\|e\|_{H^1(I)}
&\leq\sqrt{\beta-\alpha}
\left(\|e\|_{L^\infty(I)}+\|e'\|_{L^\infty(I)}\right)\\
&\leq\sqrt{\beta-\alpha}
\bigl(3+2\|\chi'\|_{L^\infty(I)}\bigr)\delta
\leq C\delta.
\end{split}
\label{eq:spanning-error-bound}
\end{equation}
Expanding the quadratic form and applying the Cauchy--Schwarz
inequality, we obtain
\begin{equation}
\begin{split}
&\left|Q_{\Sigma,a}[f_N]-Q_{\Sigma,a}[F_N]\right|\\
&=2\pi\left|\int_I\left[
\frac{r}{\sqrt{1+r_z^2}}(2F_N'e'+e'^2)
-r\sqrt{1+r_z^2}
\left(|A|^2-2ar\frac{\partial r}{\partial\nu}\right)
(2F_Ne+e^2)\right]dz\right|\\
&\leq C\left[
2\|F_N'\|_{L^2(I)}\|e'\|_{L^2(I)}+\|e'\|_{L^2(I)}^2
+2\|F_N\|_{L^2(I)}\|e\|_{L^2(I)}+\|e\|_{L^2(I)}^2
\right]\\
&\leq C\|e\|_{H^1(I)}
\left(2\|F_N\|_{H^1(I)}+\|e\|_{H^1(I)}\right)\\
&\leq C\delta\left(\|F_N\|_{H^1(I)}+\delta\right).
\end{split}
\label{eq:spanning-quadratic-error}
\end{equation}
Here $C$ is independent of $\delta$, with $a$, $\varepsilon$,
$N$, and $\chi$ fixed. Choose $\delta>0$ so small that
\begin{equation*}
C\delta\left(\|F_N\|_{H^1(I)}+\delta\right)
<\frac{N\kappa}{2}.
\end{equation*}
Then
\begin{equation*}
\begin{split}
Q_{\Sigma,a}[f_N]
&\leq Q_{\Sigma,a}[F_N]
+\left|Q_{\Sigma,a}[f_N]-Q_{\Sigma,a}[F_N]\right|\\
&\leq-N\kappa+\frac{N\kappa}{2}
=-\frac{N\kappa}{2}<0.
\end{split}
\end{equation*}

Since $Q_{\Sigma,a}[f_N]<0$, we have $f_N\not\equiv0$.
Thus $P_\delta-c_\delta$ is a nonzero polynomial and has
only finitely many roots. Since $\chi>0$ on $I$,
\begin{equation*}
\#\{z\in I:f_N(z)=0\}
=
\#\{z\in I:P_\delta(z)-c_\delta=0\}
<\infty.
\end{equation*}
Since the zero set of $f_N$ in $I$ is finite,
\begin{equation*}
\operatorname{supp}f_N
=
\overline{\{z\in I:f_N(z)\neq0\}}
=
[\alpha,\beta].
\end{equation*}
The function $f_N$ is smooth on $\mathbb R$ and
$[\alpha,\beta]\Subset I_N$. Hence
$\varphi_N\in C_c^\infty(\mathcal C^{(N)}_{a,\varepsilon})$.
By the definition of $\varphi_N$,
\begin{equation*}
\begin{split}
\operatorname{supp}\varphi_N
&=
\overline{
\left\{
X_{a,\varepsilon}(z,\theta):
z\in I,\ f_N(z)\neq0,\ 0\leq\theta<2\pi
\right\}
}^{\,\Sigma}\\
&=
\left\{
X_{a,\varepsilon}(z,\theta):
\alpha\leq z\leq\beta,\ 0\leq\theta<2\pi
\right\}.
\end{split}
\end{equation*}
This set is the continuous image of the connected rectangle
$[\alpha,\beta]\times[0,2\pi]$, and is therefore connected.
Moreover, each interval $(jP-L,jP+L)$ contains a nonempty
open subinterval of $I$. Since $f_N$ has only finitely
many zeros in $I$,
\begin{equation*}
\int_{jP-L}^{jP+L}f_N(z)^2\,dz>0
\quad\text{for }j=0,\ldots,N-1.
\end{equation*}
Thus $\varphi_N$ is not identically zero in any of the
$N$ periods. This proves the proposition.
\end{proof}

\section{Stability of the rotating drops}
\label{linear stability}
In this section, we want to prove the linear stability of rotating drops, the main proposition here is 
\begin{prop}\label{thm:incompressible-stability-oblate}
Assume that $0<\omega<\omega^*$. Let $\eta\geq0$, and let
$(u,\varphi,q)$ be a smooth solution of the linearized system \eqref{linearized equation} on a time interval $I$ with $0\in I$. Assume that the
initial data satisfy
\begin{equation*}
\int_M\varphi(0)\,d\sigma_M=0,
\quad
\int_Mx_i\varphi(0)\,d\sigma_M=0,
\quad i=1,2,3,
\end{equation*}
and
\begin{equation*}
\int_\Omega u(0)\,dx=0.
\end{equation*}
Then, for every $s,t\in I$ with $s\leq t$, the following energy identity holds
\begin{equation*}
\int_\Omega |u(t)|^2\,dx
+
Q(\varphi(t))
+
4\eta
\int_s^t\int_\Omega |D(u(\tau))|^2\,dx\,d\tau
=
\int_\Omega |u(s)|^2\,dx
+
Q(\varphi(s)).
\end{equation*}
Consequently, for every $t\in I$ with $t\geq0$, we have
\begin{equation*}
\|u(t)\|_{L^2(\Omega)}^2
+
\|\varphi(t)\|_{H^1(M)}^2
\leq
C
\left(
\int_\Omega |u(0)|^2\,dx
+
Q(\varphi(0))
\right),
\end{equation*}
where $C$ is independent of $t$.
\end{prop}
\subsection{The linearized incompressible equations}
We now turn to the linearized incompressible equations about the
axisymmetric rotating equilibrium $(\Omega,v_0,p_0)$, where
$
v_0=\omega e_3\times x,
p_0=\frac{\omega^2}{2}r^2+\lambda,
$
and $p_0=H$ on $M=\partial\Omega$. Define
$
D_\omega:=\partial_t+v_0\cdot\nabla,
$
and it becomes
$
D_\omega=\partial_t+\omega\partial_\theta
$
on $M$. As before, $\eta\geq0$ denotes the viscosity coefficient.
The cases $\eta=0$ and $\eta>0$ correspond to Euler and
Navier--Stokes, respectively.

Let $\Phi_\varepsilon(t):\Omega\to\Omega_\varepsilon(t)$ be a smooth
family of diffeomorphisms with $\Phi_0(t)=\operatorname{Id}$ and,
for $x\in M$,
\begin{equation*}
\Phi_\varepsilon(t,x)
=
x+\varepsilon\varphi(t,x)\nu(x).
\end{equation*}
Let $v^\varepsilon,p^\varepsilon$ be smooth perturbed velocity and
pressure fields, with $v^0=v_0$ and $p^0=p_0$.
Define
$
u
=
\left.\frac{d}{d\varepsilon}\right|_{\varepsilon=0}
\left[
(v^\varepsilon-v_0)\circ\Phi_\varepsilon
\right],
$
and
$
q
=
\left.\frac{d}{d\varepsilon}\right|_{\varepsilon=0}
\left[
(p^\varepsilon-p_0)\circ\Phi_\varepsilon
\right].
$
All derivatives with respect to $\varepsilon$ are taken at fixed
physical time $t$.
On $M$, these definitions give
\begin{equation}\label{eq:velocity-boundary-variation}
\left.\frac{d}{d\varepsilon}\right|_{\varepsilon=0}
(v^\varepsilon\circ\Phi_\varepsilon)
=
u+\varphi\frac{\partial v_0}{\partial\nu},
\end{equation}
and
\begin{equation}\label{eq:pressure-boundary-variation}
\left.\frac{d}{d\varepsilon}\right|_{\varepsilon=0}
(p^\varepsilon\circ\Phi_\varepsilon)
=
q+\varphi\frac{\partial p_0}{\partial\nu}.
\end{equation}

Let $\nu^\varepsilon$ and $H^\varepsilon$ be the inward unit normal
and mean curvature of $\partial\Omega_\varepsilon(t)$.
Their variations at $\Phi_\varepsilon(t,x)$,
satisfy
$
\delta\nu=-\nabla_M\varphi,
\delta H=\Delta_M\varphi+|A|^2\varphi.
$
Since $\nabla v_0$ is skew-symmetric,
the linearized kinematic condition is
\begin{equation}\label{eq:kinematic-pullback}
\begin{split}
\partial_t\varphi
=
\left(u+\varphi\frac{\partial v_0}{\partial\nu}\right)\cdot\nu
+
v_0\cdot\delta\nu
=
u\cdot\nu-v_0\cdot\nabla_M\varphi.
\end{split}
\end{equation}
Hence $D_\omega\varphi=u\cdot\nu$ on $M$.

On $\partial\Omega_\varepsilon(t)$, the dynamic boundary condition is
\begin{equation}\label{eq:stress-perturbed}
(p^\varepsilon I-2\eta D(v^\varepsilon))\nu^\varepsilon
=
H^\varepsilon\nu^\varepsilon,
\end{equation}
where $D(v)=\frac12(\nabla v+(\nabla v)^T)$.
Evaluating \eqref{eq:stress-perturbed} at $\Phi_\varepsilon(t,x)$
and differentiating at $\varepsilon=0$, we obtain
\begin{equation}\label{eq:stress-variation}
\left(q+\varphi\frac{\partial p_0}{\partial\nu}\right)\nu
-2\eta D(u)\nu+p_0\delta\nu
=
\delta H\,\nu+H\delta\nu.
\end{equation}
Here we used \eqref{eq:pressure-boundary-variation} and $D(v_0)=0$.
Since $p_0=H$ on $M$, the terms containing $\delta\nu$ cancel.
Moreover, notice that
$
\frac{\partial p_0}{\partial\nu}
=
\frac{\omega^2}{2}\frac{\partial(r^2)}{\partial\nu}
=
\omega^2r\frac{\partial r}{\partial\nu}.
$
Then we get the following identity
\begin{equation}\label{eq:stress-linearized}
(qI-2\eta D(u))\nu
=
\left(
\Delta_M\varphi+|A|^2\varphi
-
\omega^2r\frac{\partial r}{\partial\nu}\varphi
\right)\nu.
\end{equation}
Define
\begin{equation*}
\mathcal L_\omega
:=
-\Delta_M
-
\left(
|A|^2-\omega^2r\frac{\partial r}{\partial\nu}
\right).
\end{equation*}
Using \eqref{eq:stress-linearized}, we write the linearized system as
\begin{equation}
\begin{cases}
D_\omega u+(u\cdot\nabla)v_0+\nabla q-\eta\Delta u=0,
& x\in\Omega,\\[1mm]
\nabla\cdot u=0,
& x\in\Omega,\\[1mm]
D_\omega\varphi=u\cdot\nu,
& x\in M,\\[1mm]
(qI-2\eta D(u))\nu=-\mathcal L_\omega\varphi\,\nu,
& x\in M.
\end{cases}
\label{linearized equation}
\end{equation}
For $\eta=0$, the tangential condition is identically satisfied,
and the normal condition reduces to
$q=-\mathcal L_\omega\varphi$.

By integration by parts and \eqref{compact_Q},
\begin{equation*}
\begin{split}
\int_M\varphi\mathcal L_\omega\varphi\,d\sigma_M
&=-\int_M\varphi\Delta_M\varphi\,d\sigma_M
-\int_M
\left(
|A|^2-\omega^2r\frac{\partial r}{\partial\nu}
\right)\varphi^2\,d\sigma_M\\
&=\int_M
\left[
|\nabla_M\varphi|^2
-\left(
|A|^2-\omega^2r\frac{\partial r}{\partial\nu}
\right)\varphi^2
\right]\,d\sigma_M
=Q(\varphi).
\end{split}
\end{equation*}

The differential identity will be used later; see \cite[Lemma~4.2.1]{Han2016}
\begin{lem}\label{lem:laplacian-normal}
Let $M\subset\mathbb R^3$ be a smooth embedded surface with
unit normal $\nu$ and induced metric $g$. Let $A$ denote the
second fundamental form with respect to $\nu$, and let
$H=\operatorname{tr}_g A$ be the mean curvature. Then, the unit normal $\nu$ satisfies
\begin{equation*}
\Delta_M\nu+|A|^2\nu=-\nabla_M H,
\end{equation*}
where $\nabla_M H$ is the tangential gradient of $H$.
\end{lem}
\subsection{Stability Analysis}
We next show that the constraints are preserved by the
linearized equations. We then derive the energy identity
and use the coercivity of $Q$ to prove linear stability.
\begin{lem}\label{lem:propagation-constraints}\label{lem:NS-propagation-constraints}
Let $\Omega$ be the smooth bounded axisymmetric equilibrium domain,
and let $M=\partial\Omega$. Let $\eta\geq0$, and let $(u,\varphi,q)$
be a smooth solution of the unified linearized system on a time
interval $I$ containing $0$. Assume that the initial data satisfy
\begin{equation*}
\int_M\varphi(0)\,d\sigma_M=0,
\quad
\int_M x_i\varphi(0)\,d\sigma_M=0,
\quad i=1,2,3,
\end{equation*}
and
\begin{equation*}
\int_\Omega u(0)\,dx=0.
\end{equation*}
Then, for every $t\in I$, it holds that
\begin{equation*}
\int_M\varphi(t)\,d\sigma_M=0,
\quad
\int_M x_i\varphi(t)\,d\sigma_M=0,
\quad i=1,2,3,
\end{equation*}
and
\begin{equation*}
\int_\Omega u(t)\,dx=0.
\end{equation*}
\end{lem}

\begin{proof}
Define
\begin{equation*}
m(t):=\int_M\varphi(t)\,d\sigma_M,
\quad
a_i(t):=\int_M x_i\varphi(t)\,d\sigma_M,
\quad
b_i(t):=\int_\Omega u_i(t)\,dx.
\end{equation*}
Since rotations about the axis preserve $M$ and its area measure,
integration by parts with respect to $\partial_\theta$ produces
no boundary term. The kinematic condition therefore gives
\begin{equation*}
\begin{split}
m'(t)
&=
\int_M u\cdot\nu\,d\sigma_M
-
\omega\int_M\partial_\theta\varphi\,d\sigma_M
\\
&=
-\int_\Omega\nabla\cdot u\,dx
=
0,
\end{split}
\end{equation*}
where the minus sign follows from the inward normal convention. Similarly, using $\nabla\cdot u=0$, we obtain
\begin{equation*}
\begin{split}
a_i'(t)
&=
\int_M x_i u\cdot\nu\,d\sigma_M
-
\omega\int_M x_i\partial_\theta\varphi\,d\sigma_M
\\
&=
-\int_\Omega\nabla\cdot(x_i u)\,dx
+
\omega\int_M(\partial_\theta x_i)\varphi\,d\sigma_M
\\
&=
-b_i(t)
+
\omega\int_M(\partial_\theta x_i)\varphi\,d\sigma_M.
\end{split}
\end{equation*}
Since
\begin{equation*}
\partial_\theta x_1=-x_2,
\quad
\partial_\theta x_2=x_1,
\quad
\partial_\theta x_3=0,
\end{equation*}
it follows that
\begin{equation*}
a_1'=-b_1-\omega a_2,
\quad
a_2'=-b_2+\omega a_1,
\quad
a_3'=-b_3.
\end{equation*}
We next compute $b_i'(t)$ for $i=1,2,3$.
Since $\nabla\cdot v_0=0$ in $\Omega$ and $v_0\cdot\nu=0$ on $M$,
\begin{equation*}
\int_\Omega(v_0\cdot\nabla)u_i\,dx
=\int_\Omega\nabla\cdot(u_i v_0)\,dx
=-\int_M u_i v_0\cdot\nu\,d\sigma_M
=0.
\end{equation*}
Using the momentum equation, $\nabla\cdot u=0$, and the boundary stress condition, we obtain
\begin{equation*}
\begin{split}
b_i'(t)
&=\int_\Omega\partial_tu_i\,dx=-\int_\Omega(u\cdot\nabla)(v_0)_i\,dx
+\int_\Omega(-\partial_iq+\eta\Delta u_i)\,dx\\
&=-\int_\Omega(u\cdot\nabla)(v_0)_i\,dx
+\int_\Omega\bigl[\nabla\cdot(-qI+2\eta D(u))\bigr]_i\,dx\\
&=-\int_\Omega(u\cdot\nabla)(v_0)_i\,dx
+\int_M\bigl[(qI-2\eta D(u))\nu\bigr]_i\,d\sigma_M\\
&=-\int_\Omega(u\cdot\nabla)(v_0)_i\,dx
-\int_M(\mathcal L_\omega\varphi)\nu_i\,d\sigma_M\\
&=-\int_\Omega(u\cdot\nabla)(v_0)_i\,dx
-\int_M\varphi\mathcal L_\omega\nu_i\,d\sigma_M.
\end{split}
\end{equation*}
The last equality follows from the self-adjointness of
$\mathcal L_\omega$ on the closed surface $M$.
By Lemma~\ref{lem:laplacian-normal} and $H=p_0$ on $M$,
\begin{equation*}
\begin{split}
\mathcal L_\omega\nu_i
&=-\Delta_M\nu_i
-\left(|A|^2-\frac{\partial p_0}{\partial\nu}\right)\nu_i\\
&=(\nabla_MH)_i+\frac{\partial p_0}{\partial\nu}\nu_i\\
&=(\nabla_Mp_0)_i+\frac{\partial p_0}{\partial\nu}\nu_i
=\partial_i p_0.
\end{split}
\end{equation*}
Substituting $v_0=(-\omega x_2,\omega x_1,0)$ and $p_0=\frac{\omega^2}{2}(x_1^2+x_2^2)+\lambda$, we conclude that
\begin{equation*}
\begin{split}
b_1'
&=\omega\int_\Omega u_2\,dx
-\omega^2\int_M x_1\varphi\,d\sigma_M
=\omega b_2-\omega^2a_1,\\
b_2'
&=-\omega\int_\Omega u_1\,dx
-\omega^2\int_M x_2\varphi\,d\sigma_M
=-\omega b_1-\omega^2a_2,\\
b_3'&=0.
\end{split}
\end{equation*}
The equations for $a_i$ and $b_i$ form a homogeneous linear
system. Since $a_i(0)=b_i(0)=0$, uniqueness for linear ordinary
differential equations gives
\begin{equation*}
a_i(t)=b_i(t)=0,
\quad i=1,2,3,
\end{equation*}
for every $t\in I$. Together with $m'(t)=0$ and $m(0)=0$,
this proves the lemma.
\end{proof}
Then we can begin to prove the incompressible linear stability.
\begin{proof}[Proof of Proposition~\ref{thm:incompressible-stability-oblate}]
We first prove the energy identity.
Set $T(t)=\int_\Omega |u|^2\,dx$.
Since $v_0=\omega e_3\times x$, we have $\nabla\cdot v_0=0$ in $\Omega$ and $v_0\cdot\nu=0$ on $M$.
Integration by parts gives
\begin{equation*}
\begin{split}
\int_\Omega u\cdot((v_0\cdot\nabla)u)\,dx
&=\frac{1}{2}\int_\Omega v_0\cdot\nabla(|u|^2)\,dx\\
&=-\frac{1}{2}\int_M |u|^2v_0\cdot\nu\,d\sigma_M
-\frac{1}{2}\int_\Omega |u|^2\nabla\cdot v_0\,dx
=0.
\end{split}
\end{equation*}
Moreover,
$
u\cdot((u\cdot\nabla)v_0)
=\omega u\cdot(e_3\times u)=0.
$
Using \eqref{linearized equation}, we obtain
\begin{equation*}
\begin{split}
\frac{d}{dt}T(t)
&=2\int_\Omega u\cdot\partial_tu\,dx=2\int_\Omega u\cdot(-\nabla q+\eta\Delta u)\,dx
=2\int_\Omega u\cdot\nabla\cdot(-qI+2\eta D(u))\,dx\\
&=2\int_M u\cdot(qI-2\eta D(u))\nu\,d\sigma_M
+2\int_\Omega q\,\nabla\cdot u\,dx-4\eta\int_\Omega
\sum_{i,j=1}^3D_{ij}(u)\partial_j u_i\,dx\\
&=2\int_M u\cdot(qI-2\eta D(u))\nu\,d\sigma_M
-4\eta\int_\Omega |D(u)|^2\,dx\\
&=-2\int_M(\mathcal L_\omega\varphi)(u\cdot\nu)\,d\sigma_M
-4\eta\int_\Omega |D(u)|^2\,dx\\
&=-2\int_M(\mathcal L_\omega\varphi)D_\omega\varphi\,d\sigma_M
-4\eta\int_\Omega |D(u)|^2\,dx.
\end{split}
\end{equation*}
Here we used $\nabla\cdot u=0$, the boundary conditions
$(qI-2\eta D(u))\nu=-\mathcal L_\omega\varphi\,\nu$ and $u\cdot\nu=D_\omega\varphi$.

Next set $U(t)=Q(\varphi(t))$.
Since the metric and the coefficients of $\mathcal L_\omega$ are independent of $\theta$, integration by parts gives
\begin{equation*}
\begin{split}
\int_M(\mathcal L_\omega\varphi)\partial_\theta\varphi\,d\sigma_M
&=-\int_M(\Delta_M\varphi)\partial_\theta\varphi\,d\sigma_M
-\int_M\left(|A|^2-\omega^2r\frac{\partial r}{\partial\nu}\right)
\varphi\partial_\theta\varphi\,d\sigma_M\\
&=\int_M\varphi\left[
-\Delta_M(\partial_\theta\varphi)
-\left(|A|^2-\omega^2r\frac{\partial r}{\partial\nu}\right)
\partial_\theta\varphi
\right]d\sigma_M\\
&=\int_M\varphi\mathcal L_\omega(\partial_\theta\varphi)\,d\sigma_M
=\int_M\varphi\partial_\theta(\mathcal L_\omega\varphi)\,d\sigma_M\\
&=-\int_M(\mathcal L_\omega\varphi)\partial_\theta\varphi\,d\sigma_M.
\end{split}
\end{equation*}
Thus $\int_M(\mathcal L_\omega\varphi)\partial_\theta\varphi\,d\sigma_M=0$.
Since $M$ is fixed and $\mathcal L_\omega$ is independent of $t$, we have $\partial_t(\mathcal L_\omega\varphi)=\mathcal L_\omega(\partial_t\varphi)$.
The product rule and self-adjointness therefore give
\begin{equation*}
\begin{split}
\frac{d}{dt}U(t)
&=\frac{d}{dt}\int_M\varphi\mathcal L_\omega\varphi\,d\sigma_M=\int_M(\partial_t\varphi)\mathcal L_\omega\varphi\,d\sigma_M
+\int_M\varphi\mathcal L_\omega(\partial_t\varphi)\,d\sigma_M\\
&=\int_M(\partial_t\varphi)\mathcal L_\omega\varphi\,d\sigma_M
+\int_M(\mathcal L_\omega\varphi)\partial_t\varphi\,d\sigma_M=2\int_M(\mathcal L_\omega\varphi)\partial_t\varphi\,d\sigma_M\\
&=2\int_M(\mathcal L_\omega\varphi)
\bigl(D_\omega\varphi-\omega\partial_\theta\varphi\bigr)\,d\sigma_M=2\int_M(\mathcal L_\omega\varphi)D_\omega\varphi\,d\sigma_M
-2\omega\int_M(\mathcal L_\omega\varphi)\partial_\theta\varphi\,d\sigma_M\\
&=2\int_M(\mathcal L_\omega\varphi)D_\omega\varphi\,d\sigma_M.
\end{split}
\end{equation*}
Combining the identities for $T(t)$ and $U(t)$, we obtain
\begin{equation*}
\frac{d}{dt}
\left[
\int_\Omega |u|^2\,dx+Q(\varphi)
\right]
+
4\eta\int_\Omega |D(u)|^2\,dx
=
0.
\end{equation*}
Integrating this identity from $s$ to $t$ gives
\begin{equation*}
\int_\Omega |u(t)|^2\,dx
+
Q(\varphi(t))
+
4\eta\int_s^t\int_\Omega |D(u(\tau))|^2\,dx\,d\tau
=
\int_\Omega |u(s)|^2\,dx
+
Q(\varphi(s)).
\end{equation*}

It remains to derive the stability estimate. By Lemma
\ref{lem:propagation-constraints}, the linearized volume and centroid
constraints propagate for all $t\in I$. Therefore the coercivity of $Q$ on
the constrained shape space gives
$
Q(\varphi(t))
\ge
c_0\|\varphi(t)\|_{H^1(M)}^2.
$
Thus
\begin{equation*}
\int_\Omega |u(t)|^2\,dx+Q(\varphi(t))
\ge
\|u(t)\|_{L^2(\Omega)}^2
+
c_0\|\varphi(t)\|_{H^1(M)}^2.
\end{equation*}
Taking $s=0$ in the energy identity, we get
\begin{equation*}
\int_\Omega |u(t)|^2\,dx+Q(\varphi(t))
\leq
\int_\Omega |u(0)|^2\,dx+Q(\varphi(0)).
\end{equation*}
Therefore
\begin{equation*}
\|u(t)\|_{L^2(\Omega)}^2
+
\|\varphi(t)\|_{H^1(M)}^2
\leq
C\left(
\int_\Omega |u(0)|^2\,dx+Q(\varphi(0))
\right).
\end{equation*}
\end{proof}
\appendix
\vspace{3mm}
\section{The Rotating Equilibrium Equation}
\vspace{3mm}
\label{appendixA}
In this appendix we derive the rotating equilibrium equation from the
incompressible free boundary equations. We treat the Euler and
Navier--Stokes cases in the same framework. Let $\eta\geq 0$ be the viscosity
coefficient. The case $\eta=0$ corresponds to the Euler equations, while
$\eta>0$ corresponds to the Navier--Stokes equations.

The incompressible equations in the moving domain $\Omega_t$ are
\begin{equation}
\begin{cases}
\rho(\partial_t v+v\cdot\nabla v)=-\nabla p+\eta\Delta v
& \text{in } \Omega_t,\\
\nabla\cdot v=0
& \text{in } \Omega_t.
\end{cases}
\end{equation}
The kinematic boundary condition is
\begin{equation}
V_{M_t}=v\cdot\nu
\quad\text{on }M_t=\partial\Omega_t,
\end{equation}
where $V_{M_t}$ denotes the scalar normal velocity of the moving boundary and $\nu$ is the chosen unit normal. The dynamic boundary condition is the stress balance
\begin{equation}
(p_{\mathrm{in}}-p_{\mathrm{out}})\nu-2\eta D(v)\nu
=
\sigma H\nu
\quad\text{on }M_t.
\end{equation}
where
$
D(v)=\frac{\nabla v+(\nabla v)^T}{2}.
$ When $\eta=0$, this reduces to the Young--Laplace condition
\begin{equation}
p_{\mathrm{in}}-p_{\mathrm{out}}=\sigma H
\quad\text{on }M_t.
\end{equation}
We now consider steady motions generated by rigid rotation about the
$x_3$-axis. Thus
\begin{equation}
v_\omega=\omega e_3\times x=(-\omega x_2,\omega x_1,0),
\quad
e_3=(0,0,1),
\end{equation}
where $\omega$ is a constant angular velocity. Clearly $\nabla\cdot v_\omega=0.$
Moreover,
\begin{equation}
\nabla v_\omega
=
\omega
\begin{pmatrix}
0 & -1 & 0\\
1 & 0 & 0\\
0 & 0 & 0
\end{pmatrix}.
\end{equation}
Therefore, $D(v_\omega)=0$ and $\Delta v_\omega=0.$ Hence the viscous force in the Navier--Stokes equations and the viscous part
of the boundary stress vanish identically on this rigidly rotating background. Assume that the free boundary is axisymmetric. Locally we may parametrize it
as
\begin{equation}
X(s,\theta)=\bigl(R(s)\cos\theta,R(s)\sin\theta,Z(s)\bigr).
\end{equation}
Then
\begin{equation}
\partial_\theta X
=
\bigl(-R(s)\sin\theta,R(s)\cos\theta,0\bigr),
\end{equation}
and hence
\begin{equation}
v_\omega(X(s,\theta))=\omega\partial_\theta X(s,\theta).
\end{equation}
Thus $v_\omega$ is tangent to the free boundary. Since the boundary is steady,
$V_{M_t}=0$, and the kinematic boundary condition is satisfied:
\begin{equation}
v_\omega\cdot\nu=0.
\end{equation}
It remains to compute the pressure. Since
\begin{equation}
v_{\omega,1}=-\omega x_2,
\quad
v_{\omega,2}=\omega x_1,
\quad
v_{\omega,3}=0,
\end{equation}
we have
\begin{equation}
(v_\omega\cdot\nabla)v_\omega
=
(-\omega^2x_1,-\omega^2x_2,0)
=
-\nabla\left(\frac12\omega^2r^2\right),
\quad
r^2=x_1^2+x_2^2.
\end{equation}
The steady momentum equation therefore gives
\begin{equation}
\nabla p_{\mathrm{in}}
=
\rho\omega^2(x_1,x_2,0)
=
\nabla\left(\frac12\rho\omega^2r^2\right).
\end{equation}
Thus
\begin{equation}
p_{\mathrm{in}}
=
p_0+\frac12\rho\omega^2r^2
\end{equation}
for some constant $p_0$.Since $D(v_\omega)=0$, the dynamic boundary condition reduces to the
Young--Laplace condition on the rotating equilibrium:
\begin{equation}
p_{\mathrm{in}}-p_{\mathrm{out}}=\sigma H.
\end{equation}
Substituting the expression for $p_{\mathrm{in}}$, we obtain
\begin{equation}
\sigma H
=
p_0-p_{\mathrm{out}}
+
\frac12\rho\omega^2r^2.
\end{equation}
Equivalently,
\begin{equation}
H
=
\frac{\rho}{2\sigma}\omega^2r^2+\lambda,
\quad
\lambda=\frac{p_0-p_{\mathrm{out}}}{\sigma}.
\end{equation}
Under the normalization $\rho=\sigma=1$, the rotating equilibrium equation is
therefore
\begin{equation}
H=\frac12\omega^2r^2+\lambda.
\end{equation}
\section{The Axial Centroid Condition}
\label{AppendixB}
In this appendix, we will show that the centroid condition in the direction of the rotation axis is only a gauge fixing for vertical translations. If that condition is removed, the second variation remains nonnegative, but it is no longer strictly positive. Moreover, the only additional zero mode is the translation in the $x_3$-direction.

Throughout this appendix, $M=\partial\Omega$ is a fixed rotating drop in $\R^3$, oriented by the inward unit normal $\nu=\left(\nu_1,\nu_2,\nu_3\right)$.  We use the convention
$
B_{ij}=\langle X_{ij},\nu\rangle,
H=g^{ij}B_{ij}.
$
The equilibrium pressure is
$$
p_0=\frac{\omega^2}{2}r^2+\lambda
=\frac{\omega^2}{2}(x_1^2+x_2^2)+\lambda,
$$
and the steady Young--Laplace condition is
$
H=p_0
$
on $M$. The linearized Young--Laplace operator is
$$
\LL=-\Delta_M-
\left(
|A|^2-\frac{\partial p_0}{\partial\nu}
\right),
$$
which is the same as
$
\LL=-\Delta_M-
\left(
|A|^2-\omega^2r\frac{\partial r}{\partial\nu}
\right),
$
because
$
\frac{\partial p_0}{\partial\nu}
=\omega^2r\frac{\partial r}{\partial\nu}.
$
The associated quadratic form is
$$
Q(\varphi)=\int_M \varphi\LL\varphi\dsig.
$$
Define the fully constrained space by
$$
\Xfull
=
\left\{
\psi\in C^\infty(M):
\int_M\psi\dsig=0,
\quad
\int_M x_i\psi\dsig=0,\ i=1,2,3
\right\}.
$$
Define the axially unconstrained space by
$$
\Xax
=
\left\{
\varphi\in C^\infty(M):
\int_M\varphi\dsig=0,
\quad
\int_M x_1\varphi\dsig=0,
\quad
\int_M x_2\varphi\dsig=0
\right\}.
$$
Thus $\Xax$ imposes volume preservation and the two horizontal centroid
conditions, but it does not impose the $x_3$-centroid condition. Then we will show the main proposition in our appendix.
\begin{prop}
\label{prop:semidefinite-without-z-centroid}
There exists a constant $\omega^*>0$ such that if $0<\omega<\omega^*$ , the rotating drop is stable which means that for every $\varphi\in\Xax$, the quadratic form satisfies
$$
Q(\varphi)\ge0.
$$
The equality holds if and only if 
$
\varphi\in\operatorname{span}\{\nu_3\}.
$
Moreover, there exists a constant $c_0>0$ such that
$$
Q(\varphi)
\ge
c_0\,\dist_{L^2(M)}
\left(\varphi,\operatorname{span}\{\nu_3\}\right)^2.
$$
\end{prop}

\begin{proof}
Let $\omega^*$ take as Theorem \ref{main theorem1}. We show that $\nu_3$ is a zero mode of $\LL$ first. By Lemma \ref{lem:laplacian-normal} we have
$$
\Delta_M\nu+|A|^2\nu=-\nabla_MH.
$$
Since $M$ is the equilibrium surface, $H=p_0$ on $M$.
So
$
\nabla_MH=\nabla_Mp_0.
$
Using the definition of $\LL$, applied componentwise to the
vector-valued function $\nu$, we obtain
\begin{equation*}
\begin{split}
\LL\nu
&=
-\Delta_M\nu-|A|^2\nu
+
\frac{\partial p_0}{\partial\nu}\nu
\\
&=
\nabla_MH+
\frac{\partial p_0}{\partial\nu}\nu
\\
&=
\nabla_Mp_0+
\frac{\partial p_0}{\partial\nu}\nu
\\
&=
\nabla p_0.
\end{split}
\end{equation*}
The last equality is the decomposition of the ambient gradient into its
tangential and normal parts along $M$,
$$
\nabla p_0=\nabla_Mp_0+\frac{\partial p_0}{\partial\nu}\nu.
$$
Since
$
p_0=\frac{\omega^2}{2}(x_1^2+x_2^2)+\lambda,
$
we have
$
\nabla p_0=\omega^2(x_1,x_2,0).
$
Hence
$$
\LL\nu_1=\omega^2x_1,
\quad
\LL\nu_2=\omega^2x_2,
\quad
\LL\nu_3=0.
$$
Thus
$$
Q(\nu_3)=\int_M\nu_3\LL\nu_3\dsig=0.
$$
We now record the elementary moment identities needed to project onto the
fully constrained space.  Since $\nu$ is the inward unit normal, the
outward unit normal is $n=-\nu$.  By the divergence theorem,
$
\int_M \nu_i\dsig=0
$
and
$
\int_M x_j\nu_i\dsig
=
-\int_\Omega \partial_i x_j\dvol
=
-|\Omega|\delta_{ij}.
$
Consequently,
$$
\int_M\nu_3\dsig=0,
\quad
\int_M x_1\nu_3\dsig=0,
\quad
\int_M x_2\nu_3\dsig=0,
$$
while
$$
\int_M x_3\nu_3\dsig=-|\Omega|.
$$
Thus $\nu_3\in\Xax$, but $\nu_3\notin\Xfull$. Take any $\varphi\in\Xax$, and define that 
$$
a(\varphi)=-\frac{1}{|\Omega|}\int_M x_3\varphi\dsig,
\quad
\psi=\varphi-a(\varphi)\nu_3.
$$
The preceding moment identities imply
$$
\int_M\psi\dsig=0,
\quad
\int_M x_1\psi\dsig=0,
\quad
\int_M x_2\psi\dsig=0,
$$
and also
\begin{equation*}
\begin{split}
\int_M x_3\psi\dsig
&=
\int_M x_3\varphi\dsig
-a(\varphi)\int_M x_3\nu_3\dsig
\\
&=
\int_M x_3\varphi\dsig
+a(\varphi)|\Omega|
=0.
\end{split}
\end{equation*}
Hence $\psi\in\Xfull$. Since $\LL\nu_3=0$ on the closed surface $M$, we
have
$$
Q(\psi,\nu_3):=\int_M\psi\LL\nu_3\dsig=0,
\quad
Q(\nu_3)=0.
$$
Therefore
\begin{equation*}
\begin{split}
Q(\varphi)
&=
Q(\psi+a(\varphi)\nu_3)
\\
&=
Q(\psi)+2a(\varphi)Q(\psi,\nu_3)
+a(\varphi)^2Q(\nu_3)
\\
&=Q(\psi).
\end{split}
\end{equation*}
By the strict constrained stability on $\Xfull$, theorem \ref{main theorem1} shows that
$$
Q(\varphi)=Q(\psi)
\ge
c_0\|\psi\|_{L^2(M)}^2
\ge0.
$$
This proves nonnegativity on $\Xax$. 

If $Q(\varphi)=0$, then $Q(\psi)=0$.  Since $\psi\in\Xfull$ and $Q$ is
strictly coercive on $\Xfull$, we get $\psi=0$.  Hence
$
\varphi=a(\varphi)\nu_3.
$
Conversely, every multiple of $\nu_3$ lies in $\Xax$ and has zero
quadratic form.  Therefore
$$
\ker\left(Q|_{\Xax}\right)=\operatorname{span}\{\nu_3\}.
$$
The distance estimate follows because
$$
\dist_{L^2(M)}
\left(\varphi,\operatorname{span}\{\nu_3\}\right)
\le
\|\varphi-a(\varphi)\nu_3\|_{L^2(M)}
=
\|\psi\|_{L^2(M)}.
$$
Then we finish our proof.
\end{proof}
\begin{remark}
For $i=1,2$, the function $\nu_i$ satisfies
\begin{equation*}
\int_M\nu_i\dsig=0,
\quad
\int_Mx_j\nu_i\dsig=0
\quad (j\neq i),
\end{equation*}
while
\begin{equation*}
\int_Mx_i\nu_i\dsig=-|\Omega|\neq0.
\end{equation*}
Thus, if the $x_i$-centroid constraint is removed,
$\nu_i$ satisfies all the remaining constraints. However,
for $\omega>0$,
\begin{equation*}
Q(\nu_i)
=\int_M\nu_i\LL\nu_i\dsig
=\omega^2\int_Mx_i\nu_i\dsig
=-\omega^2|\Omega|
<0.
\end{equation*}
Hence, for general perturbations, the nonnegativity of $Q$
fails if either horizontal centroid constraint is removed.
\end{remark}
\bibliographystyle{abbrvurl}
\bibliography{paper}

@misc{ShaoYang2026,
  author = {Shao, Chengyang and Yang, Haocheng},
  title  = {Local Invariant Structures in the Dynamics of Capillary Water Jet},
  year   = {2026},
  note   = {arXiv:2602.23064},
  doi    = {10.48550/arXiv.2602.23064},
  url    = {https://arxiv.org/abs/2602.23064}
}

@article{Shao2026,
  author  = {Shao, Chengyang},
  title   = {On the {Cauchy} problem of spherical capillary water waves},
  journal = {Forum Mathematicum},
  volume  = {38},
  number  = {3},
  pages   = {727--769},
  year    = {2026},
  doi     = {10.1515/forum-2024-0042}
}

@article {LHZSCIMATHCHINA,
    AUTHOR = {Li, Haizhong and Xia, Yukai and Xiong, Changwei},
     TITLE = {Stability of unduloid bridges with free boundary in a
              {E}uclidean slab},
   JOURNAL = {Sci. China Math.},
  FJOURNAL = {Science China. Mathematics},
    VOLUME = {61},
      YEAR = {2018},
    NUMBER = {5},
     PAGES = {917--928},
      ISSN = {1674-7283,1869-1862},
   MRCLASS = {53A10 (49Q10)},
  MRNUMBER = {3788968},
MRREVIEWER = {Shiguang\ Ma},
       DOI = {10.1007/s11425-016-9076-9},
       URL = {https://doi-org.libproxy1.nus.edu.sg/10.1007/s11425-016-9076-9},
}

@article {MSGADV2016,
    AUTHOR = {Ma, Shiguang},
     TITLE = {On the radius pinching estimate and uniqueness of the {CMC}
              foliation in asymptotically flat 3-manifolds},
   JOURNAL = {Adv. Math.},
  FJOURNAL = {Advances in Mathematics},
    VOLUME = {288},
      YEAR = {2016},
     PAGES = {942--984},
      ISSN = {0001-8708,1090-2082},
   MRCLASS = {53C42 (53C12 53C20)},
  MRNUMBER = {3436403},
MRREVIEWER = {Andrew\ Bucki},
       DOI = {10.1016/j.aim.2015.11.009},
       URL = {https://doi-org.libproxy1.nus.edu.sg/10.1016/j.aim.2015.11.009},
}

@article {MSGCCM2018,
    AUTHOR = {Ma, Shiguang},
     TITLE = {Unstable {CMC} spheres and outlying {CMC} spheres in {AF}
              3-manifolds},
   JOURNAL = {Commun. Contemp. Math.},
  FJOURNAL = {Communications in Contemporary Mathematics},
    VOLUME = {20},
      YEAR = {2018},
    NUMBER = {1},
     PAGES = {1650065, 34},
      ISSN = {0219-1997,1793-6683},
   MRCLASS = {53C42},
  MRNUMBER = {3714831},
MRREVIEWER = {Qi\ Ding},
       DOI = {10.1142/S0219199716500656},
       URL = {https://doi-org.libproxy1.nus.edu.sg/10.1142/S0219199716500656},
}

@article {MSGCAG2021,
    AUTHOR = {Ma, Shiguang},
     TITLE = {Constant mean curvature surfaces of {D}elaunay type along a
              closed geodesic},
   JOURNAL = {Comm. Anal. Geom.},
  FJOURNAL = {Communications in Analysis and Geometry},
    VOLUME = {29},
      YEAR = {2021},
    NUMBER = {4},
     PAGES = {837--919},
      ISSN = {1019-8385,1944-9992},
   MRCLASS = {53A10 (53C42)},
  MRNUMBER = {4291292},
MRREVIEWER = {Paul\ F.\ Bracken},
       DOI = {10.4310/CAG.2021.v29.n4.a3},
       URL = {https://doi-org.libproxy1.nus.edu.sg/10.4310/CAG.2021.v29.n4.a3},
}

@article{Delaunay1841,
  author  = {Delaunay, Ch.},
  title   = {Sur la surface de révolution dont la courbure moyenne est constante},
  journal = {Journal de Mathématiques Pures et Appliquées},
  volume  = {6},
  pages   = {309--315},
  year    = {1841}
}

@article{KorevaarKusnerSolomon1989,
  author  = {Korevaar, Nicholas J. and Kusner, Robert B. and Solomon, Bruce},
  title   = {The Structure of Complete Embedded Surfaces with Constant Mean Curvature},
  journal = {Journal of Differential Geometry},
  volume  = {30},
  number  = {2},
  pages   = {465--503},
  year    = {1989},
  doi     = {10.4310/JDG/1214443598}
}

@article{MeeksTinaglia2025,
  author  = {Meeks, William H. III and Tinaglia, Giuseppe},
  title   = {Geometry of Constant Mean Curvature Surfaces in {R}$^3$},
  journal = {Journal of the European Mathematical Society},
  volume  = {27},
  pages   = {2467--2476},
  year    = {2025},
  doi     = {10.4171/JEMS/1416}
}

@article{delPinoMussoZuniga2025,
  author  = {del Pino, Manuel and Musso, Monica and Zuniga, Andres},
  title   = {Delaunay-Like Compact Equilibria in the Liquid Drop Model},
  journal = {Archive for Rational Mechanics and Analysis},
  volume  = {249},
  pages   = {74},
  year    = {2025},
  doi     = {10.1007/s00205-025-02144-6}
}

@article{Rayleigh1879,
  author  = {Rayleigh, Lord},
  title   = {On the Capillary Phenomena of Jets},
  journal = {Proceedings of the Royal Society of London},
  volume  = {29},
  pages   = {71--97},
  year    = {1879},
  doi     = {10.1098/rspl.1879.0015}
}

@article{MeseguerSlobozhaninPerales1995,
  author  = {Meseguer, J. and Slobozhanin, L. A. and Perales, J. M.},
  title   = {A Review on the Stability of Liquid Bridges},
  journal = {Advances in Space Research},
  volume  = {16},
  number  = {7},
  pages   = {5--14},
  year    = {1995},
  doi     = {10.1016/0273-1177(95)00126-Y}
}

@article{LowrySteen1995,
  author  = {Lowry, Brian J. and Steen, Paul H.},
  title   = {Capillary Surfaces: Stability from Families of Equilibria with Application to the Liquid Bridge},
  journal = {Proceedings of the Royal Society of London. Series A: Mathematical, Physical and Engineering Sciences},
  volume  = {449},
  number  = {1937},
  pages   = {411--439},
  year    = {1995},
  doi     = {10.1098/rspa.1995.0051}
}

@article{SlobozhaninPerales1996,
  author  = {Slobozhanin, Lev A. and Perales, Jos{\'e} M.},
  title   = {Stability of an Isorotating Liquid Bridge between Equal Disks under Zero-Gravity Conditions},
  journal = {Physics of Fluids},
  volume  = {8},
  number  = {9},
  pages   = {2307--2318},
  year    = {1996},
  doi     = {10.1063/1.869018}
}

@article {CMCPACARD,
    AUTHOR = {Mazzeo, Rafe and Pacard, Frank},
     TITLE = {Constant mean curvature surfaces with {D}elaunay ends},
   JOURNAL = {Comm. Anal. Geom.},
  FJOURNAL = {Communications in Analysis and Geometry},
    VOLUME = {9},
      YEAR = {2001},
    NUMBER = {1},
     PAGES = {169--237},
      ISSN = {1019-8385,1944-9992},
   MRCLASS = {53A10 (53C21 58D27)},
  MRNUMBER = {1807955},
MRREVIEWER = {Joaqu\'in\ P\'erez},
       DOI = {10.4310/CAG.2001.v9.n1.a6},
       URL = {https://doi-org.libproxy1.nus.edu.sg/10.4310/CAG.2001.v9.n1.a6},
}

@article{Plateau1863,
  author  = {Plateau, Joseph Antoine Ferdinand},
  title   = {Experimental and theoretical researches on the figures of equilibrium of a liquid mass withdrawn from the action of gravity},
  journal = {Annual Report of the Board of Regents of the Smithsonian Institution},
  year    = {1863},
  pages   = {270--285},
  address = {Washington, DC}
}

@article{Chandrasekhar1965,
  author  = {Chandrasekhar, Subrahmanyan},
  title   = {The Stability of a Rotating Liquid Drop},
  journal = {Proceedings of the Royal Society of London. Series A. Mathematical and Physical Sciences},
  volume  = {286},
  number  = {1404},
  year    = {1965},
  pages   = {1--26},
  doi     = {10.1098/rspa.1965.0127}
}

@article{Ross1968Stability,
  author  = {Ross, D. K.},
  title   = {The Stability of a Rotating Liquid Mass Held Together by Surface Tension},
  journal = {Australian Journal of Physics},
  volume  = {21},
  year    = {1968},
  pages   = {837--844},
  doi     = {10.1071/PH680837}
}

@article{BrownScriven1980,
  author  = {Brown, R. A. and Scriven, L. E.},
  title   = {The Shape and Stability of Rotating Liquid Drops},
  journal = {Proceedings of the Royal Society of London. Series A. Mathematical and Physical Sciences},
  volume  = {371},
  number  = {1746},
  year    = {1980},
  pages   = {331--357},
  doi     = {10.1098/rspa.1980.0084}
}

@article{BrownScriven1980PRL,
  author  = {Brown, R. A. and Scriven, L. E.},
  title   = {New Class of Asymmetric Shapes of Rotating Liquid Drops},
  journal = {Physical Review Letters},
  volume  = {45},
  year    = {1980},
  pages   = {180--183},
  doi     = {10.1103/PhysRevLett.45.180}
}

@incollection{RossBrulois1984,
  author    = {Ross, J. and Brulois, F.},
  title     = {The Stability of Axisymmetric Rotating Drops},
  booktitle = {Variational Methods for Equilibrium Problems of Fluids},
  series    = {Ast{\'e}risque},
  volume    = {118},
  year      = {1984},
  pages     = {219--226},
  publisher = {Soci{\'e}t{\'e} Math{\'e}matique de France}
}

@article{Kapouleas1990,
  author  = {Kapouleas, Nicolaos},
  title   = {Slowly Rotating Drops},
  journal = {Communications in Mathematical Physics},
  volume  = {129},
  number  = {1},
  year    = {1990},
  pages   = {139--159},
  doi     = {10.1007/BF02096783}
}

@article {doCarmo1984,
    AUTHOR = {Barbosa, Jo\~ao Lucas and do Carmo, Manfredo},
     TITLE = {Stability of hypersurfaces with constant mean curvature},
   JOURNAL = {Math. Z.},
  FJOURNAL = {Mathematische Zeitschrift},
    VOLUME = {185},
      YEAR = {1984},
    NUMBER = {3},
     PAGES = {339--353},
      ISSN = {0025-5874,1432-1823},
   MRCLASS = {58E12 (49F10 53C42)},
  MRNUMBER = {731682},
MRREVIEWER = {R.\ Osserman},
       DOI = {10.1007/BF01215045},
       URL = {https://doi-org.libproxy1.nus.edu.sg/10.1007/BF01215045},
}

@article{WilkinSmith2007,
  author  = {Wilkin-Smith, Nigel},
  title   = {A Class of Stable Energy Minimisers for the Rotating Drop Problem},
  journal = {Journal of Mathematical Analysis and Applications},
  volume  = {332},
  number  = {1},
  pages   = {577--606},
  year    = {2007},
  doi     = {10.1016/j.jmaa.2006.10.051}
}

@article {Chanstability,
    AUTHOR = {Chandrasekhar, S.},
     TITLE = {The stability of a rotating liquid drop},
   JOURNAL = {Proc. Roy. Soc. London Ser. A},
  FJOURNAL = {Proceedings of the Royal Society. London. Series A.
              Mathematical, Physical and Engineering Sciences},
    VOLUME = {286},
      YEAR = {1965},
     PAGES = {1--26},
      ISSN = {0962-8444,2053-9169},
   MRCLASS = {76.99},
  MRNUMBER = {183226},
MRREVIEWER = {R.\ C.\ DiPrima},
       DOI = {10.1098/rspa.1965.0127},
       URL = {https://doi-org.libproxy1.nus.edu.sg/10.1098/rspa.1965.0127},
}

@book{STABIFRENCH,
AUTHOR={Appell,Paul and Burndy Library},
YEAR={1921},
title={Traité de Mécanique Rationelle: par Paul Appell},
publisher={Gautier-Villars},
address={Paris},
volume={4},
language={French},
}

@article{STABILIENG,

author={Rayleigh,Lord},

year={1914},

title={XXII. The equilibrium of revolving liquid under capillary force},

journal={The London, Edinburgh and Dublin philosophical magazine and journal of science},

volume={28},

number={164},

pages={161-170},

isbn={1941-5982},

language={English},

}

@article{ChengTysk1988,
  author  = {Cheng, Shiu-Yuen and Tysk, Johan},
  title   = {An index characterization of the catenoid and index bounds for minimal surfaces in {$\mathbb{R}^4$}},
  journal = {Pacific Journal of Mathematics},
  volume  = {134},
  number  = {2},
  pages   = {251--260},
  year    = {1988}
}

@book{Teschl2012,
  author    = {Teschl, Gerald},
  title     = {Ordinary Differential Equations and Dynamical Systems},
  series    = {Graduate Studies in Mathematics},
  volume    = {140},
  publisher = {American Mathematical Society},
  year      = {2012}
}

@article{Kapouleas1990CMC,
  author  = {Kapouleas, Nicolaos},
  title   = {Complete constant mean curvature surfaces in {Euclidean} three-space},
  journal = {Annals of Mathematics},
  volume  = {131},
  number  = {2},
  pages   = {239--330},
  year    = {1990},
  doi     = {10.2307/1971494}
}

@book{Han2016,
  author    = {Han, Qing},
  title     = {Nonlinear Elliptic Equations of the Second Order},
  series    = {Graduate Studies in Mathematics},
  volume    = {171},
  publisher = {American Mathematical Society},
  address   = {Providence, RI},
  year      = {2016}
}

\end{document}